\documentclass[11pt,reqno,twoside]{amsart}
\usepackage{amssymb,amsmath,amsthm,amsfonts,mathrsfs,soul,color,paralist}
\usepackage{t1enc}
\usepackage[cp1250]{inputenc}
\usepackage{a4,indentfirst,latexsym}
\usepackage{graphics}
\usepackage{mathtools}
\usepackage{xfrac}
\usepackage{subfigure}
\usepackage{bbm}
\usepackage{epstopdf}
\usepackage{pstricks}
\usepackage{pst-node}
\usepackage{chngcntr}
\usepackage{MnSymbol}
\usepackage{xcolor}
\usepackage{cancel}

\usepackage{cite,enumitem,graphicx}
\usepackage[colorlinks=true,urlcolor=blue,
citecolor=red,linkcolor=blue,linktocpage,pdfpagelabels,
bookmarksnumbered,bookmarksopen]{hyperref}
\usepackage[english]{babel}
\usepackage[left=2.50cm,right=2.50cm,top=2.72cm,bottom=2.72cm]{geometry}
\allowdisplaybreaks 
\usepackage[colorinlistoftodos]{todonotes}
\usepackage[normalem]{ulem}

\makeatletter
\providecommand\@dotsep{5}
\def\listtodoname{List of Todos}
\def\listoftodos{\@starttoc{tdo}\listtodoname}
\makeatother

\numberwithin{equation}{section}

\newcommand{\R}{\mathbb{R}}
\newcommand{\OO}{\mathbb{O}}

\newcommand{\I}{\mathbb{I}}
\def \L {\mathscr{L}}
\def \K {\mathscr{K}}
\def \O {{\Omega}}
\def \Q {\mathcal{Q}}

\def \d {{\delta}}
\def \e {\varepsilon}
\def \k {{\kappa}}
\def \z {{\zeta}}

\def \div {{\text{\rm div}}}

\newtheorem{theorem}{\bf Theorem}[section]
\newtheorem{lemma}[theorem]{\bf Lemma}
\newtheorem{corollary}[theorem]{\bf Corollary}
\newtheorem{definition}[theorem]{\bf Definition}

\newtheorem{proposition}[theorem]{\bf Proposition}

\makeatletter
\def\author@andify{%
	\nxandlist {\unskip ,\penalty-1 \space\ignorespaces}%
	{\unskip {} \@@and~}%
	{\unskip \penalty-2 \space \@@and~}%
}
\makeatother

\title[]{Higher gradient integrability for nonlinear ultraparabolic equations}

\author[F. Anceschi]{Francesca Anceschi}
	\address{(FA) Universit\`a degli Studi dell'Insubria, Dipartimento di Scienza e Alta Tecnologia, Via Valleggio 11, 22100 Como, Italy}
	\email{francesca.anceschi@uninsubria.it}
	
	\author[J. Guerand]{Jessica Guerand}
	\address{(JG) Universit\'e de Montpellier, 499-554 Rue du Truel, 34090 Montpellier, France}
	\email{jessica.guerand@umontpellier.fr}
	
	\author[T. Isernia]{Teresa Isernia}
	\address{(TI) Universit\`a Politecnica delle Marche, Dipartimento di ingegneria Industriale e Scienze Matematiche, Via Brecce Bianche 12, 60131 Ancona, Italy}
	\email{t.isernia@staff.univpm.it}


\begin{document}

\begin{abstract} 
We investigate local regularity properties of weak solutions to a class of nonlinear degenerate ultraparabolic equation with possibly degenerate diffusion, for which the nonlinear Kolmogorov-Fokker-Planck equation is a prototype. We establish a localized Gehring lemma and Poincar\'e inequalities based on admissible trajectories. These results allow us to establish a quantitative higher integrability estimate for the gradient in the diffusion directions. 
\end{abstract}

\maketitle

\setcounter{tocdepth}{1}
\tableofcontents

\section{Introduction}

The De Giorgi--Nash--Moser regularity theory represents a cornerstone in the study of second-order elliptic and parabolic partial differential equations, ensuring local boundedness and H\"older continuity of weak solutions under minimal structural assumptions on the coefficients. 
While the original framework focused on uniformly elliptic and parabolic equations, subsequent developments have extended these ideas to degenerate or nonuniformly elliptic problems, such as nonlinear differential equations of $p$-Laplace type (see for instance \cite{DiBenedetto, Lieberman, DiBGV}). 

More recently, there has been an increasing interest in adapting this regularity theory to {\it ultraparabolic} equations of Kolmogorov--Fokker--Planck type, where the diffusion acts only on a subset of the spatial variables, and the remaining ones are coupled through a drift term satisfying H\"ormander's hypoellipticity condition. In this setting, several advances have been achieved both in the linear and in the nonlinear case (see, among others,  \cite{AR22, WangZhang24, GIM24, KimLeeNowak25}), showing that a De Giorgi--Nash--Moser type regularity theory can indeed be developed in the hypoelliptic, geometrically anisotropic context of Kolmogorov operators. 

To fix ideas, in the {\it linear} case a prototype of such operators is
\begin{align}\label{defK1}
	\K u:=\sum_{i=1}^{m_0}\partial^2_{x_i} u + \sum_{i,j=1}^N b_{ij}x_j\partial_{x_i}u-\partial_t u,
\end{align}
where $B=(b_{ij})_{i,j=1,\ldots,N}$ is a constant matrix. 
Under suitable algebraic conditions on $B$, the operator $\K$ is known to be \emph{hypoelliptic}, that is, every distributional solution 
$u$ to $\K u = f$ defined in some open set $\Omega \subset \R^{N+1}$ belongs to $C^\infty(\Omega)$ whenever $f\in C^{\infty}(\Omega)$, and is a classical solution whenever 
$f \in C^\infty(\Omega)$. This property follows from H\"ormander's celebrated theorem on hypoelliptic operators 
\cite{H}, and was further developed in the Kolmogorov framework by Lanconelli and Polidoro \cite{LP}, 
Bramanti, Cerutti and Manfredini \cite{BCM96}, Bramanti and Zhu \cite{BZ}, and Pascucci and Polidoro \cite{PP}, among others. 
\medskip

\noindent
In the sequel, we shall rely on the following structural assumption, which determines the intrinsic geometry of the space $\R^{N+1}$ 
and ensures that the corresponding operator $\K$ is homogeneous of degree $2$ with respect to a family of group dilations 
(see Section~\ref{sec:preliminaries}).

\begin{itemize}
\item [$(\bf B)$] The matrix $B$ is such that the operator $\K$ in \eqref{defK1} is hypoelliptic and homogeneous of degree $2$ with respect to the dilations $\left(\delta_r\right)_{r>0}$.
\end{itemize}

By \cite[Propositions~2.1--2.2]{LP}, this assumption is equivalent to the requirement that, in a suitable basis of $\R^N$, the matrix $B$ 
can be written in the canonical block form
\begin{equation}
	\label{B1}
	B =
	\begin{pmatrix}
		\OO   &   \OO   & \ldots &    \OO   &   \OO   \\  
		B_1   &    \OO  & \ldots &    \OO    &   \OO  \\
		\OO    &    B_2  & \ldots &  \OO    &   \OO   \\
		\vdots & \vdots & \ddots & \vdots & \vdots \\
		\OO    &  \OO    &    \ldots & B_{\k}    & \OO
	\end{pmatrix},
\end{equation}
where each block $B_j$ is an $m_j\times m_{j-1}$ matrix of full rank $m_j$, $j=1,\ldots,\k$, and
\[
	m_0 \ge m_1 \ge \ldots \ge m_\k \ge 1, 
	\qquad 
	\sum_{j=0}^{\k} m_j = N.
\]

Under assumption $(\bf B)$, the vector fields
\begin{equation} \label{eq:vf}
X_i = \partial_{x_i}, \quad i=1,\dots,m_0, \qquad \text{and} \qquad T = \sum_{i,j=1}^N b_{ij}x_j\partial_{x_i} - \partial_t,
\end{equation}
together with their commutators, generate the Lie algebra underlying the operator $\K$. 
The step of this Lie algebra equals $\k+1$, where $\k$ is the number of nonzero blocks in \eqref{B1}. In the simplest case $\k=0$, the operator reduces to the classical heat operator; when $\k=1$, its drift has the classical kinetic structure. However, when $\k>1$, higher-order commutators are required to generate the whole tangent space, leading to a multi-step ultraparabolic structure. 

The decomposition of $\R^{N+1}$ into the spatial blocks determined by $(m_0,\ldots,m_\k)$ and the time variable governs the hypoelliptic geometry of the problem. Under assumption $(\bf B)$, the natural family of group dilations on $\R^{N+1}$ is 
\begin{align*}
\d_\lambda(x,t) = (\lambda^{\alpha_1}x_1,\dots,\lambda^{\alpha_N}x_N,\lambda^2 t), 
\qquad \lambda>0,
\end{align*}
where $\alpha_i = 2j+1$ if $x_i$ belongs to the $j$-th spatial block in \eqref{B1}, for $j=0, \dots, \kappa$. The corresponding spatial homogeneous dimension is 
\begin{equation*}\label{hom-dim}
	Q = m_0 + 3m_1 + 5m_2 + \cdots + (2\k+1)m_\k. 
\end{equation*}
From now on, we are considering $Q>2$. It is not restrictive, because even in the prototypical case of the kinetic Fokker-Planck equation, $m_0=m_1=1$, we have $Q=4$.
The space-time homogeneous dimension is $Q+2$, which governs the scaling of volumes and the integrability exponents in the estimates below. 

In the degenerate case $m_0<N$, the operator $\K$ is no longer uniformly parabolic but remains hypoelliptic thanks to $(\bf B)$. 

While the linear theory is now well understood, extending regularity results to nonlinear diffusion operators in the same ultraparabolic framework remains challenging. 
Degeneracy and anisotropy prevent the direct use of classical parabolic techniques, and the non-Euclidean geometry induced by the drift term requires new analytical tools adapted to the intrinsic structure of the operator. 

Building on the linear prototype discussed above, we now introduce the nonlinear ultraparabolic operator that will be the main object of our study. We consider equations of the form 
\begin{equation}\label{defL1}
\begin{split}
\L u (x,t):&=\sum_{i=1}^{m_0}\partial_{x_{i}} \left( A_i (x,t, D_{m_0}u) \right) +\sum_{i,j=1}^N b_{ij}x_j\partial_{x_i}u(x,t)-\partial_t u(x,t)\\
&\hspace{6cm}  +\sum_{i=1}^{m_0}b_i(x,t)\partial_{x_{i}} u(x,t)
=f(x,t),
\end{split}
\end{equation}
where $(x, t)\in \R^{N}\times \R$, $1\leq m_{0}\leq N$ and $D_{m_{0}}u=(\partial_{x_{1}}u, \dots, \partial_{x_{m_{0}}}u)$. 

The operator $\L$ can be regarded as a {\it nonlinear and nonhomogeneous extension} of the Kolmogorov--type operator $\K$ introduced in \eqref{defK1}. Indeed, diffusion acts only in the first $m_{0}$ spatial directions, while the remaining ones are coupled through the drift term $\sum_{i,j=1}^N b_{ij}x_j\partial_{x_i}u$ associated with the constant matrix $B=(b_{ij})$. The nonlinear functions $A_{i}(x, t, \xi)$ describe the diffusion, and are assumed to satisfy standard growth and monotonicity conditions in $\xi$, whereas the coefficients $b_{i}(x, t)$ represent lower order perturbations depending on space and time. 

For convenience, we set 
\begin{align*} 
    b(x,t):=\left(b_1(x,t),\ldots,b_{m_0}(x,t)\right)\quad \mbox{ and }\quad A(x, t, \xi)=\left(A_{1}(x, t, \xi), \dots, A_{m_{0}}(x, t, \xi)\right). 
\end{align*}
With this notation, and recalling the definition of $T$ in \eqref{eq:vf}, the operator $\L$ takes the compact form  
\begin{align} \label{compact1}
	&\L u (x,t) =\div_{m_0}(A(x,t, D_{m_0} u)) + Tu(x,t) 
        +  b(x,t) \cdot D_{m_0} u(x,t) \\
        &\qquad\quad \text{and} \quad \K u(x,t) = \Delta_{m_0}u(x,t) + T u(x,t)
        \qquad \text{with } (x,t) \in \mathbb{R}^{N+1}. \nonumber
\end{align}
This notation highlights the separation between the nonlinear diffusion, the drift induced by the constant matrix $B$, and the lower-order perturbation $b(x, t)$.

From now on, we fix a domain
\begin{align*}
\Omega=V\times W\subset \R^{m_{0}}\times \R^{N-m_{0}+1},
\end{align*}
and we assume that the lower-order coefficients satisfy:
\begin{itemize} 
\item [$(\bf L)$] $b \in L^{\infty}(\Omega)$ and $f \in L^2_{loc}(\Omega)$.
\end{itemize}
These conditions ensure that the perturbation and forcing terms are locally integrable, so that the weak formulation of the problem is well defined. 

The structure of the operator reflects the intrinsic anisotropy and degeneracy of ultraparabolic equations, and naturally arises in kinetic models and stochastic dynamics with degenerate noise. 

To deal with the nonlinear diffusion term in \eqref{defL1}, we assume that 
\begin{itemize}
\item [$(\bf A)$] $A(x, t, \xi)$ is a Carath\'eodory vector field, i.e. measurable in $(x, t)$ and continuous in $\xi$. We further require that $A(x, t, 0)=0$ for a.e. $(x, t)\in \Omega$ and that there exists a constant $\Lambda \geq 1$ such that, for a.e. $(x, t)\in \Omega$ and all $\xi_{1}, \xi_{2}\in \R^{m_{0}}$, the following inequalities hold: 
\begin{enumerate}
    \item[\textbf{(A1)}] $\displaystyle{|A(x,t,\xi_1) - A(x,t,\xi_2)| \leq \Lambda |\xi_1 - \xi_2|}$;
    \item[\textbf{(A2)}] $\displaystyle{\left( A(x,t,\xi_1) - A(x,t,\xi_2) \right) \cdot (\xi_1 - \xi_2) \geq \Lambda^{-1} |\xi_1 - \xi_2|^2}$. 
\end{enumerate}
\end{itemize}
These hypotheses ensure that $A$ is globally Lipschitz continuous and uniformly strongly monotone with respect to $\xi$, with constants independent of $(x, t)$. For an example of a possible application requiring the above assumptions, see forthcoming Subsection \ref{subs:appl}. We enlarge $\Lambda$, if necessary, so that 
$$
\|b\|_{L^{\infty}(\Omega)}\leq \Lambda. 
$$

We note that taking $\xi_2=0$ in \textbf{(A1)} and using $A(x, t, 0)=0$, we obtain 
$$
|A(x, t, \xi)| \leq \Lambda |\xi| \quad \mbox{ for a.e. } (x, t)\in \Omega \mbox{ and every } \xi \in \mathbb{R}^{m_0}. 
$$
    
Under assumptions $(\bf A)$ and $(\bf B)$, the operator $\L$ extends the kinetic framework considered in \cite{GarainNystrom, KimLeeNowak25} to a more general ultraparabolic setting.

\subsection{Main results}
We now present our main results for weak solutions to \eqref{defL1}. Throughout the paper, we suppose that the structural assumptions $(\bf A)$, $(\bf B)$, and $(\bf L)$ hold. The symbols $c$ and $C$ denote positive constants that may change from line to line, whose dependence on the parameters is specified in the corresponding statements. 

Let us denote by $H^{1}_{kin}(\Omega)$ the kinetic Sobolev space 
\begin{align*}
H^1_{kin}(\Omega) := \left\{ h \in L^2(W; H^1(V)): \, \, Th \in L^2(W; H^{-1}(V)) \right\}.
\end{align*}

\begin{definition} \label{def:weak}
A function $u \in H^1_{kin}(\Omega)$ is a weak solution to \eqref{defL1} if, for any $\varphi \in L^2(W; H^1_0(V))$ with compact support in $\Omega$, it holds 
\begin{align} \label{weak-form1}
        &- \int_\Omega A(x,t,D_{m_0}u) \cdot D_{m_0}\varphi(x,t) \, dxdt  + \int_W \langle Tu , \varphi \rangle_V \, dy \, dt  \\
        &\qquad + \int_{\Omega} b(x,t) \cdot D_{m_0}u(x,t) \varphi (x,t) \, dxdt 
        = \int_\Omega f(x,t) \varphi(x,t) \, dxdt , \nonumber
\end{align}
where $\langle \cdot, \cdot \rangle_V= \langle \cdot , \cdot \rangle_{H^{-1}(V), H^1_{0}(V)}$ is the classical duality pairing. 

A function $u \in H^1_{kin}(\Omega)$ is a weak subsolution to \eqref{defL1} if the relation \eqref{weak-form1} is satisfied with $\geq$ in place of equality for every nonnegative $\varphi \in L^2(W; H^1_0(V))$ with compact support in $\Omega$.
\end{definition}

Our first result is a localized Gehring lemma in the intrinsic geometry associated with $\K$. Let $\Q_r(z_0)$ denote an ultraparabolic cylinder of radius $r$ centered at $z_0\in \R^{N+1}$ (see \eqref{rcylind} for its precise definition). 
\begin{theorem}[Localized Gehring's lemma]\label{thm:TGehring}
    Let $\gamma>1$, $\bar{R}>0$, and let $g\in L^{q}(\Q_{\gamma \bar{R}}(\zeta))$, $h\in L^{\sigma}(\Q_{\gamma \bar{R}}(\zeta))$ be nonnegative functions, with $\sigma>q>1$. Assume that there exist $\beta>1$ and $\theta \in [0,1)$ such that 
    \begin{align}
        \label{eq:gehring1}
        \strokedint_{\Q_{R}(z_0)} g^q \, dz \leq \beta \left\{ \left(\strokedint_{\Q_{\gamma R}(z_0)} g \, dz \right)^q + \strokedint_{\Q_{\gamma R}(z_0)} h^q \, dz \right\} + \theta \strokedint_{\Q_{\gamma R}(z_0)} g^q \, dz
    \end{align}
    holds for every $R>0$ and $z_{0}\in \R^{N+1}$ such that $\Q_{\gamma R}(z_{0})\subset \Q_{\gamma \bar{R}}(\zeta)$. Then there exists $\bar{q}\in (q, \sigma]$ such that $g\in L^{p}(\Q_{\bar{R}}(\zeta))$ for every $p\in [q, \bar{q})$ and 
    \begin{align*}
    \left(\strokedint_{\Q_{\bar{R}}(\zeta)} g^{p}dz\right)^{\frac{1}{p}} \leq C \left[ \left(\strokedint_{\Q_{\gamma \bar{R}}(\zeta)} g^{q}\, dz\right)^{\frac{1}{q}} + \left(\strokedint_{\Q_{\gamma \bar{R}}(\zeta)} h^{p}\, dz\right)^{\frac{1}{p}} \right], 
    \end{align*}
    where $C=C(\beta, \theta, \gamma, q, Q, p, \bar{R})>0$.
\end{theorem}

The proof of Theorem \ref{thm:TGehring} adapts Iwaniec's approach \cite{I98} to the intrinsic cylinders associated with $\K$. In our setting, both the localization procedure and the covering argument must account for the anisotropic dilations and the non--commutative group law. 
With this aim, we first prove the intrinsic Vitali covering lemma in Theorem \ref{lemma:vitali}. We also extend the localization construction of \cite{GIM24} to the multi--step ultraparabolic setting by introducing a localization function defined through the distance associated with $\K$. 

A further feature of Theorem \ref{thm:TGehring} concerns the range of the parameter $\theta$ in \eqref{eq:gehring1}. While \cite[Theorem 1]{GIM24} requires $\theta$ to be below a suitable threshold $\theta_{0}<1$, our result holds for every $\theta \in [0, 1)$. We first establish the localized higher integrability estimate directly for $\theta=0$ in Theorem \ref{thm:G1}. Proposition \ref{prop:newG} then shows that the reverse H\"older inequality with any $\theta\in (0, 1)$ implies the corresponding inequality with $\theta=0$, with a modified constant. Combining this reduction with Theorem \ref{thm:G1}, we obtain the result for $\theta \in (0, 1)$ in Theorem \ref{thm:G2}. 
As a consequence, the formulations with $\theta=0$, with a sufficiently small positive $\theta$, and with an arbitrary $\theta \in (0, 1)$ are equivalent up to a change of constants. 

\medskip
Our second result is a Poincar\'e-type inequality for weak solutions to \eqref{defL1}. This inequality allows us to derive a reverse H\"older estimate (see \eqref{eq:Ts6-6}). We then apply Theorem \ref{thm:TGehring} to obtain higher integrability of the gradient in the diffusion directions.

Fix the structural constant $\Delta>2c^2$, where $c$ is the constant in the equivalence between the homogeneous norms considered throughout this work, see forthcoming \eqref{eq:equivalence}, which only depends on the structure of the matrix $B$ and $\kappa$, and it is independent of $R$. For $z_0\in\Omega$ and $R>0$, we set $$ z_0^+:=z_0, \qquad z_0^-:=z_0\circ(\underline 0,-2\Delta R^2), $$ and define $$ \Q^+:=\Q_R(z_0^+), \qquad \Q^-:=\Q_R(z_0^-). $$

\begin{theorem}[Poincar\'e inequality for weak solutions] \label{thm:Tpoincare} Let $\Delta>2c^2$ be the fixed structural constant introduced above. Let $u\in H^1_{\rm kin}(\Omega)$ be a weak solution to \eqref{defL1}. Then the following estimates hold. 
\begin{compactenum} 
    \item[$(P1)$] For every fixed $p\in(1,2)$, let $\widetilde\gamma_\Delta>1$ depending on $p, \kappa, B$, precisely defined in \eqref{eq:gamma}. Let $R \in (0,1)$ and $\Q_{\widetilde\gamma_\Delta R}(z_0)\Subset\Omega$, then
    \begin{align*} &\left( \strokedint_{\Q_R(z_0)} \left|u(\zeta_+)-\langle u\rangle_{\Q^-}\right|^p \,d\zeta_+ \right)^{\frac1p} \\ &\qquad\leq C_\Delta^1 R \left( \strokedint_{\Q_{\widetilde\gamma_\Delta R}(z_0)} |D_{m_0}u|^p\,dz \right)^{\frac1p} + C_\Delta^1 R^2 \left( \strokedint_{\Q_{\widetilde\gamma_\Delta R}(z_0)} |f|^p\,dz \right)^{\frac1p}, \end{align*} 
where $C_\Delta^1>0$ depends on $p,\kappa,\Lambda$ and $B$, and is independent of $z_{0}$,$R$ and $u$. 
\item[$(P2)$] For $p=2$, let $\widetilde\gamma_\Delta>1$ depending on $\kappa, B$, precisely defined in \eqref{eq:gamma} choosing 
    $p= \frac{2Q+4}{Q+4}$. Let $R \in (0,1)$ and $\Q_{\widetilde\gamma_\Delta R}(z_0)\Subset\Omega$, then
\begin{align*} &\left( \strokedint_{\Q_{\frac R2}(z_0)} \left|u(\zeta_+)-\langle u\rangle_{\Q^-}\right|^2 \,d\zeta_+ \right)^{\frac12} \\ &\qquad\leq C_\Delta^2 R \left( \strokedint_{\Q_{\widetilde\gamma_\Delta R}(z_0)} |D_{m_0}u|^2\,dz \right)^{\frac12} + C_\Delta^2 R \left( \strokedint_{\Q_{\widetilde\gamma_\Delta R}(z_0)} |f|^2\,dz \right)^{\frac12}, \end{align*} 
where $C_\Delta^2>0$ depends on $\Lambda,C_0,C_1$, introduced in \eqref{c0} and \eqref{c1}, $B$, and is independent of $z_{0}$, $R$ and $u$. \end{compactenum} \end{theorem}

The proof of assertion $(P1)$ in Theorem \ref{thm:Tpoincare} relies on the trajectory method developed in \cite{ADGLMR24}: we construct two admissible trajectories that connect points in the past cylinder $\Q^{-}$ with points in the future cylinder $\Q^{+}$ to a common point in the intermediate cylinder $\Q^{0}$.
Note that, to unify the treatment, in the present work we rely on the intrinsic geometry also for the proof of this result. If we were to consider the equivalent norm introduced in \eqref{eq:equivalence}, we would recover the same past, present and future cylinders introduced in \cite{ADGLMR24}.

These trajectories allow us to compare the values of $u$ in the two cylinders and control the oscillation using only the gradient in the diffusion directions and the source term. 
To obtain a Poincar\'e inequality with explicit dependence on the radius $R$, a key ingredient is Lemma \ref{lm:M_estim}, which ensures that the trajectories remain inside cylinders of radius $\tilde{C}_\Delta R$, with $\tilde{C}_\Delta$ independent of $R$. Compared with \cite{ADGLMR24}, the Poincar\' e inequality in $(P1)$ makes the intrinsic scaling explicit through the factors $R$ in front of the gradient and $R^{2}$ for the source terms. This control of the trajectories, combined with the explicit dependence on the radius in the Poincar\' e inequality, allows us to establish the reverse H\"older inequality for any admissible radius $r$, comparing cylinders of radii $r$ and $\widetilde{\gamma}_\Delta r$, with constants and an enlargement factor $\widetilde{\gamma}_\Delta>1$ that do not depend on $r$. This is precisely the geometric configuration required by Theorem \ref{thm:TGehring}. 

When $A(x, t, \xi)=a(x, t)\xi$, with $a$ a symmetric uniformly elliptic matrix, and $b=f=0$, equation \eqref{defL1} reduces to 
\begin{align}\label{LE}
\div_{m_{0}} (a(x, t)D_{m_{0}}u ) + \sum_{i, j=1}^{N} b_{ij}x_{j}\partial_{x_{i}} u -\partial_{t}u=0
\end{align}
which is the local linear equation considered in \cite{ADGLMR24}. In \cite[Remark 4 (4)]{ADGLMR24} the authors state that their trajectory method also yields $L^{p}$-versions of the Poincar\'e inequality. Assertion $(P1)$ establishes this estimate for every $p\in (1, 2)$, not only for weak solutions to \eqref{LE}, but also for weak solutions to the nonlinear equation \eqref{defL1}, with a diffusion fields satisfying $(\bf A)$, a lower-order drift $b\cdot D_{m_{0}}u$ and a source term $f$. 

The proof of $(P2)$ in Theorem \ref{thm:Tpoincare} requires an additional local integrability argument, since our trajectory argument yields $(P1)$ only for $p\in (1, 2)$. To this end, we first combine the Caccioppoli inequality in Proposition \ref{prop:cacc} with the Sobolev--type estimate in Theorem \ref{prop:sobolev} to obtain a local gain of integrability for weak solutions in Corollary \ref{corT1}. This corollary, combined with interpolation and an iteration argument, allows us to control the $L^{2+\frac{4}{Q}}$-norm of the solution on an inner cylinder by its $L^{\frac{2Q+4}{Q+4}}$-norm and the $L^{2}$-norm of the source term on a larger cylinder, with explicit dependence on the radii; see Lemma \ref{lem:intermediate-tool}. This estimate, combined with assertion $(P1)$ applied with exponent $\frac{2Q+4}{Q+4}$, yields assertion $(P2)$ as proved in Corollary \ref{cor:higher-p}.

\medskip
Our third main result concerns higher integrability of the gradient in the diffusion directions of weak solutions to \eqref{defL1}. For this result, we require the source term $f$ to have local integrability strictly greater than $2$.

\begin{theorem}[Higher gradient integrability for weak solutions] \label{thm:higher} Let $\Delta>2c^2$ be the fixed structural parameter introduced above. Let $\widetilde\gamma_\Delta>1$ depending on $\kappa, B$, precisely defined in \eqref{eq:gamma} with $p = \frac{2Q+4}{Q+4}$. Let $\bar R\in(0,\frac14)$ and $\zeta\in\Omega$ be such that $ \Q_{4 \widetilde\gamma_\Delta\bar R}(\zeta)\Subset\Omega.$ Let $u\in H^1_{\rm kin}(\Omega)$ be a weak solution to \eqref{defL1}. Assume in addition that $$ f\in L^{2+\delta}_{\rm loc}(\Omega) \qquad\text{for some }\delta>0. $$ Then there exists $\varepsilon_0\in(0,\delta)$ such that for every $0 < \varepsilon < \varepsilon_0$ we have $D_{m_0}u \in L^{2+\varepsilon}(\Q_{\bar R}(\zeta))$ and 
\begin{align*} &\left( \strokedint_{\Q_{\bar R}(\zeta)} |D_{m_0}u|^{2+\varepsilon}\,dz \right)^{\frac1{2+\varepsilon}} \leq C_{G}^{\frac{Q+4}{2Q+4}} \left[ \left( \strokedint_{\Q_{4 \widetilde\gamma_\Delta\bar R}(\zeta)} |D_{m_0}u|^2\,dz \right)^{\frac12} + \left( \strokedint_{\Q_{4 \widetilde \gamma_\Delta\bar R}(\zeta)} |f|^{2+\delta}\,dz \right)^{\frac1{2+\delta}} \right],
\end{align*} 
where $C_G$ is the constant defined in \eqref{CG1}.
The constant $\varepsilon$ depends on $\Lambda$, $\kappa$, 
$B$, $\delta$. \end{theorem}

We observe that, by a standard covering argument, Theorem \ref{thm:higher} ensures us that $D_{m_0}u \in L^{2+\varepsilon}_{loc}(\Omega)$.

The proof of Theorem \ref{thm:higher} combines the Caccioppoli estimate in Proposition \ref{prop:cacc} with the local integrability estimate \eqref{eq:pT2} (see the proof of Corollary \ref{cor:higher-p}). Since the gradient in \eqref{eq:pT2} appears with an exponent strictly less than $2$, we obtain the reverse H\"older inequality \eqref{eq:Ts6-6}. Applying Theorem \ref{thm:TGehring} we obtain the conclusion.  

Theorem \ref{thm:higher} extends the higher integrability result of \cite{GIM24} from linear kinetic equations to nonlinear ultraparabolic equations with the multi--step drift structure described by $(\bf B)$. Differently from the proof in \cite{GIM24}, our argument does not rely on rescaling the equation to a unit cylinder. Instead, we work directly on cylinders of arbitrary admissible radius, keeping the dependence on the radii explicit in the Caccioppoli, Sobolev and Poincar\'e estimates. 

In \cite{KimLeeNowak25}, the authors study nonlinear kinetic equations of the form
\begin{align*}
\partial_{t}u + v\cdot \nabla_{x}u - \div_{v} (a(t, x, v, \nabla_{v}u))= \mu -\div_{v}G, 
\end{align*}
where $\mu$ and $G$ are scalar and vector--valued source terms, respectively. Assuming that $a$ is continuously differentiable in the gradient variable and Dini continuous in the space variables, they obtain, for $G=0$, gradient integrability estimates in terms of the source $\mu$; see \cite[Corollary 1.13]{KimLeeNowak25}. 
Our result establishes higher integrability of $D_{m_{0}}u$ under assumption $(\bf A)$, requiring only Lipschitz continuity and strong monotonicity of $A$ in the gradient variable, with merely measurable dependence on $(x, t)$.  Moreover, we consider the more general multi--step ultraparabolic drift structure described by $(\bf B)$ and the lower--order drift term $b\cdot D_{m_{0}}u$ in nondivergence form. 

As a further consequence, the higher integrability of the gradient  in Theorem \ref{thm:higher} allows us to extend the Poincar\' e inequality beyond the exponent $2$. More precisely, Corollary \ref{cor:TP2} provides a Poincar\'e inequality for exponents $2<p<\min\{2+\frac{4}{Q}, 2+\e\}$.

\medskip
The paper is organized as follows. Section \ref{sec:preliminaries} introduces the Lie group structure and the intrinsic geometry associated with $\K$. In section \ref{sec:regularity} we establish the Caccioppoli and Sobolev--type estimates, together with a local gain of integrability for weak solutions. Section \ref{sec:gehring} is devoted to the proof of the localized Gehring lemma. Then we construct the admissible trajectories and prove the Poincar\'e inequalities in Section \ref{sec:poincare}. Finally, Section \ref{sec:higher} establishes the quantitative higher integrability estimate for the gradient and derives a Poincar\'e inequality for exponents greater than $2$.


\section{Preliminaries} \label{sec:preliminaries}
\subsection{Lie group} As firstly observed by Lanconelli and Polidoro in \cite{LP}, the suitable geometry to deal with $\L$ is given by a homogeneous Lie group structure defined on $\mathbb{R}^{N+1}$. 
Indeed, $\K$ defined in \eqref{compact1} is invariant with respect to left 
translations defined by 
\begin{equation*}
	(x,t) \circ (\xi, \tau) = (\xi + E(\tau) x, t + \tau ), \hspace{5mm} (x,t),
	(\xi, \tau) \in \R^{N+1},
\end{equation*}
where
\begin{equation*}
	E(s) = \exp (-s B), \qquad s \in \R.
\end{equation*} 
Then $\mathbb{K}=(\mathbb{R}^{N+1}, \circ)$ is a non-commutative group with zero element $0 = \underline 0 \in \R^{N+1}$ and inverse
\begin{equation*}
(x,t)^{-1} = (-E(-t)x,-t) \qquad \qquad \text{for }(x,t) \in \mathbb{R}^{N+1}.
\end{equation*}
The operator $\K$ is left invariant with respect to the Lie product $\circ$, that is for a given $\zeta \in \R^{N+1}$ 
\begin{equation*}
     \K\left( u( \z \circ z) \right)  = \left( \K u \right) \left( \z \circ z \right),
     \qquad \text{for every } z \in \R^{N+1},
\end{equation*}
for every $u$ sufficiently smooth.

Furthermore, it is known \cite[Proposition 2.2]{LP} that the operator $\K$ is invariant with respect to a family of dilations $(\delta_r)_{r>0}$ defined as 
\begin{equation*}
	\d_{r} = \text{diag} \left( r \I_{m_0}, r^3 \I_{m_1}, \ldots, r^{2\k+1} \I_{m_\k}, 
	r^2 \right), \quad  r > 0,
\end{equation*}  
where $I_{m_j}$ is the identity matrix of dimension $m_j$ for every $j=0, \ldots, \kappa$,
in the sense that for $z \in \mathbb{R}^{N+1}$
$$ \mathcal K(u\circ\delta_r)(z) = r^2(\mathcal Ku)(\delta_rz) $$
for every function $u$ sufficiently smooth. For further preliminary results, we refer the reader to \cite{AP20}.

\subsection{Norm and distance} 
Next, we introduce a suitable distance that will play a central role in the analysis to follow. Its structure is closely linked to that of the matrix $B$ defined in \eqref{B1}, and therefore to the vector fields \eqref{eq:vf} generating the stratified Lie algebra underlying the problem. 

Considering the structure of the principal part operator $\mathcal{K}$, we fall in the category studied in \cite{Hebisch}.
By \cite[Theorem 1]{Hebisch}, there exists a symmetric subadditive homogeneous norm  
\begin{align}
	\label{eq:map}
	\|\cdot\|:\mathbb R^{N+1}\to[0,+\infty)
\end{align} 
with respect to the group law $\circ$ and the family of dilations $\delta_r$. In particular, $$ \|z\|=0\Longleftrightarrow z=0, \qquad \|z^{-1}\|=\|z\|, \qquad \|\delta_rz\|=r\|z\|, $$ and $$ \|z\circ\zeta\|\leq\|z\|+\|\zeta\|. $$ For every $z_1,z_2\in\mathbb R^{N+1}$ we define $$ d(z_1,z_2):=\|z_2^{-1}\circ z_1\|. $$ Then $d$ is a left-invariant homogeneous metric on $\mathbb R^{N+1}$.

Now, for every $z_0\in\mathbb R^{N+1}$ and $r>0$, we define the $d$-ball of center $z_0$ and radius $r$ as 
\begin{align}
	\label{rcylind}
	\Q_r(z_0):=\{z\in\mathbb{R}^{N+1}:d(z_0,z)<r\}.
\end{align} 
This is an open set. Furthermore, by the left-invariance and homogeneity of $d$, for every $z_0\in\mathbb R^{N+1}$ and $r>0$ we have $$ \Q_r(z_0)=z_0\circ\delta_r(\Q_1(0)). $$ 
Also, note that there exists a constant $c>0$ such that our norm is equivalent to a quasi-norm
\begin{align} \label{eq:equivalence}
	c^{-1}\|z\|_{\mathcal K} \leq \|z\| \leq c\|z\|_{\mathcal K}, 
	\qquad z\in\mathbb R^{N+1}, 
\end{align}
where $c$ only depends on $B$ and $\kappa$, defined as 
$$ 
	\|z\|_{\mathcal K} := \sum_{j=0}^{\kappa} 
	\sum_{i=1}^{m_j} |x_i^{(j)}|^{\frac{1}{2j+1}} + |t|^{\frac12}. 
$$ 
Hence, introducing the classical family of cylinders defined through the 
above quasi-distance
$$ 
 R_r(z_0) := \left\{ z\in\mathbb R^{N+1}: \|z_0^{-1}\circ z\|_{\mathcal K}<r \right\}, 
$$ 
see for instance \cite{PP}, 
we have $$ R_{c^{-1}r}(z_0) \subset \Q_r(z_0) \subset R_{cr}(z_0). $$

\subsection{Measures and coverings}
	Since the Lebesgue measure is invariant under left translations (indeed, $\det E(t) = e^{-t \hspace{1mm} \text{\rm trace} \,B} = 1$) and $\det\delta_r=r^{Q+2}$, it follows that \begin{equation}\label{measure}
		| \Q_r(z_0) | = r^{Q+2} | \Q_1({0})|= r^{Q+2}\omega, \qquad \forall
		\ r > 0, z_0 \in \R^{N+1},
	\end{equation}
 In particular, $$ |\Q_{2r}(z_0)| = 2^{Q+2}|\Q_r(z_0)|, $$ so that the family of $d$-balls satisfies the doubling property.

Next, we recall the statement of the Lebesgue Differentiation Theorem in this setting; see, for 
instance, \cite[Theorem Appendix A.7]{AR22}.
\begin{theorem}[Generalized Lebesgue Differentiation Theorem]
	Let $f \in L^{1}(\O, dx \otimes dt)$, where $\O$ is an open subset of $\R^{N+1}$. Then for a.e. 
	$(x,t) \in \O$ 
	\begin{equation*}
		\lim \limits_{r \to 0^{+}} \strokedint \limits_{\Q_{r}(x,t)} 
		| f(y,s) - f(x,t)| \, dy \, ds = 0.
	\end{equation*}
\end{theorem}

Furthermore, a Vitali covering lemma for metric balls can be found in 
\cite[Lemma 13.2.3]{BLU}, nevertheless here we prove a more specific version of it. 
\begin{theorem}[A Vitali Lemma] \label{lemma:vitali}
    Let $\{ \Q_{r_j}(z_j) \}_{j \in J}$ be a collection of cylinders of $\mathbb{R}^{N+1}$
    with bounded radii. Then there exists a countable subcollection $\{ \Q_{r_i}(z_i) \}_{i \in I}$,
    with $I \subset J$, of disjoint cylinders such that 
    \begin{align*}
        \mathop{\cup}_{j \in J} \Q_{r_j}(z_j) \subset \mathop{\cup}_{i \in I} \Q_{5r_i}(z_i).
    \end{align*}    
\end{theorem}
\begin{proof}
    Following the classical proof of the Vitali covering lemma, see \cite[Lemma 13.2.3]{BLU}, to prove the statement it suffices to show the following property: 
    for any $z_1=(x_1, t_1), z_2=(x_2, t_2) \in \mathbb{R}^{N+1}$ 
    and $r_1, r_2 >0$,  
    \begin{align*}
        \Q_{r_1} (z_1) \cap \Q_{r_2} (z_2) \ne \emptyset \quad \text{and} \quad \frac12 r_1 \leq r_2 
        \qquad \implies \qquad \Q_{r_1} (z_1) \subset \Q_{5r_2} (z_2).
    \end{align*}
    To this end, let $z_0 = (x_0, t_0) \in  \Q_{r_1} (z_1) \cap \Q_{r_2} (z_2)$, and consider any 
    $z \in \Q_{r_1}(z_1)$. We aim to show that $z \in  \Q_{5r_2}(z_2)$. Indeed, using the triangle inequality, we have 
    \begin{align*}
        \| z_2^{-1} \circ z \| = \| z_2^{-1} \circ z_1 \circ z_1^{-1} \circ z \| 
                                &\leq \| z_2^{-1}  \circ z_1 \| + \|z_1^{-1} \circ z \| \\
                                &\leq \| z_2^{-1}  \circ z_0 \| + 
                         \| z_0^{-1}  \circ z_1 \| + \|z_1^{-1} \circ z \| \leq r_2 + r_1 + r_1 \leq 5r_2,
    \end{align*}    
    This concludes the proof.
\end{proof}

\subsection{Application}
\label{subs:appl}
We observe that, to approximate the total variation flow, Feng and Prohl \cite[p.~541, equation~(2.4)]{FengProhl2003} used the nonlinear vector field 
\begin{equation*}
A(\xi)=\delta\xi+ \frac{\xi}{\sqrt{\e^2+|\xi|^2}},\quad \mbox{ with } \delta,\e>0.
\end{equation*}
This nonlinear vector field satisfies our assumptions. 
Indeed, $A$ is a Carath\'eodory vector field and $A(0)=0$. Moreover,
\begin{equation*}
D_\xi A(\xi)=\delta I+\frac{I}{\sqrt{\e^2+|\xi|^2}}-\frac{\xi\otimes\xi}{(\e^2+|\xi|^2)^{3/2}}. 
\end{equation*}
By the Cauchy--Schwarz inequality, for every $\eta \in \R^{m_{0}}$, 
\begin{equation*}
\delta|\eta|^2\leq D_\xi A(\xi)\eta\cdot\eta\le(\delta+\e^{-1})|\eta|^2. 
\end{equation*}
Since $D_\xi A$ is symmetric, it holds 
\begin{equation*}
    |D_{\xi}A(\xi) \eta|\leq (\delta + \e^{-1})|\eta| \quad \mbox{ for every } \eta \in \R^{m_{0}}. 
\end{equation*}
Hence, for every $\xi_{1}, \xi_{2}\in \R^{m_{0}}$ 
\begin{align*}
    |A(\xi_{1})-A(\xi_{2})|&\leq \int_{0}^{1} |D_{\xi}A(\xi_{2}+s(\xi_{1}-\xi_{2}))(\xi_{1}-\xi_{2})|\, ds\\
    &\leq (\delta+\e^{-1}) |\xi_{1}-\xi_{2}|, 
\end{align*}
so \textbf{(A1)} is verified. Moreover, 
\begin{align*}
    (A(\xi_{1}) -A(\xi_{2}))\cdot (\xi_{1}-\xi_{2})&=\int_{0}^{1} D_{\xi}A(\xi_{2}+s(\xi_{1}-\xi_{2}))(\xi_{1}-\xi_{2})\cdot (\xi_{1}-\xi_{2})\, ds \\
    &\geq \delta |\xi_{1}-\xi_{2}|^{2}, 
\end{align*}
so \textbf{(A2)} is satisfied. Therefore, \textbf{(A1)} and \textbf{(A2)} hold with 
$$
\Lambda= \max\{1, \delta +\e^{-1}, \delta^{-1}\}. 
$$


\section{A priori estimates for weak solutions} \label{sec:regularity}

In this section, we establish a priori estimates for weak solutions to the nonlinear equation \eqref{defL1}. We first prove a Caccioppoli inequality and a Sobolev-type estimate for the positive part of weak subsolutions. Combining these estimates, we obtain a local higher integrability estimate for weak solutions. These results provide the analytical tools for the subsequent regularity arguments.

\subsection{Caccioppoli inequality for \texorpdfstring{$u_+$}{(u)+}}
In this subsection, we prove a Caccioppoli inequality, also known as energy estimate, for the positive part of a weak sub-solution to \eqref{defL1}.

\begin{proposition} \label{prop:cacc}
    Let $u \in H^1_{kin}(\Omega)$ be a weak subsolution to \eqref{defL1}. 
    Let $z_{0}\in \Omega$ and $r>0$ be such that $\Q_r(z_0)\Subset \Omega$. Then, for every $0 < \rho < r$, 
    \begin{align}\begin{split}\label{eq:cacc}
        &\|D_{m_{0}} u_+\|_{L^{2}(\Q_{\rho}(z_{0}))}^{2}\\
        &\leq 13 \left( \frac{C_{1}^2\Lambda^{4}}{(r-\rho)^{2}} + \Lambda^{4} + \frac{C_0 \Lambda}{\rho (r-\rho)} + \Lambda \right) \|u_{+}\|_{L^{2}(\Q_{r}(z_{0}))}^{2}+ \Lambda \|f\|_{L^{2}(\Q_{r}(z_{0}))}^{2}. 
    \end{split}\end{align}
    where $C_0, C_1$ are defined in \eqref{c0} and \eqref{c1}, respectively, and $\Lambda$ comes from assumption \textbf{(A)} chosen so that $\|b\|_{L^{\infty}(\Omega)}\leq \Lambda$.
\end{proposition}

\begin{proof}
For the sake of brevity we write $\Q_{s}\equiv \Q_{s}(z_{0})$ for any $s>0$. 
Let us choose the following cut-off function $\psi \in C^\infty_c (\Q_r)$, $0 \leq \psi \leq 1$,
    $\psi = 1$ in $\Q_\rho$, $\psi = 0 $ outside $\Q_r$, and which satisfies the following bounds
\begin{align}
    &|T\psi|\leq \frac{C_{0}}{\rho(r-\rho)},  \label{c0} \\
    &\left|\partial_{x_i^{(0)}} \psi \right| \leq \frac{C_1}{r-\rho}, \quad i=1, \ldots, m_0, \label{c1}
\end{align}
where $C_0, C_1$ are dimensional constants. 

Define the function $\varphi = u_+ \psi^2$. 
Since $u\in H^{1}_{kin}(\Omega)$ and $\psi \in C^{\infty}_{c}(\Q_{r})$, we have $\varphi \in L^2(W; H^1_0(V))$. Moreover, $\varphi$ is nonnegative and compactly supported in $\Omega$, so we can use it as test function in \eqref{weak-form1}, and we obtain
     \begin{align*} 
        &- \int_{\Q_r} A(x,t,D_{m_0}u_+) D_{m_0}(u_+ \psi^2)(x,t) \, dxdt  
        - \int_{\Q_r} u T \left( u_+ \psi^2 \right) \, dx \, dt  \\ \nonumber
        &+ \int_{\Q_r} b(x,t) \cdot D_{m_0}u_+(x,t) (u_+ \psi^2)(x,t) \, dxdt 
        - \int_{\Q_r} f(x,t) (u_+ \psi^2)(x,t) \, dxdt =: \sum_{i=1}^4 I_i \geq  0.
    \end{align*}
    Now, we deal with each term one by one, beginning with the one involving $A$. Using \textbf{(A1)}, \textbf{(A2)}, \eqref{c1}, Young's inequality with $\e_1 >0$ (that will be chosen later) and $\psi \in [0,1]$ we find  
    \begin{align} \label{eq:stima1}
    I_{1}&\leq -\int_{\Q_{r}} A(x, t, D_{m_{0}}u_{+}) \cdot D_{m_{0}}u_{+}\psi^{2}\, dxdt -2\int_{\Q_{r}} A(x, t, D_{m_{0}}u_{+}) u_{+}\, \psi D\psi \, dxdt \nonumber \\
    	   &\leq -\frac{1}{\Lambda} \int_{\Q_{r}} |D_{m_{0}}u_{+}|^{2}\psi^{2}\, dxdt + 2\int_{\Q_{r}} |A(x, t, D_{m_{0}} u_{+})| u_{+}\, \psi |D\psi|\, dxdt \nonumber \\
	   &\leq -\frac{1}{\Lambda} \int_{\Q_{r}} |D_{m_{0}}u_{+}|^{2}\psi^{2}\, dxdt + \frac{2\Lambda C_{1}}{r-\rho} \int_{\Q_{r}} |D_{m_{0}}u_{+}| u_{+}\psi \, dxdt \nonumber \\
	   &\leq \left(-\frac{1}{\Lambda} + \frac{\Lambda C_{1}\e_{1}}{r-\rho} \right) \int_{\Q_{r}} |D_{m_{0}}u_{+}|^{2}\psi^{2} \, dxdt + \frac{\Lambda C_{1}}{\e_{1}(r-\rho)} \int_{\Q_{r}} u_{+}^{2}\, dxdt.
    \end{align}

Then, in order to estimate the drift term, we proceed formally, keeping in mind that every step can be justified by a suitable double mollification procedure constructed according to the group, see 
\cite{BLU} for a suitable construction of a symmetric mollifier with respect to which the transport
operator $T$ is left invariant and \cite[Lemma 3.1]{APic} for an example of application. Hence, by \eqref{c0}
\begin{align} \label{eq:stima2} 
        I_2= - \int_{\Q_{r}} u^2_{+} \psi T\psi \, dxdt 
         \leq \frac{C_0}{\rho(r-\rho)} \int_{\Q_{r}} u^2_{+} \psi  \,dxdt
         \leq \frac{C_0}{\rho(r-\rho)} \int_{\Q_{r}} u^2_{+}\, dxdt.
\end{align}
Now, we deal with the term $I_3$, which involves the  vector field $b \in \left( L^{\infty}_{loc} (\O) \right)^{m_0}$: 
    \begin{align} \label{eq:stima3}
        I_3 
        &\leq \Lambda \int_{\Q_{r}} |D_{m_0} u_+| u_+ \psi^2 \, dxdt  \nonumber \\
        &\leq \Lambda  \left( \int_{\Q_{r}} |D_{m_{0}} u_{+}|^{2} \psi^{2}\, dxdt \right)^{\frac{1}{2}} \left(\int_{\Q_{r}} u_{+}^{2}\psi^{2}\, dxdt \right)^{\frac{1}{2}} \nonumber \\
        &\leq \frac{\e_{2}}{2} \int_{\Q_{r}} |D_{m_{0}} u_{+}|^{2} \psi^{2}\, dxdt + \frac{\Lambda^{2}}{2\e_{2}} \int_{\Q_{r}} u_{+}^{2}\psi^{2}\, dxdt \nonumber \\
        &\leq \frac{\e_{2}}{2} \int_{\Q_{r}} |D_{m_{0}} u_{+}|^{2} \psi^2 \, dxdt + \frac{\Lambda^{2}}{2\e_{2}} \int_{\Q_{r}} u_{+}^{2} \, dxdt 
    \end{align}
    by applying H\"older's inequality together with Young's inequality, for a certain $\varepsilon_2 \in (0,1)$ to be chosen later on. Lastly, analogously to the previous term, we discover
    \begin{align} 
        \label{eq:stima5}
        I_4 
        &\leq \left(\int_{\Q_{r}} f^{2}\psi^{2}\, dxdt \right)^{\frac{1}{2}} \left(\int_{\Q_{r}} u_{+}^{2}\psi^{2}\, dxdt \right)^{\frac{1}{2}} 
        \leq \frac{1}{2}\int_{\Q_{r}} f^{2}\, dxdt + \frac{1}{2}\int_{\Q_{r}} u_{+}^{2}\, dxdt.
    \end{align}
    Thus, by collecting estimates \eqref{eq:stima1}, \eqref{eq:stima2}, \eqref{eq:stima3}, and \eqref{eq:stima5}, we get 
    \begin{align*}
    &\left(\frac{1}{\Lambda} -\frac{\Lambda C_{1}\e_{1}}{r-\rho} - \frac{\e_{2}}{2}\right) \int_{\Q_{\rho}} |D_{m_{0}} u_{+}|^{2}\, dxdt \\
    &\qquad \leq \left(\frac{\Lambda C_{1}}{\e_{1}(r-\rho)} +\frac{C_0}{\rho(r-\rho)} + \frac{\Lambda^{2}}{2\e_{2}} + \frac12 \right) \int_{\Q_{r}} u_{+}^{2} \, dxdt + \frac{1}{2}\int_{\Q_{r}} f^{2}\, dxdt .
    \end{align*}
We choose     
    \begin{align*}
        \e_1 = \frac{r-\rho}{8C_1\Lambda^2}, \qquad \e_2 = \frac{1}{4\Lambda} 
    \end{align*}
   and obtain \eqref{eq:cacc}. This concludes the proof. 
\end{proof}

We point out that if $u$ is a weak solution to \eqref{defL1}, then estimate \eqref{eq:cacc} also holds with $u$ in place of $u_+$. The same conclusion holds for nonnegative weak subsolution. 

The proof also shows that the Caccioppoli inequality holds under weaker assumptions than \textbf{(A1)}--\textbf{(A2)}. Indeed, it is enough to assume that there exists a constant $\Lambda\geq 1$ such that 
\begin{equation*}
    |A(x, t, \xi)|\leq \Lambda|\xi| \quad \mbox{ and } \quad A(x, t, \xi)\cdot \xi \geq \Lambda^{-1} |\xi|^{2}, 
\end{equation*}
for a.e. $(x, t)\in \Omega$ and every $\xi \in \R^{m_{0}}$. These conditions follows by taking $\xi_{1}=\xi$ and $\xi_{2}=0$ in \textbf{(A1)}--\textbf{(A2)} and using $A(x, t, 0)=0$.

\subsection{Gain of integrability for \texorpdfstring{$u_+$}{(u)+}}
Analyzing the structures of the operator $\L$ defined in \eqref{defL1} and 
of the kinetic Sobolev space $H^1_{kin}(\Omega)$, it is clear that, due to the degeneracy in the diffusion, it is not possible to apply classical Sobolev embeddings to weak subsolutions to 
initiate the De Giorgi-Nash-Moser machinery in combination with the Caccioppoli inequality
proved in Proposition \ref{prop:cacc}. Hence, starting from the seminal paper
\cite{PP}, it is widely established that a Sobolev type inequality for weak subsolutions
to \eqref{defL1} is enough to replace a classical Sobolev embedding. 
\smallskip

Firstly, we recall some useful preliminary results, 
which are obtained as a variation of \cite[Theorem 1.4]{PDF} combined with \cite[Theorem 2.1 and Corollary 2.2]{PP}
(see also \cite{Folland}). 

\begin{proposition}
    There exists a fundamental solution $\Gamma$ to $-\K$ defined in \eqref{compact1}
    such that:
    \begin{enumerate}
        \item $\Gamma ( \cdot, \zeta) \in L^1_{loc}(\mathbb{R}^{N+1}) \cap C(\mathbb{R}^{N+1} \setminus \{ \zeta \})$
                for every $\zeta \in \mathbb{R}^{N+1}$, where $\zeta \in \mathbb{R}^{N+1}$;
        \item $\Gamma (\cdot, \zeta)$ is a solution to $- \K u =0$ in $\mathbb{R}^{N+1} \setminus \{ \zeta \}$
                for every $\zeta \in \mathbb{R}^{N+1}$;
        \item for any function $u\in L^2(\mathbb{R}^{N+1})$, recall
            $$\Gamma(u)(z):=\int_{\mathbb{R}^{N+1}} \Gamma(z,\zeta)u(\zeta) \,d\zeta,$$
            $$\Gamma(D_{m_0}u)(z):=\int_{\mathbb{R}^{N+1}} D_{m_0,\zeta}\Gamma(z,\zeta)u(\zeta) \,d\zeta,$$
            with $D_{m_0,\zeta}\Gamma$ the gradient of $\Gamma$ along the variable $\zeta$.
            Then the following estimates holds,
            \begin{align}\label{eq:est Gamma}
                   \| \Gamma(u)\|_{L^{2\tilde{m}}(\mathbb{R}^{N+1})}\leq C\|u\|_{L^{2}(\mathbb{R}^{N+1})},
            \end{align}
            \begin{align}\label{eq:est deriv Gamma}
                   \| \Gamma(D_{m_0}u)\|_{L^{2m}(\mathbb{R}^{N+1})}\leq C\|u\|_{L^{2}(\mathbb{R}^{N+1})}
            \end{align}
            with $\tilde{m}= 1+\frac{4}{Q-2}$ and $m=1+\frac{2}{Q}$.
    \end{enumerate}
\end{proposition}
Note that $\tilde{m}$ is defined only if $Q>2$, as we assume in this work, whereas for $m$ we do not have such limitations.
Now, we are in a position to prove our gain of integrability. 
\begin{theorem}
    \label{prop:sobolev}
    Let $u \in H^1_{kin}(\Omega)$ be a weak subsolution to \eqref{defL1}. 
    Let $z_{0}\in \Omega$ and $r>0$ be such that $\Q_r(z_0) \Subset \Omega$. Then, for every $0<\rho<r$, 
   \begin{align*}
        \| u_+ \|_{L^{2m}(\Q_\rho(z_0))} &\leq c \left[ \left( 1+\frac{\rho}{r-\rho} +\rho \Lambda \right) \| D_{m_0}u_+ \|_{L^2(\Q_r(z_0))}\right.\\ \nonumber
        &\qquad \qquad \left. + \frac{1}{r-\rho} \| u_+ \|_{L^2(\Q_r(z_0))}+ \rho \| f \|_{L^2(\Q_r(z_0))}\right] 
   \end{align*}
   where $m=1+\frac{2}{Q}$ and $c>0$ depends only on $\Lambda$, $C_{0}$, $C_{1}$ and the structural constants of $\K$ entering the potential estimates, and is independent of $u, r, \rho$.
\end{theorem}

\begin{proof}
For the proof of this result we refer to \cite[Theorem 3.3]{PP}. For reader's sake, here we only report the parts of the proof that change.
Representing $u$ in terms of the fundamental solution $\Gamma$, and using the same cut-off function $\psi$ as in the proof of Proposition \ref{prop:cacc} adapted to our choice for the cylinders, we get for a.e. $z\in \Q_{\rho}(z_0)$,
\begin{align*}
    u_+(z)=u_+(z)\psi(z)= &-\int_{\mathbb{R}^{N+1}} \Gamma(z,\zeta)\K (u_+\psi)(\zeta) \,d\zeta\\
     = & \int_{\mathbb{R}^{N+1}} D_{m_0,\zeta}\Gamma(z,\zeta)\cdot D_{m_0}(u_+\psi)(\zeta) \,d\zeta - \int_{\mathbb{R}^{N+1}} \Gamma(z,\zeta)T(u_+\psi)(\zeta) \,d\zeta. 
\end{align*}
Using 
$$
Tu_+=\L u_+- \div_{m_{0}} A(\cdot, D_{m_{0}}u_+) -b\cdot D_{m_{0}}u_+
$$
and integrating by parts in the diffusion variables, we obtain 
\begin{align*}
u(z)&=-\int_{\mathbb{R}^{N+1}} \Gamma(z, \zeta)\left[ \L u_+(\zeta)-b(\zeta)\cdot D_{m_{0}}u_+(\zeta)\right]\psi(\zeta)\, d\zeta \\
&\quad- \int_{\mathbb{R}^{N+1}} D_{m_0,\zeta}\Gamma(z,\zeta)\cdot \left[A(\zeta, D_{m_{0}}u_+(\zeta))-D_{m_{0}}u_+(\zeta)\right]\psi(\zeta)\, d\zeta \\
&\quad-\int_{\R^{N+1}} \Gamma(z, \zeta)A(\zeta, D_{m_{0}}u_+(\zeta))\cdot D_{m_{0}}\psi(\zeta)\, d\zeta \\
&\quad+\int_{\R^{N+1}} D_{m_{0}, \zeta}\Gamma(z, \zeta) \cdot D_{m_{0}}\psi(\zeta) u_+(\zeta)\, d\zeta -\int_{\R^{N+1}} \Gamma(z, \zeta)u_+(\zeta) T\psi(\zeta)\, d\zeta \\
&=I_{1}+I_{2}+I_{3}+I_{4}+I_{5}. 
\end{align*}
Since $u$ is a weak subsolution, $\L u_+\geq -|f|$ in the sense of distributions. Using the nonnegativity of $\Gamma$ and $\psi$, we obtain 
\begin{align*}
    I_{1}(z)&\leq \int_{\mathbb{R}^{N+1}} \Gamma(z, \zeta)\left[ b(\zeta)\cdot D_{m_{0}}u_+(\zeta)+|f(\zeta)|\right]\psi(\zeta)\, d\zeta\\
    &\leq \int_{\mathbb{R}^{N+1}} \Gamma(z, \zeta)\left[ |b(\zeta)||D_{m_{0}}u_+(\zeta)|+|f(\zeta)|\right]\psi(\zeta)\, d\zeta=J(z). 
\end{align*}
By H\"older inequality and \eqref{eq:est Gamma}
\begin{align*}
    \|J\|_{L^{2m}(\Q_{\rho})} \leq |\Q_{\rho}|^{\frac{1}{Q+2}} \|J\|_{L^{2\tilde{m}}(\Q_{\rho})}\leq C\rho \left(\Lambda \|D_{m_{0}}u_+\|_{L^{2}(\Q_{r})} +\|f\|_{L^{2}(\Q_{r})}\right)
\end{align*}
As a consequence, for a.e. $z\in \Q_{\rho}(z_{0})$, 
\begin{align*}
    u(z)\leq J(z)+ |I_{2}(z)|+|I_{3}(z)|+|I_{4}(z)|+|I_{5}(z)|. 
\end{align*}
Since the right-hand side is nonnegative, it follows that
\begin{align*}
    \|u_{+}\|_{L^{2m}(\Q_{\rho})} \leq \|J\|_{L^{2m}(\Q_{\rho})} + \sum_{i=2}^{5}\|I_{i}\|_{L^{2m}(\Q_{\rho})}. 
\end{align*}
For $I_2$, using \eqref{eq:est deriv Gamma} and 
$$
|A(\zeta, \xi)-\xi|\leq (\Lambda+1)|\xi|, 
$$
we get
 \begin{align*}
     \|I_2\|_{L^{2m}(\Q_{\rho})} \leq C\| \left[A(\cdot,D_{m_0}u_+(\cdot))- D_{m_0}u_+\right]\psi \|_{L^2(\Q_{r})}\leq C(\Lambda+1)\| D_{m_0}u_+ \|_{L^2(\Q_r)}.
 \end{align*}
For $I_3$, H\"older's inequality, \eqref{eq:est Gamma} and \textbf{(A1)} give
 \begin{align*}
     \|I_3\|_{L^{2m}(\Q_{\rho})} &\leq |\Q_{\rho}|^{\frac{1}{Q+2}} \|I_3\|_{L^{2\tilde{m}}(\Q_{\rho})} \leq C\rho \|A(\cdot,D_{m_0}u_+)\cdot D_{m_0}\psi\|_{L^{2}(\Q_{r})} \leq \frac{C\Lambda C_{1}\rho}{r-\rho} \|D_{m_0}u_+\|_{L^{2}(\Q_{r})}
 \end{align*}
 For $I_4$, using \eqref{eq:est deriv Gamma}, we obtain 
 \begin{align*}
     \|I_4\|_{L^{2m}(\Q_{\rho})}\leq C\| uD_{m_0}\psi \|_{L^2(\Q_{r})} \leq \frac{CC_{1}}{r-\rho} \|u \|_{L^2(\Q_r)}.
 \end{align*}
 And for $I_5$, H\"older's inequality, \eqref{eq:est Gamma}, and \eqref{c0} yield 
 \begin{align*}
     \|I_5\|_{L^{2m}(\Q_{\rho})} 
     \leq |\Q_{\rho}|^{\frac{1}{Q+2}} \|I_{5}\|_{L^{2\tilde{m}}(\Q_{\rho})} \leq C\rho\| u T\psi \|_{L^2(\Q_{r})} \leq \frac{CC_{0}}{r-\rho} \|u_+ \|_{L^2(\Q_r)}.
 \end{align*}
 Combining the above estimates
\begin{align*}
    \|u_{+}\|_{L^{2m}(\Q_{\rho})} \leq C \left[ \left(1+\frac{\rho}{r-\rho} + \rho \Lambda \right) \|D_{m_{0}}u_+\|_{L^{2}(\Q_{r})} + \frac{1}{r-\rho} \|u_+\|_{L^{2}(\Q_{r})} +\rho\|f\|_{L^{2}(\Q_{r})}\right]
\end{align*} 
where $C$ depends on $\Lambda, C_{0}, C_{1}$. 
\end{proof}

For completeness, we clarify the truncation argument used in the proof. Taking the positive part of a weak subsolution modifies the source term: testing the weak formulation with $F'(u) \varphi$, where $\varphi$ is nonnegative and $F$ is a smooth, convex, nondecreasing approximation of the positive part function, and passing to the limit gives 
\begin{align*}
\L u_{+}\geq f \mathbf{1}_{\{u>0\}} \geq -|f|
\end{align*}
in the sense of distributions. The identification of the diffusion field after truncation follows from $A(x, t, 0)=0$. This inequality justifies estimating the source contribution by $|f|$ in the preceding proof.

The analogous estimate for $u_{-}$ holds when $u$ is a weak supersolution, by applying the preceding argument to $-u$, with flux $\tilde{A}(x, t, \xi)=-A(x, t, -\xi)$ and source term $-f$. Consequently, for weak solutions, the estimate holds for both $u_{+}$ and $u_{-}$, and hence for $u$, possibly with a different constant. 
\smallskip

Combining the Caccioppoli inequality in Proposition \ref{prop:cacc} and the Sobolev-type estimate in Theorem \ref{prop:sobolev}, we obtain the following local higher integrability result for weak solutions. 

\begin{corollary}\label{corT1}
    Let $u\in H^{1}_{kin}(\Omega)$ be a weak solution to \eqref{defL1}. Let $z_{0}\in \Omega$ and $r>0$ be such that $\Q_{r}(z_{0})\Subset \Omega$. Then, for every $0<\rho<r$, 
    \begin{align*}
        \|u\|_{L^{2+\frac{4}{Q}}(\Q_{\rho}(z_{0}))} \leq C \left[ \max\left\{\tilde{C}_{1}\tilde{C}_{2}, \frac{1}{r-\rho}\right\} \|u\|_{L^{2}(\Q_{r})} +(\rho+\tilde{C}_{1}\Lambda^{\frac{1}{2}})\|f\|_{L^{2}(\Q_{r})}\right], 
    \end{align*}
    where 
    $$
    \tilde{C}_{1}=1+\frac{\rho}{r-\rho} +\rho \Lambda
    $$
    and
    $$
    \tilde{C}_{2}= \left( \frac{C_{1}^2\Lambda^{4}}{(r-\rho)^{2}} + \Lambda^{4} + \frac{C_0 \Lambda}{\rho (r-\rho)} + \Lambda \right)^{\frac{1}{2}}. 
    $$
    The constant $C>0$ depends only on $\Lambda$, $C_{0}$, $C_{1}$, and the structural constants of $\K$ and is independent of $u, r, \rho$. 
    In particular, 
    $$
    u\in L^{2+\frac{4}{Q}}_{loc}(\Omega). 
    $$
\end{corollary}

\begin{proof}
    For simplicity, we write $\Q_{s}=\Q_{s}(z_{0})$ for all $s>0$. Fix $0<\rho<r$ and set $R=\frac{r+\rho}{2}$. 
    Using  Theorem \ref{prop:sobolev}, Proposition \ref{prop:cacc}, and recalling that $R<r$, we obtain 
    \begin{align*}
        \|u_{+}\|_{L^{2+\frac{4}{Q}}(\Q_{\rho})} &\leq C \left[ \left( 1+\frac{\rho}{r-\rho} +\rho \Lambda \right)\|D_{m_{0}}u_{+}\|_{L^{2}(\Q_{R})} +  \frac{1}{r-\rho} \|u_{+}\|_{L^{2}(\Q_{R})} +\rho\|f\|_{L^{2}(\Q_{R})} \right] \\
        &\leq C \left[ \tilde{C}_{1} \left( \tilde{C}_{2}\|u_{+}\|_{L^{2}(\Q_{r})} +\Lambda^{\frac{1}{2}}\|f\|_{L^{2}(\Q_{r})}\right)+ \frac{1}{r-\rho} \|u_{+}\|_{L^{2}(\Q_{R})} +\rho\|f\|_{L^{2}(\Q_{R})}\right]\\
        &\leq C \left[\max\left\{\tilde{C}_{1}\tilde{C}_{2}, \frac{1}{r-\rho}\right\} \|u_{+}\|_{L^{2}(\Q_{r})} +(\rho+\tilde{C}_{1}\Lambda^{\frac{1}{2}})\|f\|_{L^{2}(\Q_{r})}\right]. 
    \end{align*}
    Applying the same argument to $u_{-}$ and recalling that $u=u_{+}-u_{-}$ we get the assertion.  
\end{proof}


\section{Localized Gehring lemma} \label{sec:gehring}
Our proof of the Gehring lemma adapts the approach of Iwaniec \cite{I98} to the ultraparabolic setting and strongly relies on the Lie group structure of $\mathbb{R}^{N+1}$. The fundamental ingredients are given by the Vitali covering lemma proved in Theorem \ref{lemma:vitali} and a suitable localization function, defined in terms of the distance from the center of the cylinder under consideration.

\subsection{Localization function}

Let $\overline R > 0$, $\gamma >1$, and $\zeta = (\xi, \tau) \in \mathbb{R}^{N+1}$. 
Throughout this section, we fix the cylinder $\Q_{\gamma \overline R}(\zeta)$. Let $\beta_{1}> \gamma>1$. 
For $z=(x,t) \in \mathbb{R}^{N+1}$, we define a localization function, in the spirit of Iwaniec \cite{I98}, as
\begin{align*}
    \psi(z) := \frac{1}{\beta_{1}} \left( \gamma \overline R - \| \zeta^{-1} \circ z \| \right)_+ ,
\end{align*}
where we recall that $\| \cdot \|$ is the norm introduced in \eqref{eq:map}

\begin{lemma}[$\psi$ and cylinders]
Let $z_0 = (x_0, t_0) \in \Q_{\gamma \overline R}(\zeta)$ and let $0<r \le \frac{\beta_{1}}{5} \psi(z_0)$. 
Then 
\[
    \Q_{5r}(z_0) \subset \Q_{\gamma \overline R}(\zeta).
\]
\end{lemma}

\begin{proof}
Fix $z_0 \in \Q_{\gamma \overline R}(\zeta)$. Then, $\|\zeta^{-1}\circ z_{0}\|<\gamma \overline{R}$, hence 
\begin{align*}
    \psi(z_{0})= \frac{1}{\beta_{1}} \left(\gamma \overline{R} - \|\zeta^{-1}\circ z_{0}\|\right). 
\end{align*} 
We aim to show that every $z \in \Q_{5r}(z_0)$ also belongs to $\Q_{\gamma \overline R}(\zeta)$.
So, let $z\in \Q_{5r}(z_{0})$. 
By definition of $\Q_{5r}(z_0)$ and $\psi(z_{0})$, we have
\begin{align}\label{z0-1z}
\| z_0^{-1} \circ z \| < 5r \le \beta_{1} \psi(z_0) = \gamma \overline R - \| \zeta^{-1} \circ z_0 \|.     
\end{align}

Applying the triangle inequality and \eqref{z0-1z}, we then obtain
\begin{align*}
    \| \zeta^{-1} \circ z \| \le \| \zeta^{-1} \circ z_0 \| + \| z_0^{-1} \circ z \|
    < \| \zeta^{-1} \circ z_0 \| + \gamma \overline R - \| \zeta^{-1} \circ z_0 \| = \gamma \overline R.
\end{align*}
Therefore, $z \in \Q_{\gamma \overline R}(\zeta)$, which concludes the proof.
\end{proof}

\begin{lemma}[Estimates for $\psi$]
    \label{lemma:estimate}
    Let $z_0 \in \Q_{\gamma \overline R}(\zeta)$ and $z \in \Q_r(z_0) \subset \Q_{\gamma \overline R}(\zeta)$ for some $r>0$. Then 
    \begin{equation*}
        |\psi(z)- \psi(z_0)|< \frac{r}{\beta_{1}}. 
    \end{equation*}
\end{lemma}
\begin{proof}
    From $z_{0}, z\in \Q_{\gamma \overline{R}}(\zeta)$ we deduce that
    \begin{align*}
        \psi(z)-\psi(z_{0})=\frac{1}{\beta_{1}}\left(\|\zeta^{-1}\circ z_{0}\|-\|\zeta^{-1}\circ z\|\right). 
    \end{align*}
    Now, 
    \begin{align*}
        \|\zeta^{-1}\circ z_{0}\|\leq \|\zeta^{-1}\circ z\|+\|z^{-1}\circ z_{0}\|,
    \end{align*}
    so
    \begin{align*}
        \psi(z)-\psi(z_{0})\leq \frac{1}{\beta_{1}}\left(\|\zeta^{-1}\circ z\|+\|z^{-1}\circ z_{0}\|-\|\zeta^{-1}\circ z\|\right)=\frac{1}{\beta_{1}}\|z^{-1}\circ z_{0}\|<\frac{r}{\beta_{1}}. 
    \end{align*}
    On the other hand, 
    \begin{align*}
        \|\zeta^{-1}\circ z\|\leq \|\zeta^{-1}\circ z_{0}\|+\|z_{0}^{-1}\circ z\|,
    \end{align*}
    so
    \begin{align*}
        \psi(z)-\psi(z_{0})\geq \frac{1}{\beta_{1}}\left(\|\zeta^{-1}\circ z_{0}\|-\|\zeta^{-1}\circ z_{0}\|-\|z_{0}^{-1}\circ z\|\right)=-\frac{1}{\beta_{1}}\|z_{0}^{-1}\circ z\|>-\frac{r}{\beta_{1}}. 
    \end{align*}
\end{proof}

Let $0<\alpha_1\leq1$, $\beta_{1}>\gamma>1$ and set 
    $$
    c_{0}=\left(\frac{1}{\alpha_{1}} + \frac{1}{\beta_{1}}\right)^{\frac{Q+2}{q}}. 
    $$
For non--negative functions $g \in L^q(\Q_{\gamma \overline R}(\zeta))$ and $h \in L^\sigma (\Q_{\gamma \overline R} (\zeta))$, with $\sigma > q > 1$, we introduce the normalized functions 
\begin{align}\label{defn:gh}
        {\bf g}(z)=\frac{|\Q_{\psi(z)}(\zeta)|^{\frac1q}}{c_0} \frac{g(z)}{\| g \|_{L^q(\Q_{\gamma\overline R}(\zeta))}}, \quad  {\bf h}(z)=\frac{|\Q_{\psi(z)}(\zeta)|^{\frac1q}}{c_0} \frac{h(z)}{\| g \|_{L^q(\Q_{\gamma\overline R}(\zeta))}}
    \end{align}
for $z\in \Q_{\gamma \bar{R}}(\zeta)$, whenever $\|g\|_{L^{q}(\Q_{\gamma \bar{R}}(\zeta))}>0$. Both functions are extended by zero outside this cylinder. Furthermore, if $\|g\|_{L^{q}(\Q_{\gamma \bar{R}}(\zeta))}=0$, we set ${\bf g}={\bf h}=0$ on $\R^{N+1}$.

\begin{lemma}[Localization]
     \label{lemma:localization} 
     Let $g, h$ and ${\bf g}, {\bf h}$ be as above. Then the following properties hold: 
    \begin{enumerate}
        \item for every $z_0 \in \Q_{\gamma \bar{R}}(\zeta)$ and every $r \geq \alpha_{1} \psi(z_0)$  such that $\Q_{ r}(z_{0})\subset \Q_{\gamma \bar{R}}(\zeta)$
    \begin{align*}
            \strokedint \limits_{\Q_r(z_0)} {\bf g}^q \, dz \leq 1;    
        \end{align*}
        \item Assume, in addition, that there exists $\beta > 1$ such that \eqref{eq:gehring1} with $\theta=0$ holds for every $R >0$ and every $z_{0}$ satisfying  $\Q_{\gamma R}(z_0) \subset \Q_{\gamma \overline R}(\zeta)$. Then, for every $z_0 \in \Q_{\gamma \bar{R}}(\zeta)$ and every    
                $r \in (0, \psi(z_0)]$ we have $\Q_{\gamma r}(z_{0})\subset \Q_{\gamma \bar{R}}(\zeta)$ and 
          \begin{align}
            \label{eq:loc2}
           \strokedint_{\Q_r(z_0)} {\bf g}^q \, dz 
           \leq \overline \beta \left\{ \left( \strokedint_{\Q_{\gamma r}(z_0)} {\bf g} \, dz \right)^q +
          \strokedint_{\Q_{\gamma r}(z_0)} {\bf h}^q \, dz \right\},
        \end{align}      
        where $\overline \beta = \left( \frac{\beta_{1}+1}{\beta_{1}-\gamma}\right)^{Q+2} \beta$.
    \end{enumerate}
\end{lemma}
\begin{proof}
We assume that $\| g \|_{L^q(\Q_{\gamma \overline R} (\zeta) )}> 0$, since otherwise both conclusions are immediate.  
    
    $(1)$ Let $z_0 \in \Q_{\gamma \overline R}(\zeta)$ and $r \geq \alpha_{1} \psi(z_0)$. Then, using \eqref{defn:gh} and \eqref{measure} we find  
    \begin{align*}
        \strokedint_{\Q_r(z_0)} {\bf g}^{q}\, dz = \frac{1}{\|g\|_{L^{q}(\Q_{\gamma \overline R}(\zeta))}^{q}}\int_{\Q_{r}(z_{0})} \frac{|\Q_{\psi(z)}(\zeta)|}{|\Q_{r}(z_{0})|} \frac{g^{q}(z)}{c_{0}^{q}}\, dz =  \frac{1}{\|g\|_{L^{q}(\Q_{\gamma \overline R}(\zeta))}^{q}}\int_{\Q_{r}(z_{0})} \left(\frac{\psi(z)}{r}\right)^{Q+2} \frac{g^{q}(z)}{c_{0}^{q}}\, dz. 
    \end{align*}
    Now, applying Lemma \ref{lemma:estimate} and recalling that $r\geq \alpha_{1}\psi(z_{0})$ we deduce that 
    \begin{align*}
        \psi(z)\leq \psi(z_{0})+\frac{r}{\beta_{1}}\leq r\left(\frac{1}{\alpha_{1}}+\frac{1}{\beta_{1}}\right).
    \end{align*} 
    This together with $c_{0}=\left(\frac{1}{\alpha_{1}}+ \frac{1}{\beta_{1}}\right)^{\frac{Q+2}{q}}$ produces
    \begin{align*}
        \left(\frac{\psi(z)}{r}\right)^{Q+2}\frac{1}{c_{0}^{q}}\leq 1,
        \quad \text{and then} \quad \strokedint \limits_{\Q_r(z_0)} {\bf g}^{q}\, dz \leq 1. 
    \end{align*}
    
    $(2)$ Let $z_0 \in \Q_{\gamma \overline R}(\zeta)$ and $r\in \left(0, \psi(z_{0})\right]$. First we prove that $\Q_{\gamma r}(z_{0})\subset \Q_{\gamma \overline{R}}(\zeta)$. Indeed, take $z\in \Q_{\gamma r}(z_{0})$, then 
    \begin{align*}
        \|\zeta^{-1}\circ z\|&\leq \|\zeta^{-1}\circ z_{0}\|+\|z_{0}^{-1}\circ z\| <\|\zeta^{-1}\circ z_{0}\|+\gamma r \leq \|\zeta^{-1}\circ z_{0}\|+\gamma \psi(z_{0})\\
        &=\|\zeta^{-1}\circ z_{0}\|+\frac{\gamma}{\beta_{1}}\left(\gamma \bar{R}- \|\zeta^{-1}\circ z_{0}\|\right)= \gamma \bar{R}- \left(1-\frac{\gamma}{\beta_{1}}\right) \left(\gamma \bar{R}- \|\zeta^{-1}\circ z_{0}\|\right)<\gamma \bar{R},
    \end{align*}
    where in the last inequality we used that $\beta_1 > \gamma$.
    Hence, $z\in \Q_{\gamma \bar{R}}(\zeta)$. 
    
    Next we show that \eqref{eq:loc2} holds true. By Lemma \ref{lemma:estimate}, for every $z\in \Q_{r}(z_{0})$, we have 
    \begin{align*}
        \psi(z)< \psi(z_{0})+ \frac{r}{\beta_{1}} \leq \left(1+ \frac{1}{\beta_{1}}\right)\psi(z_{0}), 
    \end{align*}
    so by \eqref{measure}, 
    \begin{align*}
        |\Q_{\psi(z)}(\zeta)|\leq \left(1+\frac{1}{\beta_{1}}\right)^{Q+2}|\Q_{\psi(z_{0})}(\zeta)|. 
    \end{align*}
    This, combined with \eqref{defn:gh} and \eqref{eq:gehring1} with $\theta=0$ yields
    \begin{align}\label{eqT4bis}
        \strokedint \limits_{\Q_{r}(z_{0})} {\bf g}^q\, dz 
        &\leq \frac{|\Q_{\psi(z_{0})}(\zeta)|}{c_{0}^{q} \|g\|_{L^{q}(\Q_{\gamma \overline R} (\zeta) )}^{q}} \left(1+ \frac{1}{\beta_{1}}\right)^{Q+2} \strokedint_{\Q_{r}(z_{0})} g^{q}(z)\, dz \\ \nonumber
        &\leq \frac{|\Q_{\psi(z_{0})}(\zeta)|}{c_{0}^{q} \|g\|_{L^{q}(\Q_{\gamma \overline R}(\zeta))}^{q}} \left(1+ \frac{1}{\beta_{1}}\right)^{Q+2} \beta \left[ \left(  \strokedint_{\Q_{\gamma r}(z_0)} g \, dz \right)^q +
        \strokedint_{\Q_{\gamma r}(z_0)} h^q \, dz \right].
    \end{align}

    Now we estimate each integral in the right-hand side of \eqref{eqT4bis}. 
    For every $z\in \Q_{\gamma r}(z_{0})$, applying Lemma \ref{lemma:estimate} with radius $\gamma r$, we deduce that 
    \begin{align*}
        \psi(z)>\psi(z_{0}) -\frac{\gamma}{\beta_{1}}r\geq \left(1- \frac{\gamma}{\beta_{1}}\right)\psi(z_{0}), 
    \end{align*}
    and so by \eqref{measure},  
    \begin{align}\label{eqT5}
        |\Q_{\psi(z)}(\zeta)|\geq \left(1- \frac{\gamma}{\beta_{1}}\right)^{Q+2}|\Q_{\psi(z_{0})}(\zeta)|. 
    \end{align}
    Utilizing \eqref{eqT5} and the definition of ${\bf h}$ we have 
    \begin{align}\begin{split}\label{eqT6}
        &\strokedint_{\Q_{\gamma r}(z_{0})} h^{q}(z)\, dz\leq \frac{c_{0}^{q} \|g\|_{L^{q}(\Q_{\gamma \overline R} (\zeta))}^{q}}{|\Q_{\psi(z_{0})} (\zeta)|} \left(\frac{\beta_{1}}{\beta_{1}-\gamma}\right)^{Q+2} \strokedint_{\Q_{\gamma r}(z_{0})}  {\bf h}^{q}\, dz. 
    \end{split}\end{align}
    Finally, by using \eqref{eqT5} and \eqref{defn:gh} again, we find 
    \begin{align*}
        \strokedint_{\Q_{\gamma r}(z_{0})} {\bf g}(z)\, dz \geq \frac{|\Q_{\psi(z_{0})}(\zeta)|^{\frac{1}{q}}}{c_{0}\|g\|_{L^{q}(\Q_{\gamma \overline R} (\zeta))}} \left(\frac{\beta_{1}-\gamma}{\beta_{1}}\right)^{\frac{Q+2}{q}} \strokedint_{\Q_{\gamma r}(z_{0})} g(z)\, dz,
    \end{align*}
    from which 
    \begin{align}\label{eqT7}
        \left(\strokedint_{\Q_{\gamma r}(z_{0})} g(z)\, dz\right)^{q} \leq \frac{c_{0}^{q}\|g\|_{L^{q}(\Q_{\gamma \overline R} (\zeta))}^{q}}{|\Q_{\psi(z_{0})}(\zeta)|} \left(\frac{\beta_{1}}{\beta_{1}-\gamma}\right)^{Q+2}\left( \strokedint_{\Q_{\gamma r}(z_{0})} {\bf g}(z)\, dz\right)^{q}. 
    \end{align}
    Putting \eqref{eqT6} and \eqref{eqT7} into \eqref{eqT4bis} we obtain
    \begin{align*}
        \strokedint_{\Q_{r}(z_{0})} {\bf g}^q\, dz
        &\leq \frac{|\Q_{\psi(z_{0})} (\zeta)|}{c_{0}^{q} \|g\|_{L^{q}(\Q_{\gamma \overline R} (\zeta))}^{q}} \left(1+\frac{1}{\beta_{1}}\right)^{Q+2} \beta \left[ \frac{c_{0}^{q}\|g\|_{L^{q}(\Q_{\gamma \overline R} (\zeta))}^{q}}{|\Q_{\psi(z_{0})} (\zeta)|}\left(\frac{\beta_{1}}{\beta_{1}-\gamma}\right)^{Q+2} \left(\strokedint_{\Q_{\gamma r}(z_{0})} {\bf g}(z)\, dz\right)^{q} \right. \\
        &\hspace{5cm} \left.  + \frac{c_{0}^{q} \|g\|_{L^{q}(\Q_{\gamma \overline R} (\zeta))}^{q}}{|\Q_{\psi(z_{0})} (\zeta)|} \left(\frac{\beta_{1}}{\beta_{1}-\gamma}\right)^{Q+2} \strokedint_{\Q_{\gamma r}(z_{0})} {\bf h}^{q}\, dz\right] \\
        &= \overline{\beta} \left[ \left(\strokedint_{\Q_{\gamma r}(z_{0})} {\bf g}(z)\, dz\right)^{q} + \strokedint_{\Q_{\gamma r}(z_{0})} {\bf h}^{q}\, dz \right], 
    \end{align*}
    where we set $\overline{\beta}:=\left( \frac{\beta_{1}+1}{\beta_{1}-\gamma}\right)^{Q+2} \beta$.
\end{proof}

\subsection{Covering of and reverse H\"older inequality on superlevel sets of \texorpdfstring{$g$}{g}}
A variant of the classical covering introduced in one dimension by F. Riesz, later on 
extensively used in \cite{CZ} and \cite{JN}.
\begin{lemma}
    \label{lemma:covering-super}
    Let $g \in L^q(\Q_{\gamma \overline R}(\zeta))$ be non-negative, with $q>1$, and let ${\bf g}$ be defined in \eqref{defn:gh}, and take $s>1$. 
    Then there exists an at most countable family of disjoint cylinders $\{ \Q_{r_j} (z_j) \}_{j \in J}$ such that 
    \begin{enumerate}
        \item $\Q_{r_j}(z_j) \subset \Q_{\gamma \overline R}(\zeta)$ and $r_j \leq \psi (z_j)$ for every $j \in J$;
        \item $\strokedint_{\Q_{5r_{j}}(z_{j})} {\bf g}^{q}\, dz \leq s^{q} < \strokedint_{\Q_{r_{j}}(z_{j})} {\bf g}^{q}\, dz$ for every $j \in J$;
        \item $\left( \{ {\bf g} > s \} \cap \Q_{\gamma \overline R} (\zeta) \right) \subset \mathcal{G}= \cup_j \Q_{5r_j}(z_j)$ 
            up to a set of measure zero, i.e. ${\bf g}(z) \leq s$ for almost all $z \in \Q_{\gamma \overline R}(\zeta) \setminus \mathcal{G}$.
    \end{enumerate} 
\end{lemma}

\begin{proof}
Define the superlevel set of {\bf g}: 
\begin{align} \label{eq:superlevel}
    \mathbb{G}(s)=\left\{z\in \Q_{\gamma \overline R}(\zeta)\, : \, {\bf g}(z)>s \right\}.  
\end{align}
Let $E\subset \mathbb{G}(s)$ be the set of Lebesgue points of ${\bf g}^{q}$ belonging to $\mathbb{G}(s)$, i.e. 
$$
E=\{z\in \mathbb{G}(s)\, : \, z \mbox{ is a Lebesgue point of } {\bf g}^{q}\}. 
$$ 
By Lebesgue differentiation theorem, $|\mathbb{G}(s)\setminus E|=0$. 
If $E=\emptyset$, then $|\mathbb{G}(s)|=0$, and all the conclusions hold by choosing $\mathcal{G}=\emptyset$. Hence, we may assume that $E\neq \emptyset$.  
For every $z\in E$, let us consider the set 
$$
\Gamma_{z}=\left\{ \rho>0\, : \, \Q_\rho(z) \subset \Q_{\gamma \overline R}(\zeta), \, \strokedint_{\Q_{\rho}(z)} {\bf g}^{q}\, d\sigma >s^{q}\right\}. 
$$
Let us point out that 
\begin{itemize}
    \item $\Gamma_{z}\neq \emptyset$. Indeed, for every $z\in E$, 
$$
\lim_{\rho \to 0^{+}} \strokedint_{\Q_{\rho}(z)} {\bf g}^{q} d\sigma= {\bf g}(z)^{q}>s^{q}, 
$$
so there exists $\delta(z)=\delta>0$ such that $\strokedint_{\Q_{\rho}(z)} {\bf g}^{q} d\sigma>s^{q}$ for every $\rho \in (0, \delta)$.
\item $\Gamma_{z}$ is bounded from above. Indeed, using $(1)$-Lemma \ref{lemma:localization}, and taking into account that $s>1$, we deduce that
$$
\strokedint_{\Q_{\rho}(z)} {\bf g}^{q} d\sigma \leq 1 <s^{q} \quad \mbox{ for all } \rho\geq \alpha_{1}\psi(z) \quad \mbox{ such that }\Q_{ \rho}(z)\subset \Q_{\gamma \bar{R}}(\zeta). 
$$
Therefore, $\Gamma_{z}\subset (0, \alpha_{1}\psi(z))$.
\end{itemize}
Now, denote by 
$$
r_{*}=r_{*}(z)=\sup \left\{ \rho>0 \, :  \, \Q_\rho(z) \subset \Q_{\gamma \overline R}(\zeta), \, \strokedint_{\Q_{\rho}(z)} {\bf g}^{q}\, d\sigma >s^{q}\right\}. 
$$
Since $\Gamma_{z}\subset (0, \alpha_{1}\psi(z))$, we deduce that $\alpha_{1}\psi(z)$ is an upper bound for $\Gamma_{z}$, so $r_{*}\leq \alpha_{1}\psi(z)$. Since $0<\alpha_{1}\leq 1$, we deduce $r_{*}\leq \psi(z)$. 

By the definition of sup, we can find $r=r(z)\in \Gamma_{z}$ such that 
$$
\frac{r_{*}}{5}<r \leq r_{*}.
$$
We point out that $r\leq r_{*}\leq \psi(z)$. 
Since $r \in \Gamma_{z}$, using the definition of $\Gamma_{z}$, we can say that 
$$
\strokedint_{\Q_{r}(z)}{\bf g}^{q}\, d\sigma>s^{q}. 
$$
But $5r>r_{*}$, so $5r\not\in \Gamma_{z}$, so 
$$
\strokedint_{\Q_{5r}(z)}{\bf g}^{q}\, d\sigma\leq s^{q}. 
$$
Hence, 
$$
\strokedint_{\Q_{5r}(z)}{\bf g}^{q}\, d\sigma\leq s^{q}<\strokedint_{\Q_{r}(z)}{\bf g}^{q}\, d\sigma. 
$$
Since $z\in \mathbb{G}(s)\subset \Q_{\gamma \overline R}(\zeta)$ and $0<r\leq \psi(z)$, we can use $(2)$-Lemma \ref{lemma:localization} to deduce that 
$$
\Q_{r}(z)\subset \Q_{\gamma r}(z)\subset \Q_{\gamma \bar{R}}(\zeta), 
$$
where we also take into account that $\gamma>1$. 

Note that the family $\{\Q_{r(z)}(z)\}_{z\in E}$ covers $E$ and has bounded radii since 
$$
r(z)\leq \psi(z) \leq \frac{\gamma \bar{R}}{\beta_{1}}. 
$$
By Vitali's convering lemma, there exists an at most countable subfamily of disjoint cylinders $\{\Q_{r_{j}}(z_{j})\}_{j\in J}$ such that 
$$
E\subset \bigcup_{j\in J} \Q_{5r_{j}}(z_{j})=:\mathcal{G}. 
$$
Now we verify the three assertions of the lemma. 

\noindent
$(1)$ By construction, for every $j\in J$, we have $r_{j}\leq \psi(z_{j})$. By $(2)$-Lemma \ref{lemma:localization} and recalling that $\gamma>1$, 
$$
\Q_{r_{j}}(z_{j})\subset \Q_{\gamma r_{j}}(z_{j})\subset \Q_{\gamma \bar{R}}(\zeta).
$$

\noindent
$(2)$ The choice of $r_{j}$ gives 
$$
\strokedint_{\Q_{5r_{j}}(z_{j})} {\bf g}^{q}\, dz \leq s^{q} <\strokedint_{\Q_{r_{j}}(z_{j})} {\bf g}^{q}\, dz. 
$$

\noindent
$(3)$ Since $E\subset \mathcal{G}$ and $|\mathbb{G}(s) \setminus E|=0$, we have $0\leq |\mathbb{G}(s)\setminus \mathcal{G}|\leq |\mathbb{G}(s)\setminus E|=0$, that is $|\mathbb{G}(s)\setminus \mathcal{G}|=0$, or equivalently, ${\bf g}\leq s$ almost everywhere in $\Q_{\gamma \bar{R}}(\zeta)\setminus \mathcal{G}$, proving $(3)$.
\end{proof}

Let $k\geq 1$ and let ${\bf g}$ and ${\bf h}$ be defined in \eqref{defn:gh}. Let us consider the superlevel sets of ${\bf g}$ and ${\bf h}$:
\begin{align*}
    \mathbb{G}(k)=\{z\in \Q_{\gamma \overline R}(\zeta)\, : \, {\bf g}(z)>k\} \quad \mbox{ and } 
    \quad \mathbb{H}(k)=\{z\in \Q_{\gamma \overline R}(\zeta)\, : \, {\bf h}(z)>k\}. 
\end{align*}

\begin{lemma}
    Let $g\in L^{q}(\Q_{\gamma \overline R}(\zeta))$ and $h\in L^{\sigma}(\Q_{\gamma \overline R}(\zeta))$, for some $\sigma>q>1$, be non--negative functions. Assume there exists $\beta>1$ such that \eqref{eq:gehring1} with $\theta=0$ holds for every $R>0$ and all $z_{0}\in \Q_{\gamma \overline R}(\zeta)$ such that $\Q_{\gamma R}(z_{0})\subset \Q_{\gamma \overline R}(\zeta)$. Then there exists a constant $a>1$, given in \eqref{eq:a1}, depending on $\overline \beta$ introduced in \eqref{eq:loc2}, such that for every $k \geq 1$ it holds 
    \begin{align*} 
        \int_{\mathbb{G}(k)} {\bf g}(z)^{q}\, dz \leq a k^{q-1}\int_{\mathbb{G}(k)} {\bf g}(z)\, dz + a \int_{\mathbb{H}(k)} {\bf h}(z)^{q}\, dz. 
    \end{align*}
\end{lemma}

\begin{proof}
    If $\|g\|_{L^{q}(\Q_{\gamma \bar{R}}(\zeta))}=0$, then ${\bf g}= {\bf h}=0$, and the conclusion is straightforward. Therefore, we assume that $\|g\|_{L^{q}(\Q_{\gamma \bar{R}}(\zeta))}>0$. 

    Fix $k\geq 1$ and set $s=\alpha k$, where $\alpha>1$ will be chosen later. Note that from $s>k$ it follows that $\mathbb{G}(s)\subset \mathbb{G}(k)$, so we can split $\mathbb{G}(k)$ as $\mathbb{G}(s)\cup (\mathbb{G}(k)\setminus \mathbb{G}(s))$. Hence we have 
    \begin{align}\label{eqT8}
        \int_{\mathbb{G}(k)} {\bf g}(z)^{q}\, dz = \int_{\mathbb{G}(s)} {\bf g}(z)^{q}\, dz+\int_{\mathbb{G}(k)\setminus \mathbb{G}(s)} {\bf g}(z)^{q}\, dz. 
    \end{align}
    Since ${\bf g}\leq s$ on $\mathbb{G}(k)\setminus \mathbb{G}(s)$, we obtain 
    \begin{align}\label{eqTT8}
        \int_{\mathbb{G}(k)\setminus \mathbb{G}(s)} {\bf g}(z)^{q}\, dz \leq s^{q-1}\int_{\mathbb{G}(k)\setminus \mathbb{G}(s)} {\bf g}(z)\, dz \leq (\alpha k)^{q-1} \int_{\mathbb{G}(k)} {\bf g}(z)\, dz.
    \end{align}
    In order to treat the first integral in \eqref{eqT8} we use Lemma \ref{lemma:covering-super}, since $s=\alpha k>1$. Thus there exists an at most countable family of disjoint cylinders $\{ \Q_{r_j} (z_j) \}_{j \in J}$ such that 
    \begin{enumerate}
        \item $\Q_{r_j}(z_j) \subset \Q_{\gamma \overline R}(\zeta)$ and $r_j \leq \psi (z_j)$ for every $j \in J$;
        \item $\strokedint_{\Q_{5r_j}(z_j)} {\bf g}^q \, dz \leq s^{q}<\strokedint_{\Q_{r_j}(z_j)} {\bf g}^q \, dz$ for every $j \in J$;
        \item $\mathbb{G}(s) \subset \mathcal{G}= \cup_j \Q_{5r_j}(z_j)$ up to a set of measure zero,
                i.e. ${\bf g}(z) \leq s$ for almost all $z \in \Q_{\gamma \overline R}(\zeta) \setminus \mathcal{G}$.
    \end{enumerate} 
    Using (2), (3), and $s=\alpha k$, we get:
    \begin{align*}
        \int_{\mathbb{G}(s)} {\bf g}(z)^{q}\, dz \leq \sum_{j\in J} \int_{\Q_{5r_j}(z_j)} {\bf g}(z)^{q}\, dz 
        \leq \sum_{j\in J} s^{q} |\Q_{5r_{j}}(z_{j})|= (\alpha k)^{q}\sum_{j\in J} |\Q_{5r_{j}}(z_{j})|. 
    \end{align*}
    Now, since $r_{j}\in (0, \psi(z_{j})]$, $(2)$-Lemma \ref{lemma:localization} gives $\Q_{\gamma r_{j}}(z_{j})\subset \Q_{\gamma \bar{R}}(\zeta)$ and \eqref{eq:gehring1} with $\theta=0$ holds, we have
    \begin{align*}
    s^{q}\leq \strokedint_{\Q_{r_{j}}(z_j)} {\bf g}(z)^{q}\, dz \leq \overline{\beta} 
    \left\{ \left( \strokedint_{\Q_{\gamma r_{j}}(z_{j})} {\bf g}(z)\, dz \right)^{q} 
    + \strokedint_{\Q_{\gamma r_{j}}(z_{j})} {\bf h}(z)^{q}\, dz \right\}.
    \end{align*}
    Note that $s=\alpha k$, so
    \begin{align*}
    \frac{(\alpha k)^{q}}{\overline{\beta}} |\Q_{\gamma r_{j}}(z_{j})|^{q} 
    &\leq \left( \int_{\Q_{\gamma r_{j}}(z_{j})} {\bf g}(z)\, dz \right)^{q}+ |\Q_{\gamma r_{j}}(z_{j})|^{q-1} \int_{\Q_{\gamma r_{j}}(z_{j})} 
    {\bf h}(z)^{q}\, dz.
    \end{align*}
    Recalling that when $q>1$, then
    \begin{align*}
    (A+B)^{\frac{1}{q}} \leq A^{\frac{1}{q}} + B^{\frac{1}{q}} \quad \mbox{ for all } A, B\geq 0,
    \end{align*} 
    for every $j \in J$ we have 
    \begin{align}\label{eqT9}
    \frac{\alpha k}{\overline{\beta}^{\frac{1}{q}}} |\Q_{\gamma r_{j}}(z_{j})| &\leq \int_{\Q_{\gamma r_{j}}(z_{j})} {\bf g}(z)\, dz 
    + |\Q_{\gamma r_{j}}(z_{j})|^{1-\frac{1}{q}} \left(\int_{\Q_{\gamma r_{j}}(z_{j})} {\bf h}(z)^{q}\, dz\right)^{\frac{1}{q}}.
    \end{align}
    Note that, for every $j \in J$ we have $\Q_{\gamma r_{j}}(z_{j})= (\Q_{\gamma r_{j}}(z_{j})\cap \mathbb{G}(k)) \cup (\Q_{\gamma r_{j}}(z_{j}) \cap \mathbb{G}(k)^{c})$. 
    Hence, 
    \begin{align}\begin{split}\label{eqT10}
    \int_{\Q_{\gamma r_{j}}(z_{j})} {\bf g}(z)\, dz&=\int_{\Q_{\gamma r_{j}}(z_{j})\cap \mathbb{G}(k)} {\bf g}(z)\, dz+\int_{\Q_{\gamma r_{j}}(z_{j})\cap \mathbb{G}(k)^c} {\bf g}(z)\, dz\\
    &\leq \int_{\Q_{\gamma r_{j}}(z_{j})\cap \mathbb{G}(k)} {\bf g}(z)\, dz+ k|\Q_{\gamma r_{j}}(z_{j})|.
    \end{split}\end{align}
    Then, using that ${\bf h}\leq k$ on $\Q_{\gamma r_{j}}(z_{j})\cap \mathbb{H}(k)^{c}$, and using $(A+B)^{\frac{1}{q}}\leq A+B$ for all $A, B\geq 0$ such that $A+B \geq 1$ and $q>1$, for every $j \in J$ we have 
    \begin{align}\begin{split}\label{eqT11}
    \left(\int_{\Q_{\gamma r_{j}}(z_{j})} {\bf h}(z)^{q}\, dz\right)^{\frac{1}{q}}
    &= \left(\int_{\Q_{\gamma r_{j}}(z_{j})\cap \mathbb{H}(k)} {\bf h}(z)^{q}\, dz+\int_{\Q_{\gamma r_{j}}(z_{j})\cap \mathbb{H}(k)^{c}} {\bf h}(z)^{q}\, dz \right)^{\frac{1}{q}} \\
    &\leq \left(\int_{\Q_{\gamma r_{j}}(z_{j})\cap \mathbb{H}(k)} {\bf h}(z)^{q}\, dz+ k^{q} |\Q_{\gamma r_{j}}(z_{j})| \right)^{\frac{1}{q}} \\
    &=k |\Q_{\gamma r_{j}}(z_{j})|^{\frac{1}{q}}\left(\frac{1}{k^{q} |\Q_{\gamma r_{j}}(z_{j})|}\int_{\Q_{\gamma r_{j}}(z_{j})\cap \mathbb{H}(k)} {\bf h}(z)^{q}\, dz+ 1\right)^{\frac{1}{q}}\\
    &\leq \frac{1}{k^{q-1}|\Q_{\gamma r_{j}}(z_{j})|^{1-\frac{1}{q}}} \int_{\Q_{\gamma r_{j}}(z_{j})\cap \mathbb{H}(k)} {\bf h}(z)^{q}\, dz + k|\Q_{\gamma r_{j}}(z_{j})|^{\frac{1}{q}}.
    \end{split} \end{align}
    Putting \eqref{eqT10} and \eqref{eqT11} into \eqref{eqT9} we find
    \begin{align*}
    \frac{\alpha k}{\overline{\beta}^{\frac{1}{q}}} |\Q_{\gamma r_{j}} (z_{j})| \leq \int_{\Q_{\gamma r_{j}}(z_{j})\cap \mathbb{G}(k)} {\bf g}(z)\, dz+ \frac{1}{k^{q-1}} \int_{\Q_{\gamma r_{j}}(z_{j})\cap \mathbb{H}(k)} {\bf h}(z)^{q}\, dz + 2k |\Q_{\gamma r_{j}}(z_{j})| .
    \end{align*}
    Choosing $\alpha= 4\overline{\beta}^{\frac{1}{q}}(>1)$ we find, for every $j \in J$,  
    \begin{align}\begin{split}\label{eqT13}
     |\Q_{\gamma r_{j}} (z_{j})| &\leq \frac{1}{k} \left(\int_{\Q_{\gamma r_{j}}(z_{j})\cap \mathbb{G}(k)} {\bf g}(z)\, dz+ \frac{1}{k^{q-1}} \int_{\Q_{\gamma r_{j}}(z_{j})\cap \mathbb{H}(k)} {\bf h}(z)^{q}\, dz \right).
    \end{split}\end{align}

Let $\lambda_{\gamma}= \max \{5, \gamma\}$. Since $\lambda_{\gamma}\geq 5$, we have 
\begin{align*}
\mathcal{G}= \cup_{j\in J} \Q_{5r_{j}}(z_j)\subseteq \cup_{j\in J} \Q_{\lambda_{\gamma}r_{j}}(z_{j})
\end{align*}    
 Thanks to Vitali's covering lemma, we can find an at most countable set $I\subset J$ such that $\{ \Q_{\lambda_{\gamma} r_{i}}(z_{i}) \}_{i\in I}$ are disjoint and $\mathcal{G} \subset \cup_{i\in I} \Q_{5 \lambda_{\gamma} r_{i}}(z_{i})$.  Since $\lambda_{\gamma}\geq \gamma$, also $\{\Q_{\gamma r_{i}}(z_i)\}_{i\in I}$ are disjoint. Define 
 \begin{align*}
 C_{\gamma, Q}= \left(\frac{5\lambda_{\gamma}}{\gamma}\right)^{Q+2}
 \end{align*}
 so we have $|\Q_{5\lambda_{\gamma}r_{i}}(z_i)|= C_{\gamma, Q} |\Q_{\gamma r_i}(z_i)|$. 
Let us note that by the proof of Lemma \ref{lemma:covering-super} we know that 
$$
5r_{j}>r_{*}(z_{j})= \sup \left\{ \rho>0\, : \, \strokedint_{\Q_{\rho}(z_{j})} {\bf g}^{q}\, dz > s^{q}\right\}. 
$$
Since $5\lambda_{\gamma}r_{i}\geq 5r_{i}>r_{*}(z_{i})$, we have 
$$
\strokedint_{\Q_{5\lambda_{\gamma}r_{i}}(z_{i})} {\bf g}^{q} \, dz \leq s^{q} \quad \mbox{ for every } i\in I. 
$$
Hence, from \eqref{eqT13} and recalling $|\Q_{5\lambda_{\gamma}r_{i}}(z_i)|= C_{\gamma, Q} |\Q_{\gamma r_i}(z_i)|$, we discover
\begin{align}\label{eqT14}
    \int_{\mathbb{G}(s)} {\bf g}(z)^{q}\, dz &\leq \sum_{i\in I} \int_{\Q_{5\lambda_{\gamma}r_{i}}(z_{i})} {\bf g}^{q} \, dz \leq \sum_{i\in I} s^{q} |\Q_{5\lambda_{\gamma}r_{i}}(z_{i})| \nonumber \\  
    &= (\alpha k)^{q}\sum_{i\in I} |\Q_{5\lambda_{\gamma}r_{i}}(z_{i})|=(\alpha k)^{q}C_{\gamma, Q} \sum_{i\in I} |\Q_{\gamma r_{i}}(z_{i})|  \nonumber \\ 
    &\leq  (\alpha k)^{q} C_{\gamma, Q} \sum_{i\in I} \frac{1}{k} \left(\int_{\Q_{\gamma r_{i}}(z_{i})\cap \mathbb{G}(k)} {\bf g}(z)\, dz+ \frac{1}{k^{q-1}} \int_{\Q_{\gamma r_{i}}(z_{i})\cap \mathbb{H}(k)} {\bf h}(z)^{q}\, dz \right) \nonumber \\ 
     &\leq \alpha^{q} k^{q-1} C_{\gamma, Q} \left(\int_{\mathbb{G}(k)} {\bf g}(z)\, dz+ \frac{1}{k^{q-1}} \int_{\mathbb{H}(k)} {\bf h}(z)^{q}\, dz \right).
    \end{align}
    Inserting \eqref{eqTT8} and \eqref{eqT14} into \eqref{eqT8} we find
    \begin{align*}
    \int_{\mathbb{G}(k)} {\bf g}(z)^{q}\, dz &\leq \left(\alpha^{q} C_{\gamma, Q} + \alpha^{q-1}\right) k^{q-1} \int_{\mathbb{G}(k)} {\bf g}(z)\, dz +\alpha^{q} C_{\gamma, Q} \int_{\mathbb{H}(k)} {\bf h}(z)^{q}\, dz. 
    \end{align*}
    Recalling that $\alpha= 4\overline{\beta}^{\frac{1}{q}}$, we have 
     \begin{align*}
    \int_{\mathbb{G}(k)} {\bf g}(z)^{q}\, dz &\leq \left(C_{\gamma, Q} 4^{q} \overline{\beta}+ 4^{q-1}\overline{\beta}^{1-\frac{1}{q}}\right) k^{q-1} \int_{\mathbb{G}(k)} {\bf g}(z)\, dz +C_{\gamma, Q} 4^{q}\overline{\beta} \int_{\mathbb{H}(k)} {\bf h}(z)^{q}\, dz \\
    &\leq a k^{q-1} \int_{\mathbb{G}(k)} {\bf g}(z)\, dz + a \int_{\mathbb{H}(k)} {\bf h}(z)^{q}\, dz
    \end{align*}
    where 
    \begin{align} \label{eq:a1}
        a=C_{\gamma, Q} 4^{q} \overline{\beta}+ 4^{q-1}\overline{\beta}^{1-\frac{1}{q}}>1. 
    \end{align}
This proves the claimed estimate for every $k\geq 1$ and completes the proof. 
\end{proof}

\subsection{Proof of Gehring Lemma}
The proof of Theorem \ref{thm:TGehring} follows into the following steps: we first establish the case $\theta=0$ and then extend the result to $\theta \in (0,1)$. To consider the first step, we need the following intermediate result, whose proof follows the argument of \cite[Lemma 17]{GIM24}, with our choice of $a$.  

\begin{lemma}
    \label{lem:17}
    For $p \in [q, \bar{q})$, with $\bar{q} = \min \left\{ \sigma, q + \frac{q-1}{a-1} \right\}$, it holds
    \begin{align*}
    \left( \int_{\mathbb{G}(1)} {\bf g }^p \, dz \right)^{\frac1p} \leq C_{p,q,a} \left[  \left( \int_{\mathbb{G}(1)} {\bf g }^q \, dz \right)^{\frac1q} + \left( \int_{\mathbb{H}(1)} {\bf h }^p \, dz \right)^{\frac1p} \right] ,
    \end{align*}
    with $C_{p,q,a}=\frac{2a(p-1)}{(p-1) - a (p-q)}$ and $a$ defined in \eqref{eq:a1}. 
\end{lemma}

\begin{theorem}[Localized Gehring's lemma for $\theta=0$]\label{thm:G1}
Under the assumptions of Theorem \ref{thm:TGehring} with $\theta=0$, fix $\beta_{1}>\gamma$ and $\alpha_{1}\in (0, 1]$. Then $g\in L^{p}(\Q_{\bar{R}}(\zeta))$ for every $p\in [q, \bar{q})$, where $\bar{q}=\min \{\sigma, q+\frac{q-1}{a-1}\}$ and $a>1$ is defined in \eqref{eq:a1}. Moreover, 
    \begin{align*}
    \left(\strokedint_{\Q_{\bar{R}}(\zeta)} g^{p}\,dz\right)^{\frac{1}{p}} \leq C_{G} \left[ \left(\strokedint_{\Q_{\gamma \bar{R}}(\zeta)} g^{q}\, dz\right)^{\frac{1}{q}} + \left(\strokedint_{\Q_{\gamma \bar{R}}(\zeta)} h^{p}\, dz\right)^{\frac{1}{p}} \right], 
    \end{align*}
    where $C_{G}$ is given in \eqref{CG1}.  
\end{theorem}
\begin{proof} 
Assume that $\|g\|_{L^{q}(\Q_{\gamma \bar{R}}(\zeta))}>0$, since otherwise the conclusion is immediate. 
Let $z\in \Q_{\bar{R}}(\zeta)$. We note that the localization function can be bounded as
\begin{align}\label{boundpsi}
    \frac{\gamma-1}{\beta_{1}}\bar{R}< \psi(z) \leq \frac{\gamma}{\beta_{1}}\bar{R}. 
\end{align} 
Using the definition of ${\bf g}$, see \eqref{defn:gh}, \eqref{measure} and \eqref{boundpsi} we have
\begin{align*}
    \left(\int_{\Q_{\bar{R}}(\zeta)} g^{p}\, dz \right)^{\frac{1}{p}}
    &\leq \frac{c_{0} \beta_{1}^{\frac{Q+2}{q}}}{[((\gamma-1)\bar{R})^{Q+2}\omega]^{\frac{1}{q}}} \|g\|_{L^{q}(\Q_{\gamma \bar{R}}(\zeta))}\left( \int_{\Q_{\gamma \bar{R}}(\zeta)} {\bf g}^{p}\, dz \right)^{\frac{1}{p}}. 
\end{align*}
Note that $\mathbb{G}(1)\subset \Q_{\gamma \bar{R}}(\zeta)$ by definition, see \eqref{eq:superlevel}, so we can write
\begin{align*}
    \Q_{\gamma \bar{R}}(\zeta)= \mathbb{G}(1) \cup \left( \Q_{\gamma \bar{R}}(\zeta)\setminus \mathbb{G}(1) \right)
\end{align*}
hence 
\begin{align*}
    \int_{\Q_{\gamma \bar{R}}(\zeta)} {\bf g}^{p}\, dz = \int_{\mathbb{G}(1)} {\bf g}^{p}\, dz + \int_{\Q_{\gamma \bar{R}}(\zeta)\setminus \mathbb{G}(1)} {\bf g}^{p}\, dz \leq \int_{\mathbb{G}(1)} {\bf g}^{p}\, dz + |\Q_{\gamma \bar{R}}(\zeta)|. 
\end{align*}
Therefore, using Lemma \ref{lem:17}, and recalling that $\mathbb{G}(1)\subset \Q_{\gamma \bar{R}}(\zeta)$, and $\mathbb{H}(1)\subset \Q_{\gamma \bar{R}}(\zeta)$, we find
\begin{align*}
    &\left(\int_{\Q_{\bar{R}}(\zeta)} g^{p}\, dz \right)^{\frac{1}{p}}\\
    &\leq \frac{c_{0} \beta_{1}^{\frac{Q+2}{q}}}{[((\gamma-1)\bar{R})^{Q+2}\omega]^{\frac{1}{q}}} \|g\|_{L^{q}(\Q_{\gamma \bar{R}}(\zeta))}\left[\left(\int_{\mathbb{G}(1)} {\bf g}^{p}\, dz\right)^{\frac{1}{p}} + |\Q_{\gamma \bar{R}}(\zeta)|^{\frac{1}{p}}\right] \\
    &\leq \frac{c_{0} \beta_{1}^{\frac{Q+2}{q}}}{[((\gamma-1)\bar{R})^{Q+2}\omega]^{\frac{1}{q}}} \|g\|_{L^{q}(\Q_{\gamma \bar{R}}(\zeta))} \left\{ C_{p, q, a} \left(\int_{\mathbb{G}(1)} {\bf g}^{q}\, dz\right)^{\frac{1}{q}}+ C_{p,q,a} \left(\int_{\mathbb{H}(1)} {\bf h}^{p}\, dz\right)^{\frac{1}{p}} + |\Q_{\gamma \bar{R}}(\zeta)|^{\frac{1}{p}} \right\}\\
    &\leq \frac{c_{0} \beta_{1}^{\frac{Q+2}{q}}}{[((\gamma-1)\bar{R})^{Q+2}\omega]^{\frac{1}{q}}} \|g\|_{L^{q}(\Q_{\gamma \bar{R}}(\zeta))} \left\{ C_{p, q, a} \left(\int_{\Q_{\gamma \bar{R}}(\zeta)} {\bf g}^{q}\, dz\right)^{\frac{1}{q}}+ C_{p,q,a} \left(\int_{\Q_{\gamma \bar{R}}(\zeta)} {\bf h}^{p}\, dz\right)^{\frac{1}{p}} + |\Q_{\gamma \bar{R}}(\zeta)|^{\frac{1}{p}} \right\}\\
    &=I_{1}+I_{2}+I_{3}. 
\end{align*}
Now we estimate each term in the right-hand side. 
Note that by \eqref{measure} and \eqref{boundpsi} we have 
\begin{align*}
    |\Q_{\psi(z)}(\zeta)|= (\psi(z))^{Q+2}\omega \leq \left( \frac{\gamma}{\beta_{1}}\bar{R}\right)^{Q+2}\omega. 
\end{align*}
This together with the definition of ${\bf g}$, yields
\begin{align*}
    I_{1}&=\frac{c_{0} \beta_{1}^{\frac{Q+2}{q}}}{[((\gamma-1)\bar{R})^{Q+2}\omega]^{\frac{1}{q}}} \|g\|_{L^{q}(\Q_{\gamma \bar{R}}(\zeta))} C_{p,q,a} \left(\int_{\Q_{\gamma \bar{R}}(\zeta)} \frac{|\Q_{\psi(z)}(\zeta)|}{c_{0}^{q}\|g\|^{q}_{L^{q}(\Q_{\gamma \bar{R}}(\zeta))}} g^{q}\, dz\right)^{\frac{1}{q}}\\
    &\leq \left(\frac{\gamma}{\gamma-1}\right)^{\frac{Q+2}{q}}C_{p,q,a} \left(\int_{\Q_{\gamma \bar{R}}(\zeta)} g^{q}\, dz\right)^{\frac{1}{q}}. 
\end{align*}
Similarly, using the definition of ${\bf h}$ we find
\begin{align*}
    I_{2}&\leq \left(\frac{\gamma}{\gamma-1}\right)^{\frac{Q+2}{q}}C_{p,q,a} \left(\int_{\Q_{\gamma \bar{R}}(\zeta)} h^{p}\, dz\right)^{\frac{1}{p}}. 
\end{align*}
Finally, taking into account that $\gamma>1$ and $q\leq p$ we find
\begin{align*}
    I_{3}&=\frac{c_{0}\beta_{1}^{\frac{Q+2}{q}}}{[((\gamma-1)\bar{R})^{Q+2}\omega]^{\frac{1}{q}}} [(\gamma \bar{R})^{Q+2}\omega]^{\frac{1}{p}} \left( \int_{\Q_{\gamma \bar{R}}(\zeta)} g^{q}\, dz\right)^{\frac{1}{q}} \\
    &\leq\left(\frac{\gamma}{\gamma-1}\right)^{\frac{Q+2}{q}} \frac{c_{0}\beta_{1}^{\frac{Q+2}{q}}}{[\bar{R}^{Q+2}\omega]^{\frac{1}{q}-\frac{1}{p}}}\left( \int_{\Q_{\gamma \bar{R}}(\zeta)} g^{q}\, dz\right)^{\frac{1}{q}}.
\end{align*}
Combining we find
\begin{align*}
    \left( \int_{\Q_{\bar{R}}(\zeta)} g^{p}\, dz \right)^{\frac{1}{p}} &\leq \left(\frac{\gamma}{\gamma-1}\right)^{\frac{Q+2}{q}} \left[C_{p,q,a}+\frac{c_{0}\beta_{1}^{\frac{Q+2}{q}}}{(\bar{R}^{Q+2}\omega)^{\frac{1}{q}-\frac{1}{p}}}\right] \left(\int_{\Q_{\gamma \bar{R}}(\zeta)} g^{q}\, dz \right)^{\frac{1}{q}} \\
    &\qquad + \left(\frac{\gamma}{\gamma-1}\right)^{\frac{Q+2}{q}} C_{p,q,a} \left(\int_{\Q_{\gamma \bar{R}}(\zeta)} h^{p}\, dz \right)^{\frac{1}{p}} 
\end{align*}
and taking the average we find
\begin{align*}
    \left( \strokedint_{\Q_{\bar{R}}(\zeta)} g^{p}\, dz \right)^{\frac{1}{p}} &\leq \left(\frac{\gamma^{2}}{\gamma-1}\right)^{\frac{Q+2}{q}} \left[C_{p,q,a} (\bar{R}^{Q+2}\omega)^{\frac{1}{q}-\frac{1}{p}} + c_{0}\beta_{1}^{\frac{Q+2}{q}}\right] \left(\strokedint_{\Q_{\gamma \bar{R}}(\zeta)} g^{q}\, dz \right)^{\frac{1}{q}}\\
    &\qquad + \left(\frac{\gamma^{2}}{\gamma-1}\right)^{\frac{Q+2}{q}} C_{p,q,a} \left(\strokedint_{\Q_{\gamma \bar{R}}(\zeta)} h^{p}\, dz \right)^{\frac{1}{p}}. 
\end{align*}
The assertion follows by taking 
\begin{align}\label{CG1} 
    C_{G}=\left(\frac{\gamma^{2}}{\gamma-1}\right)^{\frac{Q+2}{q}} \max \left\{C_{p,q,a} (\bar{R}^{Q+2}\omega)^{\frac{1}{q}-\frac{1}{p}} +c_{0}\beta_{1}^{\frac{Q+2}{q}}, \, C_{p,q,a}\right\}. 
\end{align}
\end{proof}

Next, we consider the case $0<\theta<1$. We show that \eqref{eq:gehring1} with $\theta \in (0, 1)$ implies the same inequality with $\theta=0$, with a modified constant. Combining this reduction with Theorem \ref{thm:G1}, we obtain higher integrability under assumption \eqref{eq:gehring1} for every $\theta\in (0, 1)$. 

\begin{proposition}\label{prop:newG}
    Let $\gamma>1$, $\bar{R}>0$, $\zeta \in \R^{N+1}$ and $q>1$. Let $g, h\in L^{q}(\Q_{\gamma \bar{R}}(\zeta))$ be nonnegative functions. Suppose that \eqref{eq:gehring1} holds with constants $\beta>1$ and $\theta \in (0,1)$ for every cylinder $\Q_{R}(z_{0})$ such that $\Q_{\gamma R}(z_{0})\subset \Q_{\gamma \bar{R}}(\zeta)$. Then there exists $\tilde{\beta}=\tilde{\beta}(\beta, \theta, \gamma, q, Q)>1$ such that
    $$
    \strokedint_{\Q_{R}(z_{0})} g^{q}\, dz \leq \tilde{\beta} \left\{\left(\strokedint_{\Q_{\gamma R}(z_{0})} g\, dz \right)^{q} + \strokedint_{\Q_{\gamma R}(z_{0})} h^{q}\, dz \right\}. 
    $$
\end{proposition}

\begin{proof}
    Fix $z_{0}\in \R^{N+1}$ and $R>0$ such that $\Q_{\gamma R}(z_{0})\subset \Q_{\gamma \bar{R}}(\zeta)$. Let $s, t>0$ such that 
    $$
    R\leq s<t\leq \gamma R
    $$
    and set $\ell= \frac{t-s}{\gamma+1}$. Then, for every $z\in \Q_{s+\ell}(z_{0})$ we have $\Q_{\gamma \ell}(z)\subset \Q_{t}(z_{0})$. Indeed, if $w\in \Q_{\gamma \ell}(z)$ then 
    $$
    \|z_{0}^{-1}\circ w\| \leq \|z_{0}^{-1}\circ z\|+\|z^{-1}\circ w\|<(s+\ell)+\gamma \ell=t. 
    $$
    Hence for every $z\in \Q_{\ell+s}(z_{0})$ it holds
    \begin{align*}
        \strokedint_{\Q_{\ell}(z)} g^q \, dw \leq \beta \left\{ \left(\strokedint_{\Q_{\gamma \ell}(z)} g \, dw \right)^q + \strokedint_{\Q_{\gamma \ell}(z)} h^q \, dw \right\} + \theta \strokedint_{\Q_{\gamma \ell}(z)} g^q \, dw.
    \end{align*}
    Now we integrate the previous inequality over $\Q_{s+\ell}(z_{0})$: 
    \begin{align}\begin{split}\label{eq:newG1} 
        \int_{\Q_{s+\ell}(z_{0})} \left(\strokedint_{\Q_{\ell}(z)} g^{q}\, dw \right) \, dz &\leq \beta \int_{\Q_{s+\ell}(z_{0})} \left(\strokedint_{\Q_{\gamma \ell}(z)} g \, dw \right)^q \, dz + \beta \int_{\Q_{s+\ell}(z_{0})} \left( \strokedint_{\Q_{\gamma \ell}(z)} h^q \, dw\right)\, dz \\
        &\quad +\theta \int_{\Q_{s+\ell}(z_{0})} \left(\strokedint_{\Q_{\gamma \ell}(z)} g^q \, dw\right)\, dz \\
        &=I_{1}+I_{2}+I_{3}. 
    \end{split}\end{align}
    Note that, by \eqref{measure},
    \begin{equation}\label{eq:newG2}
    \int_{\Q_{s+\ell}(z_{0})} \left(\strokedint_{\Q_{\ell}(z)} g^{q}\, dw \right) \, dz= \frac{1}{\omega \ell^{Q+2}} \int_{\Q_{s+\ell}(z_{0})} \int_{\Q_{\ell}(z)} g^{q}\, dw \, dz.  
    \end{equation}
    For any $z\in \Q_{s+\ell}(z_{0})$, it holds $\Q_{\ell}(z)\subset \Q_{\gamma \ell}(z)\subset \Q_{t}(z_{0})$. So we can write
    $$
    \int_{\Q_{\ell}(z)} g(w)^{q}\, dw= \int_{\Q_{t}(z_{0})} g(w)^{q} 1_{\{\|z^{-1}\circ w\|<\ell\}}\, dw.
    $$
    Note that $g(w)^{q} 1_{\{\|z^{-1}\circ w\|<\ell\}}$ is measurable and nonnegative, so the right-hand side of \eqref{eq:newG2} becomes
    \begin{align*}
    \frac{1}{\omega \ell^{Q+2}} \int_{\Q_{s+\ell}(z_{0})} \int_{\Q_{\ell}(z)} g(w)^{q}\, dw \, dz&= \frac{1}{\omega \ell^{Q+2}} \int_{\Q_{s+\ell}(z_{0})} \int_{\Q_{t}(z_{0})} g(w)^{q} 1_{\{\|z^{-1}\circ w\|<\ell\}}\, dw \, dz\\
    &=\frac{1}{\omega \ell^{Q+2}} \int_{\Q_{t}(z_{0})}  \int_{\Q_{s+\ell}(z_{0})} g(w)^{q} 1_{\{\|z^{-1}\circ w\|<\ell\}}\, dz \, dw\\
    &= \frac{1}{\omega \ell^{Q+2}} \int_{\Q_{t}(z_{0})} g(w)^{q} \left(\int_{\Q_{s+\ell}(z_{0})} 1_{\{\|z^{-1}\circ w\|<\ell\}}\, dz\right) \, dw. 
    \end{align*}
    Taking into account that $\|z^{-1}\circ w\|= \|w^{-1}\circ z\|$, we find that 
    $$
    \int_{\Q_{s+\ell}(z_{0})} 1_{\{\|z^{-1}\circ w\|<\ell\}}\, dz= \int_{\Q_{s+\ell}(z_{0})} 1_{\Q_{\ell}(w)}(z)\, dz= |\Q_{s+\ell}(z_{0})\cap \Q_{\ell}(w)|.
    $$
    So we have
    \begin{align}\begin{split}\label{eq:newG3}
    \int_{\Q_{s+\ell}(z_{0})} \left(\strokedint_{\Q_{\ell}(z)} g^{q}\, dw \right) \, dz &= \frac{1}{\omega \ell^{Q+2}} \int_{\Q_{t}(z_{0})} g(w)^{q} |\Q_{s+\ell}(z_{0})\cap \Q_{\ell}(w)| \,dw\\
    &\geq \frac{1}{\omega \ell^{Q+2}} \int_{\Q_{s}(z_{0})} g(w)^{q} |\Q_{s+\ell}(z_{0})\cap \Q_{\ell}(w)| \,dw.
    \end{split}\end{align}
    where we use the fact that since $s<t$ then $\Q_{s}(z_{0})\subset \Q_{t}(z_{0})$. 
    Let us observe that if $z\in \Q_{\ell}(w)$, with $w\in \Q_{s}(z_{0})$, then 
    $$
    \|z_{0}^{-1} \circ z\|\leq \|z_{0}^{-1}\circ w\|+\|w^{-1}\circ z\|<s+\ell, 
    $$
    so $\Q_{\ell}(w)\subset \Q_{s+\ell}(z_{0})$. Hence $|\Q_{s+\ell}(z_{0})\cap \Q_{\ell}(w)|=|\Q_{\ell}(w)|= \omega \ell^{Q+2}$. This, together with \eqref{eq:newG3}, yields
    \begin{equation}\label{eq:newG4}
    \int_{\Q_{s+\ell}(z_{0})} \left(\strokedint_{\Q_{\ell}(z)} g^{q}\, dw \right) \, dz \geq \int_{\Q_{s}(z_{0})} g(w)^{q}\, dw.
    \end{equation}
    Next we consider $I_{1}$, $I_{2}$ and $I_{3}$ in \eqref{eq:newG1}. Proceeding as before we find
    \begin{align}\label{eq:newG5}
        I_{2}&=\frac{\beta}{\omega (\gamma \ell)^{Q+2}} \int_{\Q_{s+\ell}(z_{0})} \int_{\Q_{t}(z_{0})} h(w)^{q}\,1_{\{\|z^{-1}\circ w\|<\gamma \ell\}} dw\, dz \nonumber\\
        &=\frac{\beta}{\omega (\gamma \ell)^{Q+2}} \int_{\Q_{t}(z_{0})} h(w)^{q} \left( \int_{\Q_{s+\ell}(z_{0})} 1_{\{\|w^{-1}\circ z\|<\gamma \ell\}}\,dz \right) dw \nonumber\\
        &=\frac{\beta}{\omega (\gamma \ell)^{Q+2}} \int_{\Q_{t}(z_{0})} h(w)^{q} |\Q_{s+\ell}(z_{0})\cap \Q_{\gamma \ell}(w)| \, dw \nonumber\\
        &\leq \frac{\beta}{\omega (\gamma \ell)^{Q+2}} \int_{\Q_{t}(z_{0})} h(w)^{q} |\Q_{\gamma \ell}(w)|\, dw 
        =\beta \int_{\Q_{t}(z_{0})} h(w)^{q} \, dw. 
    \end{align}
 Similarly as for the estimate for $I_{2}$, but considering the function $g$ in place of $h$, we find 
    \begin{align}\label{eq:newG6}
        I_{3}\leq \theta \int_{\Q_{t}(z_{0})} g(w)^{q} \, dw. 
    \end{align}
    Finally, we consider $I_{1}$. Since $\Q_{\gamma \ell}(z)\subset \Q_{t}(z_{0})$ and $g\geq 0$ we have
    $$
    \strokedint_{\Q_{\gamma \ell}(z)} g(w) dw\leq \frac{1}{\omega (\gamma \ell)^{Q+2}} \int_{\Q_{t}(z_{0})} g(w)\, dw,
    $$
    so
    \begin{align*}
        I_{1}&= \beta \int_{\Q_{s+\ell}(z_{0})} \left(\strokedint_{\Q_{\gamma \ell}(z)} g(w) dw\right) \left(\strokedint_{\Q_{\gamma \ell}(z)} g(w) dw\right)^{q-1}dz \nonumber\\
        &\leq \beta \int_{\Q_{s+\ell}(z_{0})} \left(\strokedint_{\Q_{\gamma \ell}(z)} g(w) dw\right) \left(\frac{1}{\omega (\gamma \ell)^{Q+2}} \int_{\Q_{t}(z_{0})} g(w)\, dw\right)^{q-1}\, dz \nonumber\\
        &=\frac{\beta}{(\omega (\gamma \ell)^{Q+2})^{q-1}} \left(\int_{\Q_{t}(z_{0})} g(w)\, dw\right)^{q-1} \int_{\Q_{s+\ell}(z_{0})} \left(\strokedint_{\Q_{\gamma \ell}(z)} g(w) dw\right)\, dz \nonumber\\
        &=\frac{\beta}{(\omega (\gamma \ell)^{Q+2})^{q-1}} \left(\int_{\Q_{t}(z_{0})} g(w)\, dw\right)^{q-1} \int_{\Q_{s+\ell}(z_{0})} \left(\frac{1}{\omega (\gamma \ell)^{Q+2}}\int_{\Q_{\gamma \ell}(z)} g(w) dw\right)\, dz \nonumber\\
        &=\frac{\beta}{(\omega (\gamma \ell)^{Q+2})^{q}} \left(\int_{\Q_{t}(z_{0})} g(w)\, dw\right)^{q-1} \int_{\Q_{t}(z_{0})} g(w) |\Q_{s+\ell}(z_{0})\cap \Q_{\gamma\ell}(w)|\, dw \nonumber\\
        &\leq \frac{\beta}{(\omega (\gamma \ell)^{Q+2})^{q-1}} \left(\int_{\Q_{t}(z_{0})} g(w)\, dw\right)^{q}.
    \end{align*}
    Now, using the definition of $\ell$ we can see that 
    $$
    \frac{\beta}{(\omega (\gamma \ell)^{Q+2})^{q-1}}= \frac{\beta}{\omega^{q-1}} \left(\frac{\gamma+1}{\gamma}\right)^{(Q+2)(q-1)} \frac{1}{(t-s)^{(Q+2)(q-1)}}. 
    $$
    Hence
    \begin{equation}\label{eq:newG7}
        I_{1}\leq \frac{\beta}{\omega^{q-1}} \left(\frac{\gamma+1}{\gamma}\right)^{(Q+2)(q-1)} \frac{1}{(t-s)^{(Q+2)(q-1)}}\left(\int_{\Q_{t}(z_{0})} g(w)\, dw\right)^{q}.
    \end{equation}    
    Combining \eqref{eq:newG1} together with \eqref{eq:newG4}, \eqref{eq:newG5}, \eqref{eq:newG6} and \eqref{eq:newG7}, and taking into account that $t\leq \gamma R$, so $\Q_{t}(z_{0})\subset \Q_{\gamma R}(z_{0})$ we get
    \begin{align}\begin{split}\label{eq:newG8}
    \int_{\Q_{s}(z_{0})} g(w)^{q}\, dw&\leq \frac{\beta}{\omega^{q-1}} \left(\frac{\gamma+1}{\gamma}\right)^{(Q+2)(q-1)} \frac{1}{(t-s)^{(Q+2)(q-1)}}\left(\int_{\Q_{\gamma R}(z_{0})} g(w)\, dw\right)^{q} \\
    &+ \beta \int_{\Q_{\gamma R}(z_{0})} h(w)^{q} \, dw + \theta \int_{\Q_{t}(z_{0})} g(w)^{q} \, dw.
    \end{split}\end{align}
    Let us denote 
    \begin{align*}
    &f(s)=\int_{\Q_{s}(z_{0})} g^{q}\, dw, \\
    &A=\frac{\beta}{\omega^{q-1}} \left(\frac{\gamma+1}{\gamma}\right)^{(Q+2)(q-1)} \left(\int_{\Q_{\gamma R}(z_{0})} g(w)\, dw\right)^{q}, \\
    &\mu= (Q+2)(q-1), \\
    &B=\beta \int_{\Q_{\gamma R}(z_{0})} h(w)^{q} \, dw. 
    \end{align*}
    Then, \eqref{eq:newG8} becomes
    $$
    f(s)\leq A (t-s)^{-\mu}+B+\theta f(t) \quad \mbox{ for all } R\leq s<t\leq \gamma R,  
    $$
    so we can use \cite[Lemma 1.1]{GiaGiu} and we deduce that there exists $c=c(\mu, \theta)\geq 1$ such that 
    $$
    f(s)\leq c [A(t-s)^{-\mu}+B]. 
    $$
    Choosing $s=R$ and $t=\gamma R$, we find
    $$
    f(R)\leq c \left[\frac{A}{((\gamma-1)R)^{\mu}}+B\right], 
    $$
    that is
    \begin{align*}
        \int_{\Q_{R}(z_{0})} g^{q}\, dw&\leq c \left[ \frac{1}{((\gamma-1)R)^{(Q+2)(q-1)}} \frac{\beta}{\omega^{q-1}} \left(\frac{\gamma+1}{\gamma}\right)^{(Q+2)(q-1)} \left(\int_{\Q_{\gamma R}(z_{0})} g(w)\, dw\right)^{q}\right. \\
        &\left.\qquad +\beta \int_{\Q_{\gamma R}(z_{0})} h(w)^{q} \, dw\right]
    \end{align*}
    Dividing both sides by $|\Q_{R}(z_{0})|=\omega R^{Q+2}$ we find
    \begin{align*}
        \strokedint_{\Q_{R}(z_{0})} g^{q}\, dw&\leq c \left[ \frac{1}{((\gamma-1)R)^{(Q+2)(q-1)}} \frac{\beta}{\omega^{q-1}} \left(\frac{\gamma+1}{\gamma}\right)^{(Q+2)(q-1)} \frac{1}{|\Q_{R}(z_{0})|}\left(\int_{\Q_{\gamma R}(z_{0})} g(w)\, dw\right)^{q}\right. \\
        &\left.\qquad +\frac{\beta}{|\Q_{R}(z_{0})|} \int_{\Q_{\gamma R}(z_{0})} h(w)^{q} \, dw\right]\\
        &=c\left[ \beta \gamma^{Q+2} \left(\frac{\gamma+1}{\gamma-1}\right)^{(Q+2)(q-1)} \left(\strokedint_{\Q_{\gamma R}(z_{0})} g(w)\, dw \right)^{q} +\beta \gamma^{Q+2} \strokedint_{\Q_{\gamma R}(z_{0})} h(w)^{q} \, dw\right]\\
        &\leq \tilde{\beta} \left[ \left(\strokedint_{\Q_{\gamma R}(z_{0})} g\, dw\right)^{q}+ \strokedint_{\Q_{\gamma R}(z_{0})} h^{q}\, dw \right]
    \end{align*}
    where we put 
    $$
    \tilde{\beta}= c\beta \gamma^{Q+2}\left(\frac{\gamma+1}{\gamma-1}\right)^{(Q+2)(q-1)} >1. 
    $$
    This concludes the proof. 
\end{proof}

\begin{theorem}[Localized Gehring's lemma for $\theta \in (0, 1)$]\label{thm:G2}
Under the assumptions of Theorem \ref{thm:TGehring} with $\theta \in (0,1)$, there exists $\bar{q}\in (q, \sigma]$ such that $g\in L^{p}(\Q_{\bar{R}}(\zeta))$ for every $p\in [q, \bar{q})$ and 
    \begin{align}\label{eq:newG10-cor}
    \left(\strokedint_{\Q_{\bar{R}}(\zeta)} g^{p}dz\right)^{\frac{1}{p}} \leq C \left[ \left(\strokedint_{\Q_{\gamma \bar{R}}(\zeta)} g^{q}\, dz\right)^{\frac{1}{q}} + \left(\strokedint_{\Q_{\gamma \bar{R}}(\zeta)} h^{p}\, dz\right)^{\frac{1}{p}} \right], 
    \end{align}
    where $C=C(\beta, \theta, \gamma, q, Q, p, \bar{R})>0$. 
\end{theorem}
\begin{proof}
    Since $\Q_{\gamma \bar{R}}(\zeta)$ has finite measure, $h\in L^{\sigma}(\Q_{\gamma \bar{R}}(\zeta))$ and $\sigma>q$, by H\"older's inequality we have 
    $$
    \|h\|_{L^{q}(\Q_{\gamma \bar{R}}(\zeta))}\leq |\Q_{\gamma \bar{R}}(\zeta)|^{\frac{1}{q}-\frac{1}{\sigma}} \|h\|_{L^{\sigma}(\Q_{\gamma \bar{R}}(\zeta))}, 
    $$
    so, $h\in L^{q}(\Q_{\gamma \bar{R}}(\zeta))$. Since \eqref{eq:gehring1} holds, we can apply Proposition \ref{prop:newG} and we find $\tilde{\beta}>1$ such that 
    $$
    \strokedint_{\Q_{R}(z_{0})} g^{q}\, dz \leq \tilde{\beta} \left\{\left(\strokedint_{\Q_{\gamma R}(z_{0})} g\, dz \right)^{q} + \strokedint_{\Q_{\gamma R}(z_{0})} h^{q}\, dz \right\}
    $$
    for every cylinder satisfying $\Q_{\gamma R}(z_{0})\subset \Q_{\gamma \bar{R}}(\zeta)$. 
    Choose $\alpha_{1}=1$ and $\beta_{1}=2\gamma$. The previous inequality is \eqref{eq:gehring1} with $\theta=0$ and $\tilde{\beta}$ in place of $\beta$. Hence, applying Theorem \ref{thm:G1} we find $g\in L^{p}(\Q_{\bar{R}}(\zeta))$ for every $p\in [q, \bar{q})$ where $\bar{q}=\min\{ \sigma, q+\frac{q-1}{a_{*}-1}\}>q$ and $a_{*}>1$ is given in \eqref{eq:a1} with $\alpha_{1}=1$, $\beta_{1}=2\gamma$ and $\tilde{\beta}$ in place of $\beta$. Moreover, Theorem \ref{thm:G1} yields estimate \eqref{eq:newG10-cor}, with $C$ given by \eqref{CG1} evaluated with $\alpha_{1}=1$, $\beta_{1}=2\gamma$ and $\tilde{\beta}$ in place of $\beta$. Since $\tilde{\beta}$ depends only on $\beta, \theta, \gamma, q, Q$, we obtain $C=C(\beta, \theta, \gamma, q, Q, p, \bar{R})$. This completes the proof. 
\end{proof}

\begin{proof}[Proof of Theorem \ref{thm:TGehring}]
The proof follows by combining the case $\theta=0$ obtained in Theorem \ref{thm:G1} with the case $\theta \in (0, 1)$ established in Theorem \ref{thm:G2}. 
\end{proof}


\section{Poincar\'e inequality for weak subsolutions and gradient integrability estimates}
\label{sec:poincare}

In order to prove a Poincar\'e inequality for weak subsolutions to \eqref{defL1}, we adapt the approach of \cite{ADGLMR24} to the nonlinear ultraparabolic setting. Our quantitative estimate relates the integral of the positive part of the difference between the function and its average in the past, evaluated in the future. 
More precisely, it takes the form 
\begin{equation*}
  \int_{Q^+} \left( u - \frac{1}{|Q^-|} \int_{Q^-} u \right)_+ \lesssim \int_\Omega |D_{m_0} u|,
\end{equation*}
where $Q^-,Q^+$ are two disjoint cylinders contained in the open domain $\Omega \subseteq \mathbb{R}^{N+1}$, with $Q^+$ obtained from $Q^-$ by a forward translation in time. Here, the notation $\lesssim$ indicates that the inequality holds up to a universal constant $C$. 

Our approach links the past and future cylinders by connecting any pair of points in them via a special type of curve, called an {\it admissible trajectory}. Chow's lemma, see \cite[Theorem 19.1.3]{BLU}, guarantees that, in the Lie group $(\mathbb{R}^{N+1}, \circ)$, any two points can be connected by such a trajectory. This ensures that even in our nonlinear setting, we can use the same kind of trajectory introduced in \cite[Section 2]{ADGLMR24} for the linear case (see \eqref{defK1}).

To formalize the setting, we recall the definition of the past, the present and the future cylinder already considered in the Introduction of this work.  
For $z_0\in\Omega$ and $R>0$, we set $$ z_0^+:=z_0, \qquad z_0^0:=z_0\circ(\underline 0,-\Delta R^2), \qquad z_0^-:=z_0\circ(\underline 0,-2\Delta R^2), $$
where $ \Delta>2c^2$ is a fixed positive constant, independent of $R$, where $c$ is the constant in the equivalence between $\|\cdot\|$ and $\|\cdot\|_{\mathcal K}$ in \eqref{eq:equivalence}, and define 
\begin{align} \label{eq:cyl-p} \Q^+:=\Q_R(z_0^+), \qquad \Q^0:=\Q_R(z_0^0), \qquad \Q^-:=\Q_R(z_0^-). \end{align}
By the equivalence between $\|\cdot\|$ and $\|\cdot\|_{\mathcal K}$, every point in a ball of radius $R$ has time component within $c^2R^2$ of the time component of its center. Since $\Delta>2c^2$, for every $\zeta_\pm := (\xi_\pm, \tau_\pm) \in\Q^\pm$ and $\zeta_0:= (\xi_0, \tau_0) \in\Q^0$ we have \begin{align}\label{eq:delta-Delta} 
    c_\Delta:=\Delta-2c^2, \qquad C_\Delta:=\Delta+2c^2, \qquad c_\Delta R^2 \leq |\tau_0-\tau_\pm| \leq C_\Delta R^2. \end{align}

For the reader's convenience, we also provide a sketch of the construction of the admissible trajectories, highlighting their most important features for the forthcoming proof of Theorem \ref{thm:poincare}. For additional details, we refer to \cite{ADGLMR24}. 

Given three points $\zeta_+ =(\xi_+, \tau_+) \in \Q^+$, $\zeta_0 =(\xi_0, \tau_0) \in \Q^0$, and 
$\zeta_-=(\xi_-, \tau_-) \in \Q^-$, we aim to construct two admissible curves
\begin{align*}
s \mapsto \Gamma_+(s), \qquad s \mapsto \Gamma_-(s), \qquad s \in [0,1],
\end{align*}
which connect $\zeta_+$ and $\zeta_-$ to $\zeta_0$, respectively. More precisely, the curves are required to satisfy
\begin{align}\label{Gamma+}
\Gamma_+(s) = \left(X^{(0)}_+(s), \dots, X^{(\kappa)}_+(s), T_+(s)\right)^T, \quad \Gamma_+(0) = \zeta_+, \quad \Gamma_+(1) = \zeta_0,
\end{align}
and
\begin{align}\label{Gamma-}
\Gamma_-(s) = \left(X^{(0)}_-(s), \dots, X^{(\kappa)}_-(s), T_-(s)\right)^T, \quad \Gamma_-(0) = \zeta_-, \quad \Gamma_-(1) = \zeta_0.
\end{align}
These curves are solutions of a controlled dynamical system whose first component $X^{(0)}_\pm(s)$ is driven by a linear combination of $(\kappa+1)$ control functions $g_i(s)\in C^{\kappa+1}((0, 1])$ with vanishing derivatives at $s=0$:
\begin{align*}
g_i(0) = \dot g_i(0) = \dots = g_i^{(\kappa)}(0) = 0, \quad i=0,\dots,\kappa,
\end{align*}
and with constant vectors $\mathsf m_\pm^{(i)} \in \mathbb{R}^{m_0}$. The higher-order components $X^{(j)}_\pm(s)$ for $j=1,\dots,\kappa$ are determined recursively by applying block matrices $B_j$ to the previous component, with a scaling given by the time difference $\delta_\pm := \tau_0 - \tau_\pm$, for which $|\delta_\pm| \leq C_\Delta R^2$. Finally, the time component $T_\pm(s)$ is an affine function of $s$ that evolves linearly from $\tau_\pm$ to $\tau_0$. Agreeing with the convention considered in \cite[Formula (2.5)]{ADGLMR24}, where the negative sign in the derivative of the time component is hidden in the structure of $\delta_\pm$, the system can be formally written as
\begin{equation*}
\begin{cases}
\dot X^{(0)}_{\pm}(s) = \sum_{i=0}^{\kappa} \mathsf m_\pm^{(i)} g_i^{(\kappa+1)}(s),\\
\dot X^{(1)}_\pm(s) = \delta_\pm B_1 X^{(0)}_\pm(s),\\
\quad \vdots \\
\dot X^{(\kappa)}_\pm(s) = \delta_\pm B_\kappa X^{(\kappa-1)}_\pm(s),\\
\dot T_\pm(s) = \delta_\pm.
\end{cases}
\end{equation*}
Then the trajectories can be expressed explicitly level by level as:
\begin{equation}\label{eq:explicit traj}
  \begin{aligned}
    \begin{cases}
      X^{(0)}_{\pm}(s) = \xi^{(0)} _\pm + \sum_{i=0} ^\kappa
      \mathsf m_\pm ^{(i)}
      g_i^{(\kappa)}(s), \\[2mm]
      X^{(1)}_\pm(s) = \xi^{(1)} _\pm + s \delta_\pm \tilde{\mathsf{B}}_{1,1} \xi^{(0)} _\pm +
      \delta_\pm \left[ \sum_{i=0} ^\kappa \tilde{\mathsf{B}}_{1,1} \mathsf
          m_\pm ^{(i)} g_i^{(\kappa-1)} (s) \right] ,\\[2mm]
      X^{(2)}_\pm(s) = \xi^{(2)} _\pm + s \delta_\pm \tilde{\mathsf{B}}_{2,2} \xi^{(1)} _\pm +
      \frac{(s\delta_\pm)^2}{2} \tilde{\mathsf{B}}_{2,1} \xi^{(0)} _\pm +
      \delta_\pm ^2 \left[ \sum_{i=0} ^\kappa \tilde{\mathsf{B}}_{2,1} \mathsf{m}_\pm^{(i)} g_i^{(\kappa-2)}(s) \right] ,\\[2mm]
      \quad \vdots \\[2mm]
      X^{(\kappa)}_\pm(s) = \xi_\pm ^{(\kappa)} + \sum_{i=1} ^\kappa \frac{(s
        \delta_\pm)^i}{i!} \tilde{\mathsf{B}}_{\kappa,\kappa-i+1} \xi^{(\kappa-i)}_\pm + \delta_\pm
      ^\kappa \left[ \sum_{i=0} ^\kappa \tilde{\mathsf{B}}_{\kappa,1} \mathsf
          m_\pm ^{(i)} g_i (s) \right] ,\\[2mm]
      T_\pm(s) = s \tau_0 + (1-s)\tau_\pm 
    \end{cases}
  \end{aligned}
\end{equation}
where $\tilde{\mathsf{B}}_{i,j} := B_i B_{i-1} \cdots B_j$ for $1 \le j \le i$, which is a $m_i \times m_{j-1}$ block matrix. 

To simplify the notation, we denote by $\OO$ a zero block matrix with arbitrary size, the control vectors $\mathsf m^{(i)}_\pm$ are stacked into a column vector $\mathsf M_\pm$ and the control functions are collected into the matrix $\mathsf W(s)$, more precisely: 
\begin{align*}
  &  \mathsf M_\pm :=
  \begin{pmatrix}
    \mathsf m^{(0)}_\pm \\
    \vdots \\
    \mathsf m^{(\kappa)} _\pm
  \end{pmatrix}\quad \mbox{ and } \quad
  \mathsf W(s) :=
  \begin{pmatrix}
    g_0^{(\kappa)}(s) \I_{d_0} & \dots & g_\kappa ^{(\kappa)} (s)
    \I_{d_0} \\
    \vdots & \vdots & \vdots \\
    g_0(s) \I_{d_0} & \dots & g_\kappa(s) \I_{d_0}
  \end{pmatrix}.
\end{align*}
Let us point out that the matrix $ \mathsf W(s)$ is the block--Wronskian built from the family of control functions $g_i(s)$: each column corresponds to one $g_i$, while each row contains one of its derivatives multiplied by the identity matrix $\I_{m_0}$. When the $g_i$ are linearly independent solutions of a $(\kappa+1)$-order linear differential equation, $\mathsf W(s)$ is invertible.

To incorporate the time--scaling $\delta_{\pm}=\tau_0 - \tau_\pm$, we multiply $\mathsf W(s)$ by a fixed block matrix $\mathsf R$ containing all powers of $\delta_{\pm}$. More precisely, we define $\mathsf W_{\pm}^{\delta}(s)$ as 
\begin{align*}
\mathsf W_\pm ^\delta(s) :=
 \begin{pmatrix}
    \I_{m_0} & \OO & \cdots & \cdots & \OO \\
    \OO & \tilde{\mathsf{B}}_{1,1} \delta_{\pm} & \OO & \cdots & \OO \\
    \vdots & \OO &  \tilde{\mathsf{B}}_{2,1} \delta_\pm ^2 & \ddots & \OO \\
    \vdots & \vdots & \ddots & \ddots & \OO \\
    \OO & \cdots & \cdots & \OO & \tilde{\mathsf{B}}_{\kappa,1} \delta_\pm ^\kappa
  \end{pmatrix}
  \mathsf W(s) =:  \mathsf R \,  \mathsf W(s). 
\end{align*}

The matrix $\mathsf T_{\pm}(s)$, given by 
\begin{align*}
\mathsf T_\pm (s) :=  
    \begin{pmatrix}
    \I_{m_0} & \OO & \cdots & \cdots & \OO \\
    (s\delta_\pm) \tilde{\mathsf{B}}_{1,1} & \I_{m_1} & \OO & \cdots & \OO \\
    \vdots & (s \delta_\pm) \tilde{\mathsf{B}}_{2,2} & \I_{m_2} & \ddots & \OO \\
    \vdots & \vdots & \ddots & \ddots & \OO \\
    \frac{(s\delta_\pm)^\kappa}{\kappa!} \tilde{\mathsf{B}}_{\kappa,1} &
    \cdots & \cdots & (s \delta_\pm) \tilde{\mathsf{B}}_{\kappa,\kappa} & \I_{m_\kappa}
  \end{pmatrix},
  \end{align*}
describes the ``free'' transport of the initial data $\xi_{\pm}$ from $s=0$ to $s$, i.e., the evolution without any control input. Its block structure is determined by the matrices $\tilde{\mathsf B}_{j,k}$ and the factors $(s\delta_{\pm})^{j}$.

Finally, we define
\begin{align*}
\mathsf Y_\pm =
  \begin{pmatrix}
    \mathsf y^{(0)} _\pm \\
    \vdots \\
    \vdots \\
   \mathsf  y^{(\kappa)} _\pm
  \end{pmatrix}
  := \begin{pmatrix}
    \mathsf \xi_0 ^{(0)} \\
    \vdots \\
    \vdots \\
   \mathsf  \xi_0 ^{(\kappa)}
  \end{pmatrix} - \mathsf T_\pm(1) \begin{pmatrix}
    \mathsf \xi^{(0)} _\pm \\
    \vdots \\
    \vdots \\
   \mathsf  \xi^{(\kappa)} _\pm
 \end{pmatrix} = \xi_0 - \exp(\delta_{\pm}B)\xi_{\pm}, 
 \end{align*}
and note that the vector $\mathsf Y_{\pm}$ represents the difference between the prescribed terminal data at $s=1$ and the free transport of the initial data by $\mathsf T_{\pm}(1)$.
The boundary conditions $\Gamma_\pm(1)=\zeta_0$ yield the linear system
\begin{align*}
  \mathsf W_\pm ^\delta (1) \mathsf M_\pm = \mathsf Y_\pm,
  \end{align*}
for which the following is a solution:
\begin{align}
\label{eq:expression M}
  \mathsf M_\pm = \mathsf W_\pm ^\delta (1)^{-1}\mathsf Y_\pm,
\end{align}
where $(W^{\delta}_{\pm}(1))^{-1}$ is the right Moore-Penrose pseudo-inverse of $W^{\delta}_{\pm}(1)$, see for example \cite{Barasa} and the proof of the forthcoming Lemma \ref{lm:M_estim}. 
Indeed, the right Moore-Penrose pseudo-inverse of the matrix $W^{\delta}_{\pm}(1)$
is given by the product of the inverse of $W(1)$ times the right Moore-Penrose pseudo-inverse of $\mathsf R$, that we denote here by abuse of notation by $\mathsf{R}^{-1}$.

Firstly, we give an estimate of the coefficients $\mathsf{m}_{\pm}^{(i)}$ 
that we will use in the proof of Theorem \ref{thm:poincare}.
\begin{lemma}\label{lm:M_estim} Let $\Delta>2c^2$ and let $\Q^+$, $\Q^0$, and $\Q^-$ be defined in \eqref{eq:cyl-p}. For every $\zeta_\pm\in\Q^\pm$ and $\zeta_0\in\Q^0$, let $\Gamma_\pm$ be the admissible trajectory joining $\zeta_\pm$ to $\zeta_0$, and let $\mathsf M_\pm$ be the corresponding vector of controls. There exists a structural constant $\widetilde{c}_\Delta>0$ such that 
\begin{align} \label{eq:m}
	 |\mathsf m_\pm^{(i)}| \leq \widetilde{c}_\Delta R, \qquad i=0,\ldots,\kappa.
\end{align} 
Moreover, there exists a structural constant $\widetilde C_\Delta>0$ such that 
\begin{align}
    \label{eq:traj in cyl}
    \Gamma_\pm(s) \in \Q_{\widetilde C_\Delta R}(\zeta_\pm), \qquad s\in[0,1]. 
\end{align}
Note that both constants $\widetilde{c}_\Delta$ and $\widetilde C_\Delta$
depend on $p,\kappa, B$ and are independent of $R$ and $\zeta_\pm,\zeta_0$. 
\end{lemma}

\begin{proof}
	Since each $B_j$ has full row rank $m_j$, for $j=1, \ldots, \kappa$, then it is surjective. Hence, $\widetilde{\mathsf B}_{j,1}=B_j\cdots B_1$ is surjective for every $j=1,\ldots,\kappa$, and therefore it admits a right Moore-Penrose pseudo-inverse.
	
    For every $j=1,\ldots,\kappa$, since $\widetilde{\mathsf B}_{j,1}$ has full row rank $m_j$, we fix a right Moore-Penrose pseudo-inverse 
    $$ \mathsf S_j\in\mathbb R^{m_0\times m_j} \qquad\text{such that}\qquad \widetilde{\mathsf B}_{j,1}\mathsf S_j=\I_{m_j}. $$ 
	Then, we define 
    \begin{align} \label{eq:R}
    \mathsf R^{-1} = \operatorname{diag} \left( \I_{m_0}, \delta_\pm^{-1}\mathsf S_1, \ldots, \delta_\pm^{-\kappa}\mathsf S_\kappa \right).
    \end{align}
    Then $\mathsf R\mathsf R^{-1}=\I_N$. 
    
    Consequently, there exists a Moore-Penrose right pseudo-inverse of $\mathsf W_\pm^\delta(1)=\mathsf R\mathsf W(1)$, that we denote by abuse of notation by $(\mathsf W_\pm^\delta(1))^{-1}$, defined as 
    \[ (\mathsf W_\pm^\delta(1))^{-1} := \mathsf W(1)^{-1}\mathsf R^{-1}. \] 
    Indeed, $\mathsf W_\pm^\delta(1) (\mathsf W_\pm^\delta(1))^{-1}  = \mathsf R\mathsf W(1)\mathsf W(1)^{-1}\mathsf R^{-1} = \mathsf R\mathsf R^{-1} = \I_N.$ Consequently, thanks to \eqref{eq:expression M}, $\mathsf M_\pm = \mathsf (\mathsf W_\pm^\delta(1))^{-1}  \mathsf Y_\pm$,
    with the right pseudo-inverse of $\mathsf{R}$ defined in \eqref{eq:R}.
    
     Next, we observe that $(Y_\pm, \delta_\pm)=\zeta_{\pm}^{-1}\circ \zeta_0$ belongs to $\Q_{C_{\Delta} R}$, with $C_{\Delta}$
     defined in \eqref{eq:delta-Delta}.
    Indeed, by \eqref{eq:delta-Delta}, $|\delta_\pm| \leq C_\Delta R^2$,
    and by the equivalence between $\|\cdot\|$ and $\|\cdot\|_{\mathcal K}$, the intrinsic distance between the points involved in the construction gives $$ |{\mathsf y}_\pm^{(j)}| \leq C R^{2j+1}, \qquad j=0,\ldots,\kappa, $$ where $C$ depends only on $\kappa, B$. 
    For $j=1,\ldots,\kappa$, we therefore have 
    $$ \begin{aligned} \left| \delta_\pm^{-j} \mathsf S_j{\mathsf y}_\pm^{(j)} \right| \leq \|\mathsf S_j\| |\delta_\pm|^{-j} |{\mathsf y}_\pm^{(j)}| \leq \|\mathsf S_j\| c_\Delta^{-j} R^{-2j} C R^{2j+1} \leq \widetilde{c}_\Delta R, \end{aligned} $$
    where $ \widetilde{c}_\Delta$ is a structural constant depending on $B$ and $\kappa$.
    The estimate of the first block follows directly from $|{\mathsf y}_\pm^{(0)}|\leq CR$. 
    Hence $ \left| \mathsf R_\pm^{-1}\mathsf Y_\pm \right| \leq \widetilde{c}_\Delta R, $ and consequently 
    $$ 
        |\mathsf M_\pm| \leq \|\mathsf W(1)^{-1}\| \left| \mathsf R_\pm^{-1}\mathsf Y_\pm \right| \leq \widetilde{c}_\Delta R. 
    $$ 
    Thus, $ |\mathsf m_\pm^{(i)}| \leq \widetilde{c}_\Delta R$, $i=0,\ldots,\kappa$.
    Then, \eqref{eq:traj in cyl} follows from \eqref{eq:m} used in \eqref{eq:explicit traj}.
\end{proof}

Now, substituting this expression for $\mathsf M_{\pm}$, the trajectories can be expressed in an affine form as 
\begin{align}
  \nonumber
  \begin{pmatrix}
    X^{(0)}_\pm (s) \\\
    \vdots \\
    X^{(\kappa)}_\pm (s)
  \end{pmatrix}
  &=  \mathsf W_\pm ^\delta (s) \big[\mathsf W_\pm ^\delta
    (1)\big]^{-1} \xi_0 
     + \left( \mathsf T_{\pm} (s) - \mathsf W_\pm ^\delta (s) \big[\mathsf W_\pm ^\delta
    (1)\big]^{-1} \mathsf T_{\pm} (1) \right)  \xi_\pm \\ 
  \label{eq:mapping}
  & = \mathfrak A^s \xi_0 + \mathfrak B^s =: \Phi^s_\pm (\xi_0); 
\end{align}
where $\mathfrak A^s:=\mathsf W_\pm ^\delta (s) [\mathsf W_\pm ^\delta (1)]^{-1} =  \mathsf R \mathsf W (s) \mathsf W(1)^{-1} \mathsf R^{-1}$ represents the linear mapping from the target initial point $\xi_0$ to the trajectory at time $s$, and the vector $\mathfrak B^s$ only depend on $s$ and $\xi_\pm$.

For $s \in (0,1]$ the matrix $\mathfrak A^{s}$ is invertible (see \cite[$\S$ 2 and Lemma 7]{ADGLMR24}), and the derivative of the inverse map in the first component can be expressed as
\begin{align}  \label{eq:first-der-k}
D_{m_0} \bigl(\Phi_{\pm}^{s}\bigr)^{-1} =
\mathsf W_{\pm}^{\delta}(1) \bigl[\mathsf W_{\pm}^{\delta}(s)\bigr]^{-1}
\begin{pmatrix}
\I_{m_{0}}\\
\OO_{m_{1}}\\
\vdots\\
\OO_{m_{\kappa}}
\end{pmatrix}, 
\end{align}
where $\I_{m_0}$ is the $m_0$ identity matrix, and $\OO_{m_j}$
is a null matrix of dimension $m_j \times m_0$, for $j=1, \ldots, \kappa$.
Then, we choose the control functions
\begin{equation}\label{eq:choice-g}
  g_i(s) := \frac{s^{\frac1p+\kappa +\alpha_i}}{\left(\frac1p+\alpha_i \right)\left(1+\frac1p+\alpha_i\right)
    \cdots \left(\kappa+\frac{1}{p}+\alpha_i \right)}
\end{equation}
with $\alpha_i \in (-\frac1p,1-\frac1p)$ pairwise distinct for
$i=0,\dots,\kappa$. Note that, choosing these control functions it is 
equivalent to considering the controls introduced in \cite{ADGLMR24} by 
choosing $\alpha_i$ there to be $\frac1p -1 + \alpha_i$.

Hence, by computations analogous to \cite[Lemma 7]{ADGLMR24}, and using
\begin{equation*}
  \mathsf W (s)^{-1} :=
  \frac{1}{\det \mathsf W(s)} \operatorname{Comatrix} \mathsf W(s)^T,
\end{equation*}
in the calculation of~\eqref{eq:first-der-k}, with the $s$-scaling of the entries of the co-factor matrix and our choice \eqref{eq:choice-g}, see \cite[Formula (2.15)]{ADGLMR24}, we get
\begin{equation}
  \label{eq:grad-phi}
  D_{m_0} \left( \Phi^s_\pm \right)^{-1}  
  = \sum_{i=0} ^\kappa O(s^{-\frac1p-\alpha_i}) ,
\end{equation}
which is integrable for $\alpha_i \in (-\frac1p,1-\frac1p)$. 
Observe also that
our choice of control functions $g_i$, $i=1,\dots,\kappa$,
implies that all their derivatives up to order $\kappa+1$ are
integrable on $s \in [0,1]$, which implies that the trajectories
are bounded (with integrable tangent vector field).
Hence, the trajectories are are smooth on $(0,1]$, absolutely continuous on $[0,1]$, bounded, and satisfy the desired boundary conditions.

Now, for the fixed $\Delta > 2c^2$, where $c$ is the constant in the equivalence between $\|\cdot\|$ and $\|\cdot\|_{\mathcal K}$, see \eqref{eq:equivalence}, we define
\begin{align} \label{eq:gamma}
 \rho_\Delta := 1+\| (\underline 0,-2\Delta)\| \qquad \text{and} \qquad \widetilde\gamma_\Delta := \rho_\Delta + \widetilde C_\Delta,
\end{align}
where $\widetilde{C}_\Delta$ is introduced in \eqref{eq:traj in cyl}. Observe that, for any fixed $p \in (1,2)$, the constants introduced 
above are uniquely identified.

\begin{theorem}[Poincar\'e inequality for weak solutions] \label{thm:poincare} Let $\Delta>2c^2$ be fixed and let $\Q^+$, $\Q^0$, and $\Q^-$ be defined by \eqref{eq:cyl-p}. Let $p\in(1,2)$ and $R\in(0,1)$. Assume that $ \Q_{\widetilde\gamma_\Delta R}(z_0) \Subset \Omega$. Let $u\in H^1_{\rm kin}(\Omega)$ be a weak solution to \eqref{defL1}. Then \begin{align*} \left( \strokedint_{\Q_R(z_0)} \left| u(\zeta_+)-\langle u\rangle_{\Q^-} \right|^p \,d\zeta_+ \right)^{\frac1p} \leq C_\Delta^1 R \left( \strokedint_{\Q_{\widetilde\gamma_\Delta R}(z_0)} |D_{m_0}u|^p\,dz \right)^{\frac1p} + C_\Delta^1 R^2 \left( \strokedint_{\Q_{\widetilde\gamma_\Delta R}(z_0)} |f|^p\,dz \right)^{\frac1p}. \end{align*} The constant $C_\Delta^1>0$ depends on $p,\kappa,\Lambda$ and $B$, and is independent of $z_{0}$, $R$ and $u$. \end{theorem}
\begin{proof}
Keeping the same notation, we consider the three cylinders $\Q^+, \Q^-, \Q^0 \subset \Omega$ as
in \eqref{eq:cyl-p}.
Now, let us consider $\varphi \in C^{\infty}_{c}(\Q^0)$, such that $\varphi \geq 0$, 
 $\strokedint_{\Q^0}\varphi(y)\, dy=1$ and
\begin{align}\label{estvarphi}
    |\varphi|\leq C_{\varphi} \quad \mbox{ and } \quad |D_{m_{0}} \varphi| \leq \frac{C_{D\varphi}}{R},  
\end{align}
where $C_{\varphi}$ and $C_{D\varphi}$ are universal positive constants not depending on $R \in (0,1)$.

Now, we recall $\zeta_+ = (\xi_+, \tau_+), \zeta_- = (\xi_-, \tau_-)$ and 
$\zeta_0 = (\xi_0, \tau_0)$. 
We choose $\alpha_i \in \left( 1 - \frac2p, 0 \right) \subset (-1, 0)$ for $p \in (1,2)$, and we will fix them later on in the proof. Using Jensen inequality and a convexity inequality of the function $x\rightarrow x^p$, we find 
\begin{align} \nonumber
    \mathcal{J}&= \strokedint_{\Q^{+}} |u(\zeta_{+}) - \langle u \rangle_{\Q^{-}}|^{p}d\zeta_{+} \leq \strokedint_{\Q^{+}} \strokedint_{\Q^{-}} |u(\zeta_{+}) - u(\zeta_{-})|^{p} \, d\zeta_{+}\, d\zeta_{-}\\ \nonumber
    &\leq 2^{p-1} \left\{\strokedint_{\Q^{+}} \strokedint_{\Q^{-}} |u(\zeta_{+}) - \langle u\varphi \rangle_{\Q^{0}}|^{p}\, d\zeta_{+}\, dz_{-}+ \strokedint_{\Q^{+}} \strokedint_{\Q^{-}} |\langle u\varphi \rangle_{\Q^{0}}- u(\zeta_{-})|^{p}\, d\zeta_{+}\, d\zeta_{-} \right\} \\ \nonumber
    &\leq 2^{p-1} \left\{\strokedint_{\Q^{+}} \left| \strokedint_{\Q^{0}} (u(\zeta_{+}) - u(\zeta_{0}))\varphi(\xi_{0}) \, d\zeta_{0}\right|^{p}\, d\zeta_{+}+ \strokedint_{\Q^{-}} \left| \strokedint_{\Q^{0}} (u(\zeta_{0}) - u(\zeta_{-}) ) \varphi(\xi_{0})\, d\zeta_{0} \right|^{p}\, d\zeta_{-} \right\}\\ \label{eq:J} 
    &=2^{p-1} \left\{ \strokedint_{\Q^{+}} |I^{+}|^{p} \, d\zeta_{+} + \strokedint_{\Q^{-}} |I^{-}|^{p} \, d\zeta_{-}\right\}. 
\end{align}
Now, we estimate each integral on the right-hand side. We start with $I^{+}$. Recalling \eqref{Gamma+} we find
\begin{align*}
    I^{+}&= \strokedint_{\Q^{0}} (u(\zeta_{+}) - u(\zeta_{0})) \varphi(\xi_{0}) \, d\zeta_{0} = \strokedint_{\Q^{0}} (u(\Gamma_{+}(0)) - u(\Gamma_{+}(1))) \varphi(\xi_{0}) \, d\zeta_{0} \\
    &=-\strokedint_{\Q^{0}}\int_{0}^{1} \frac{d}{ds} u(\Gamma_{+}(s)) \varphi(\xi_{0}) \, ds \, d\zeta_{0}. 
\end{align*}
Now, using the definition of $\Gamma_{+}$, recalling \eqref{defL1} and \eqref{eq:choice-g} we have, in the sense of distributions and up to a density argument,
\begin{align*}
    \frac{d}{ds} u(\Gamma_{+}(s)) &= \delta_{+} Tu  (\Gamma_{+}(s)) + \frac{d}{ds} X_{+}^{(0)}(s) \cdot D_{m_{0}}u(\Gamma_{+}(s))\\
    &= \delta_{+} \left( f- D_{m_{0}} A - b \cdot D_{m_{0}} u\right) (\Gamma_{+}(s)) +  \sum_{i=0}^{\kappa} m_{+}^{(i)} s^{\frac{1}{p}+\alpha_{i}-1} \cdot D_{m_{0}}u(\Gamma_{+}(s)).
\end{align*}
is firstly defined in \eqref{eq:grad-phi}.
Hence, 
\begin{align*}
    I^{+}&= \delta_{+} \strokedint_{\Q^{0}}\int_{0}^{1} \left( D_{m_{0}}A (\cdot, \cdot, D_{m_{0}}u) + b\cdot D_{m_{0}}u-f\right) (\Gamma_{+}(s))\varphi(\xi_{0})\, ds \, d\zeta_{0} \\
    &\quad - \strokedint_{\Q^{0}}\int_{0}^{1} \overline{C} \sum_{i=0}^{\kappa} m_{+}^{(i)} s^{\frac{1}{p}+\alpha_{i}-1} \cdot D_{m_{0}}u(\Gamma_{+}(s)) \varphi(\xi_{0})\, ds \, d\zeta_{0}=I_{1}^{+}+ I_{2}^{+}. 
\end{align*}
We now introduce a change of variables $\xi_0 \mapsto y:= \Phi^s_\pm(\xi_0)$ for $s,\tau_0$ fixed, where $\Phi^s_\pm$ is the affine map defined in \eqref{eq:mapping}, which is invertible for $s\not =0$, and then we integrate by parts:
\begin{align*}
    I_{1}^{+} &=\frac{\delta_{+}}{|\Q^{0}|} \int_{\Q^{0}} \int_{0}^{1} \left( D_{m_{0}}A(\cdot, \cdot, D_{m_{0}}u) + b\cdot D_{m_{0}}u-f\right) (\Phi^{s}_{+}(\xi_{0}), s\tau_{0}+ (1-s)\tau_{+}) \varphi(\xi_{0})\, ds \, d\zeta_{0} \\
    &=-\frac{\delta_{+}}{|\Q^{0}|} \int_{\tilde{\Q}^{0}} \int_{0}^{1} A(\cdot, \cdot, D_{m_{0}}u) (y, s\tau_{0}+ (1-s)\tau_{+}) 
    (D_{m_{0}} (\varphi\circ(\Phi^{s}_{+})^{-1})(y) \frac{ds \, dy \, d\tau_{0}}{|\det \mathfrak{A}^{s}|}\\
    &\quad+\frac{\delta_{+}}{|\Q^{0}|} \int_{\tilde{\Q}^{0}} \int_{0}^{1} (b\cdot D_{m_{0}} u- f)(\Gamma_{+}(s)) \varphi \left((\Phi^{s}_{+})^{-1}(y) \right) \frac{ds \, dy \, d\tau_{0}}{|\det \mathfrak{A}^{s}|}\\
    &=-\frac{\delta_{+}}{|\Q^{0}|} \int_{\Q^{0}} \int_{0}^{1} A(\cdot, \cdot, D_{m_{0}}u) (\Gamma_{+}(s)) 
    (D_{m_{0}} (\varphi\circ(\Phi^{s}_{+})^{-1})(y) ds\, d\xi_{0}\, d\tau_{0}\\
    &\quad+\frac{\delta_{+}}{|\Q^{0}|} \int_{\tilde{\Q}^{0}} \int_{0}^{1} (b\cdot D_{m_{0}} u- f)(\Gamma_{+}(s)) \varphi \left((\Phi^{s}_{+})^{-1}(y) \right) \frac{ds \, dy \, d\tau_{0}}{|\det \mathfrak{A}^{s}|},
\end{align*}
where $\tilde{\Q}^{0}=(\Phi^s_\pm \otimes \I)(\Q^0)$. Now, using \eqref{eq:grad-phi}, the definition of $\mathfrak{A}^{s}$ and \eqref{eq:choice-g} we get 
\begin{align*}
    |(D_{m_{0}} (\varphi\circ(\Phi^{s}_{+})^{-1})(y) | \leq |D_{m_{0}} \varphi| |D_{m_{0}}((\Phi^{s}_{+})^{-1}(y))| \leq 
    \frac{C}{R} \sum_{i=0}^{\kappa} s^{-\frac{1}{p}-\alpha_{i}},
\end{align*}
where the constant $C$ contains also $C_\varphi$. 
Therefore, recalling $({\bf A})$ and $({\bf L})$, and taking $-\frac{1}{p}<\alpha_{i}<1-\frac1p$,
we have
\begin{align*}
    |I_{1}^{+}| &\leq \frac{|\delta_{+}|}{|\Q^{0}|} \int_{\Q^{0}}\int_{0}^{1} |A(\cdot, \cdot, D_{m_{0}}u) (\Gamma_{+}(s))| 
    \Big |\left( D_{m_{0}} \varphi \left((\Phi^{s}_{+})^{-1}(y) \right)\right)\Bigr|_{y=\Phi^{s}_{+}(\xi_{0})} \Big | ds \, d\xi_{0} \, d\tau_{0}\\
    &\quad+ \frac{|\delta_{+}|}{|\Q^{0}|} \int_{\tilde \Q^{0}} \int_{0}^{1} |(b\cdot D_{m_{0}} u- f)(\Gamma_{+}(s))| |\varphi \left((\Phi^{s}_{+})^{-1}(y) \right)| \frac{ds \, dy \, d\tau_{0}}{|\det \mathfrak{A}^{s}|}\\
    &\leq  \frac{C{C_{D\varphi}}}{R}  \frac{|\delta_{+}|}{|\Q^{0}|} \int_{\Q^{0}}\int_{0}^{1} |A(\cdot, \cdot, D_{m_{0}}u) (\Gamma_{+}(s))| \sum_{i=0}^{\kappa} s^{-\frac{1}{p}-\alpha_{i}} \, ds \, d\zeta_{0} \\
    &\quad+  C C_{\varphi}  \frac{|\delta_{+}|}{|\Q^{0}|} \int_{\tilde \Q^{0}} \int_{0}^{1} |(b\cdot D_{m_{0}} u- f)(\Gamma_{+}(s))| \frac{ds \, dy \, d\tau_{0}}{|\det \mathfrak{A}^{s}|} \\
    &\leq \frac{C}{R} \Lambda |\delta_{+}|\strokedint_{\Q^{0}}\int_{0}^{1} |D_{m_{0}} u(\Gamma_{+}(s))| \sum_{i=0}^{\kappa} s^{-\frac{1}{p}-\alpha_{i}} \, ds \, d\zeta_{0} \\ 
    &\quad+ C |\delta_{+}|\strokedint_{\Q^{0}} \int_{0}^{1} \left( \Lambda |D_{m_{0}} u(\Gamma_{+}(s))|+ |f(\Gamma_{+}(s))| \right) ds \, d\zeta_{0}, 
\end{align*}
up to relabeling the constant.
Next, we consider $I_{2}^{+}$:
\begin{align*}
    I_{2}^{+}&=-   \strokedint_{\Q^{0}} \int_{0}^{1} \sum_{i=0}^{\kappa} m_{+}^{(i)} s^{\frac{1}{p}+\alpha_{i}-1} D_{m_{0}} u(\Gamma_{+}(s)) \varphi(\xi_{0})\, ds \, d\zeta_{0} 
\end{align*}
Using \eqref{estvarphi}, \eqref{eq:m} with $C$ a universal constant depending 
on $n$, $p$, $\kappa$ and $\Lambda$, but does not depend on $R$, and may vary from line to line, we deduce 
\begin{align*}
    |I_{2}^+| 
    \leq  C R\strokedint_{\Q^{0}} \int_{0}^{1} \sum_{i=0}^{\kappa} s^{\frac{1}{p}+\alpha_{i}-1} |D_{m_{0}}u(\Gamma_{+}(s))| \, ds \, d\zeta_{0}.  
\end{align*}
Combining the above estimates, taking the power $p$ of $|I^{+}|$ and integrating it against the averaged integral in $\Q^+$, see \eqref{eq:J}, using Jensen inequality repeatedly, and recalling that $|\delta_\pm| \leq C_\Delta R^2$ by \eqref{eq:delta-Delta}, we get
\begin{align*}
    \strokedint_{\Q^{+}} |I^{+}|^{p} \, d\zeta_{+} &\leq \strokedint_{\Q^{+}} |I_{1}^{+}|^{p}\, d\zeta_{+}+\strokedint_{\Q^{+}} |I_{2}^{+}|^{p}\, d\zeta_{+} \\
    &\leq   \frac{C}{R^p} R^{2p} \strokedint_{\Q^{+}} \strokedint_{\Q^{0}}\int_{0}^{1} |D_{m_{0}} u(\Gamma_{+}(s))|^{p} \left(\sum_{i=0}^{\kappa} 
    s^{-\frac{1}{p}-\alpha_{i}}\right)^{p} \, ds \, d\zeta_{0} \, d\zeta_{+}\\ 
    &\quad+C R^{2p} \strokedint_{\Q^{+}}\strokedint_{\Q^{0}} \int_{0}^{1} \left( \Lambda^{p} |D_{m_{0}} u(\Gamma_{+}(s))|^{p}+ |f(\Gamma_{+}(s))|^{p} \right) ds\, d\zeta_{0} \,
    d\zeta_{+}\\
    &\quad+  C R^p \strokedint_{\Q^{+}}\strokedint_{\Q^{0}} \int_{0}^{1} \left(\sum_{i=0}^{\kappa} 
    s^{\frac{1}{p}+\alpha_{i}-1} \right)^{p} |D_{m_{0}}u(\Gamma_{+}(s))|^{p} \, ds \, d\zeta_{0} \, d\zeta_{+}. 
\end{align*}
Since choosing $\alpha_i \in \left( 1 - \frac2p, 0 \right) \subset (-1, 0)$ for $p \in (1,2)$ ensures that
$-1-p\alpha_{i},1+\alpha_{i}p-p \in (-1, 0)$, then
\begin{align*}
    &\left(\sum_{i=0}^{\kappa} s^{-\frac{1}{p}-\alpha_{i}}\right)^{p} \leq (\kappa+1)^{p} \sum_{i=0}^{\kappa} s^{-1-p\alpha_{i}}, 
    \qquad \left(\sum_{i=0}^{\kappa}  s^{\frac{1}{p}+\alpha_{i}-1} \right)^{p} \leq (\kappa+1)^{p} \sum_{i=0}^{\kappa}  s^{1+\alpha_{i}p-p},
\end{align*}
implying, up to relabeling the constants, 
\begin{align*}
    \strokedint_{\Q^{+}} |I^{+}|^{p} \, d\zeta_{+} &\leq \strokedint_{\Q^{+}} |I_{1}^{+}|^{p}\, d\zeta_{+}+\strokedint_{\Q^{+}} |I_{2}^{+}|^{p}\, d\zeta_{+} \\
    &\leq  C R^{p} \strokedint_{\Q^{+}} \strokedint_{\Q^{0}}\int_{0}^{1} |D_{m_{0}} u(\Gamma_{+}(s))|^{p} \sum_{i=0}^{\kappa} 
    s^{-1-p\alpha_{i}}  \, ds \, d\zeta_{0} \, d\zeta_{+}\\ 
    &\quad+C R^{2p}  \strokedint_{\Q^{+}}\strokedint_{\Q^{0}} \int_{0}^{1} \left( \Lambda^{p} |D_{m_{0}} u(\Gamma_{+}(s))|^{p}+ |f(\Gamma_{+}(s))|^{p} \right) ds\, d\zeta_{0} \,
    d\zeta_{+}\\
    &\quad+C R^p  \strokedint_{\Q^{+}}\strokedint_{\Q^{0}} \int_{0}^{1}  \sum_{i=0}^{\kappa} 
    s^{1+p\alpha_{i}-p}  |D_{m_{0}}u(\Gamma_{+}(s))|^{p} \, ds \, d\zeta_{0} \, d\zeta_{+}. 
\end{align*}
Proceeding in a very similar way, using \eqref{Gamma-} instead of \eqref{Gamma+}, we find 
\begin{align*}
    \strokedint_{\Q^{-}} |I^{-}|^{p} \, d\zeta_{-} 
    &\leq C R^{p}  \strokedint_{\Q^{-}} \strokedint_{\Q^{0}}\int_{0}^{1} |D_{m_{0}} u(\Gamma_{-}(s))|^{p} \sum_{i=0}^{\kappa} 
    s^{-1-p\alpha_{i}}  \, ds \, d\zeta_{0} \, d\zeta_{-}\\ 
    &\quad+C R^{2p}  \strokedint_{\Q^{-}}\strokedint_{\Q^{0}} \int_{0}^{1} \left( \Lambda^{p} |D_{m_{0}} u(\Gamma_{-}(s))|^{p}+ |f(\Gamma_{-}(s))|^{p} \right) ds\, d\zeta_{0} \,
    d\zeta_{-}\\
    &\quad+ C R^p  \strokedint_{\Q^{-}}\strokedint_{\Q^{0}} \int_{0}^{1}  \sum_{i=0}^{\kappa} 
    s^{1+p\alpha_{i}-p}  |D_{m_{0}}u(\Gamma_{-}(s))|^{p} \, ds \, d\zeta_{0} \, d\zeta_{-}. 
\end{align*}
So, combining the above estimates with \eqref{eq:J} and collecting similar terms, we get
\begin{align*}
    \mathcal{J} &\leq C R^{p}  
    \left( \strokedint_{\Q^{+}} \strokedint_{\Q^{0}}\int_{0}^{1} |D_{m_{0}} u(\Gamma_{+}(s))|^{p} \sum_{i=0}^{\kappa} s^{-1- p\alpha_{i}} \, ds \, d\zeta_{0} \,  d\zeta_{+} \right. \\
    &\hspace{6cm} \left. +  \strokedint_{\Q^{-}} \strokedint_{\Q^{0}}\int_{0}^{1} |D_{m_{0}} u(\Gamma_{-}(s))|^{p} \sum_{i=0}^{\kappa} s^{-1- p\alpha_{i}} \, ds \, d\zeta_{0} \, d\zeta_{-} \right) \\
    &\quad+ C R^{p}   \left( \strokedint_{\Q^{+}}\strokedint_{\Q^{0}} \int_{0}^{1}  \sum_{i=0}^{\kappa}s^{1+\alpha_i p-p} |D_{m_{0}}u(\Gamma_{+}(s))|^{p} \, ds \, d\zeta_{0} \, d\zeta_{+} \right.\\
    &\hspace{5cm} \left. + \strokedint_{\Q^{-}}\strokedint_{\Q^{0}} \int_{0}^{1}  \sum_{i=0}^{\kappa} s^{1+\alpha_i p-p} |D_{m_{0}}u(\Gamma_{-}(s))|^{p} \, ds \, d\zeta_{0} \, d\zeta_{-} 
    \right)\\
    &\quad +  C R^{2p} \Lambda^{p} \left( 
    \strokedint_{\Q^{+}}\strokedint_{\Q^{0}} \int_{0}^{1} |D_{m_{0}} u(\Gamma_{+}(s))|^{p} ds \, d\zeta_{0} \, d\zeta_{+} \right.\\
    &\left. \hspace{5cm}
    + \strokedint_{\Q^{-}}\int_{\Q^{0}} \int_{0}^{1} |D_{m_{0}} u(\Gamma_{-}(s))|^{p} ds \, d\zeta_{0} \, d\zeta_{-} \right)\\
    &\quad+ C R^{2p}  \left( \strokedint_{\Q^{+}}\strokedint_{\Q^{0}} \int_{0}^{1} \left( |f(\Gamma_{+}(s))|^{p} \right) ds \, d\zeta_{0} \, d\zeta_{+} 
    + \strokedint_{\Q^{-}}\strokedint_{\Q^{0}} \int_{0}^{1} \left(  |f(\Gamma_{-}(s))|^{p} \right) ds \, d\zeta_{0}
    \, d\zeta_{-} \right). 
\end{align*}
Now, since $\alpha_i \in \left( 1 - \frac2p, 0 \right) \subset (-1, 0)$ for $p \in (1,2)$, by choosing every $\alpha_i$ close to 
$\frac23 \left( 1 - \frac2p \right)$, i.e. $\frac{2}{3}\left( 1 - \frac2p \right)\leq \alpha_i \leq \frac{1}{3}\left( 1 - \frac2p \right)$, we ensure that
$-1-p\alpha_{i},1+\alpha_{i}p-p \in (-1, 0)$ and hence we are able to balance put the singularities appearing in the integrals above.
Now, we also observe that for $\alpha,\beta \in (-1,0)$ such that $\alpha\leq \beta$ we have $s^{\beta}\leq s^{\alpha}$ , when $s \in (0,1)$. Here we assume $\frac{2}{3}\left( 1 - \frac2p \right)\leq \alpha_i \leq \frac{1}{3}\left( 1 - \frac2p \right)$, so it gives $-1-p\alpha_{i},1+\alpha_{i}p-p \in [-\frac{1}{3}-\frac{p}{3},\frac{1}{3}-\frac{2p}{3}]$ and we keep the minimal exponent (according to the previous inequality with $\alpha$ and $\beta$) for both, which is $-\frac{1}{3}-\frac{p}{3}$. 
All in all, we get
\begin{align*}
    \mathcal{J} &\leq C  R^{p} 
    \left( \strokedint_{\Q^{+}} \strokedint_{\Q^{0}}\int_{0}^{1} |D_{m_{0}} u(\Gamma_{+}(s))|^{p} s^{-\frac13 - \frac{p}{3}} \, ds \, d\zeta_{0} \, d\zeta_{+} \right. \\
   &\hspace{6cm} \left. +  \strokedint_{\Q^{-}} \strokedint_{\Q^{0}}\int_{0}^{1} |D_{m_{0}} u(\Gamma_{-}(s))|^{p} 
    s^{-\frac13 - \frac{p}{3}} \, ds \, d\zeta_{0} \, d\zeta_{-} \right) \\
    &\quad +  C R^{2p} \Lambda^{p}   \left( 
    \strokedint_{\Q^{+}}\strokedint_{\Q^{0}} \int_{0}^{1} |D_{m_{0}} u(\Gamma_{+}(s))|^{p} ds \, d\zeta_{0} \, d\zeta_{+}\right.\\
    &\left. \hspace{5cm} +
    \strokedint_{\Q^{-}}\strokedint_{\Q^{0}} \int_{0}^{1} |D_{m_{0}} u(\Gamma_{-}(s))|^{p} ds \, d\zeta_{0} \, d\zeta_{-} \right)\\
    &\quad+ C R^{2p}  \left( \strokedint_{\Q^{+}}\strokedint_{\Q^{0}} \int_{0}^{1} \left( |f(\Gamma_{+}(s))|^{p} \right) ds \, d\zeta_{0} \, d\zeta_{+}
    + \strokedint_{\Q^{-}}\strokedint_{\Q^{0}} \int_{0}^{1} \left(  |f(\Gamma_{-}(s))|^{p} \right) 
    ds \, d\zeta_{0} \, d\zeta_{-} \right)= \mathcal{J}^+ + \mathcal{J}^-,
\end{align*}
where $\mathcal{J}^+$ collects all the terms on $\Q^+$ and
$\mathcal{J}^-$ collects all the terms on $\Q^-$. 

Now, the idea is to use not only the intermediate
variable $\zeta_0$, but also the future/past variables $\zeta_\pm$ for a
change of variables, since we are now integrating in both $Q^0$
and $\Q_\pm$. Note that it was not possible to use the integration
in $\Q_\pm$ before because of the positive value around the $Q^0$
integral.

Then, given $s_0 \in (0,1)$, we split $\mathcal{J}^{\pm}$ into two parts:
a first one obtained integrating from $0$ to $s_0$, from now on denoted by $\mathcal{J}^{\pm}_1$ and defined as follows
\begin{align*}
    \mathcal{J}^{\pm}_1 &\leq  
   C R^{p} \strokedint_{\Q^{\pm}}\strokedint_{\Q^{0}} \int_{0}^{s_0}   s^{-\frac13 - \frac{p}{3}} |D_{m_{0}}u(\Gamma_{\pm}(s))|^{p} \, ds \, d\zeta_{0} \, d\zeta_{\pm} \\
    &\quad + CR^{2p} \Lambda^{p} 
    \strokedint_{\Q^{\pm}}\strokedint_{\Q^{0}} \int_{0}^{s_0} |D_{m_{0}} u(\Gamma_{\pm}(s))|^{p} ds \, d\zeta_{0} \, d\zeta_{\pm}\\
    &\quad+  C R^{2p} \strokedint_{\Q^{\pm}}\strokedint_{\Q^{0}} \int_{0}^{s_0} \left( |f(\Gamma_{\pm}(s))|^{p} \right) ds \, d\zeta_{0} \, d\zeta_{\pm}
\end{align*}
where we also proceeded to consider the averaged integral over $\Q_0$, too; the second one analogously obtained integrating from $s_0$ to $1$, and respectively denoted by $\mathcal{J}^{\pm}_2$.

To control the part $\mathcal{J}^\pm_1$, we perform a change of variables whose inverse function is defined by
\begin{equation*}
  (\xi_\pm,\tau_\pm) \mapsto (\Psi^s_\pm)^{-1}(\xi_\pm, \tau_\pm):= \Gamma_\pm (s) = (X_\pm(s),T_\pm(s)),
\end{equation*}
for fixed $s \in [0,s_0]$ and $\tau_0$, and it is obtained solving~\eqref{eq:mapping} for $\xi_\pm$ instead of
$\xi_0$ and also implementing a change of variable in time.
In particular, 
\begin{align*}
    (\Psi_\pm^s)^{-1} (\xi_\pm, \tau_\pm) = (\mathfrak a_\pm^s \xi_\pm + \mathfrak b_\pm^s,  s \tau_0 + (1-s) \tau_\pm )
\end{align*} 
with the matrix $\mathfrak a_\pm^s$ and vector $\mathfrak b_\pm^s$ given
by
\begin{align*}
  &\mathfrak a^s _\pm := \mathsf T_{\pm} (s) - \mathsf W_\pm ^\delta (s) \big[\mathsf W_\pm ^\delta
    (1)\big]^{-1} \mathsf T_{\pm} (1)   ,       \qquad \qquad \mathfrak b^s _\pm := \mathsf W_\pm ^\delta (s) \big[\mathsf W_\pm ^\delta
    (1)\big]^{-1} \xi_0,
\end{align*}
where $\mathfrak a^s$ represents the linear mapping from the target initial point $\xi_\pm$ to the trajectory at time $s$, and the vector $\mathfrak b^s$ only depend on $s$ and $\xi_0$.
Since $s$ does not approach $1$, we can prove that the inverse change of
variables $(\psi^s_\pm)^{-1}$ is not singular when $s$ is close to $0$. Indeed, 
\begin{align*}
    |{\rm det}J_{\psi_\pm^s}|= |{\rm det}J_{(\psi_\pm^s)^{-1}}|^{-1} = 
    \left( {\rm det} \mathfrak{a}_\pm^s \right)^{-1}(1-s)^{-1}
\end{align*}
that is not singular when close to $0$ thanks to our assumption on $\alpha_i \in \left( 1 - \frac2p, 0 \right) \subset (-1, 0)$ for $p \in (1,2)$, and the fact that $ {\rm det} \mathfrak{a}_\pm^s \sim  1+o(s)$ as $s \to 0$.
Hence, since $\mathsf{T}^\delta_\pm$ is a lower triangular matrix with unitary
diagonal it is invertible for all $s$, and finally
$\mathfrak a^s_\pm$ is invertible with uniformly bounded inverse
on $s \in [0,s_0]$ for $s_0>0$ small enough. After the application of Fubini-Tonelli's Theorem, we apply this change
of variables to estimate $\mathcal{J}_1^\pm$:
\begin{align*}
  \mathcal{J}^{\pm}_1 &\leq   
  \frac{C R^{p} }{  |\Q_\pm|  }   \strokedint_{\Q^{0}} \int_{0}^{s_0}   s^{-\frac13 - \frac{p}{3}} \int_{\tilde \Q^{\pm}} |D_{m_{0}}u(y,t)|^{p} \,  |{\rm det}J_{\psi_\pm^s}| \, dy \, dt \, d\zeta_{0} \, ds \\
    &\quad + \frac{C R^{2p} \Lambda^{p} }{|\Q_\pm| } 
    \strokedint_{\Q^{0}} \int_{0}^{s_0} \int_{\tilde \Q^{\pm}} |D_{m_{0}} u(y,t)|^{p}  |{\rm det}J_{\psi_\pm^s}| \, dy \, dt \, d\zeta_{0} \, ds\\
    &\quad+  \frac{C R^{2p}}{ |\Q_\pm|} \strokedint_{\Q^{0}} \int_{0}^{s_0} 
     \int_{\tilde \Q^{\pm}} \left( |f(y,t)|^{p} \right)  |{\rm det}J_{\psi_\pm^s}| \, dy \, dt \, d\zeta_{0} \, ds \\
     &\leq  
   \frac{C R^{p}}{|\Q_\pm|}  
    \int_{\Q_{\tilde{\gamma} R}(z_0)}  |D_{m_{0}}u(y,t)|^{p} \strokedint_{\Q^{0}} \int_{0}^{s_0}   s^{-\frac13 - \frac{p}{3}}  \, |{\rm det}J_{\psi_\pm^s}|\, ds \, d\zeta_{0} \, dy \, dt \\
    &\quad +  \frac{C R^{2p} \Lambda^{p} }{ |\Q_\pm| }     \strokedint_{\Q^{0}} \int_{0}^{s_0}  |{\rm det}J_{\psi_\pm^s}| \, ds  \, d\zeta_{0} \, dy \, dt \\
    &\quad+ \frac{C R^{2p}}{  |\Q_\pm|}\int_{\Q_{\sqrt6 R}(z_0)} 
    |f(y,t)|^{p}   \left( 
    \strokedint_{\Q^{0}} \int_{0}^{s_0} 
       |{\rm det}J_{\psi_\pm^s}| \, ds \, d\zeta_{0}  \right) \, dy \, dt
    \\
    &\leq 
   \frac{C  R^{p}}{|\Q_\pm|}
    \frac{s_0^{\frac23 - \frac{p}{3}}}{(1-s_0)(\frac23 - \frac{p}{3})}
    \int_{\Q_{\widetilde\gamma_\Delta R}(z_0)}  |D_{m_{0}}u(y,t)|^{p} \, dy \, dt \\
    &\quad + \frac{C R^{2p} \Lambda^{p} }{  |\Q_\pm| }  
    \log [(1-s_0)^{-1}]\int_{\Q_{\widetilde\gamma_\Delta R}(z_0)}  |D_{m_{0}} u(y,t)|^{p}  \, dy \, dt \\
    &\quad+ C \frac{R^{2p}}{ |\Q_\pm|}
     \log [(1-s_0)^{-1}] \int_{\Q_{\widetilde\gamma_\Delta R}(z_0)} 
    \left( |f(y,t)|^{p} \right)  
     \, dy \, dt
\end{align*}
where $\tilde  \Q^{\pm} = \Psi^s_\pm (\Q^\pm)$.
Since there is an additional non-degenerate term in s, any singularity at
$s=0$ is ruled out.

The term $\mathcal{J}^\pm_2$ is controlled by using a change of variables whose inverse is defined as 
\begin{align*}
    (\xi_0, \tau_0) \mapsto (\tilde \Phi_\pm^s)^{-1}(\xi_0, \tau_0) = (\Phi^s_\pm, s \tau_0 + (1-s)\tau_\pm )
\end{align*}
for every fixed $\zeta_\pm$ and $s$, and where
$\Phi^s_\pm$ is the same change of variables  as before. Note that this time we also consider the time component, and hence the Jacobian of the transformation is not singular when $s$ is close to $1$ because it is given by 
\begin{align*}
    |{\rm\det} J_{\tilde \Phi_\pm^s}|=|{\rm\det} J_{(\tilde \Phi_\pm^s)^{-1}}|^{-1} 
    =|{\rm\det}( \mathfrak{A}_\pm^s)|^{-1} s^{-1},
\end{align*} 
where $\mathfrak{A}_\pm^s$ is defined in \eqref{eq:mapping}, and it is invertible in $[s_0,1]$, when $s_0 > 0$, see \cite[$\S$ 2 and Lemma 7]{ADGLMR24}.
Thus, by exchanging the order of integration by Fubini-Tonelli's theorem we get:
\begin{align*}
  \mathcal{J}^{\pm}_2 &\leq   
  \frac{C R^{p} }{  |\Q_0| } \strokedint_{\Q^{\pm}} \int_{s_0}^{1}   s^{-\frac13 - \frac{p}{3}} \int_{\tilde \Q^{0}} |D_{m_{0}}u(y,t)|^{p} \,  |{\rm det}J_{\tilde \Phi_\pm^s}| \, dy \, dt \, ds \, d\zeta_{\pm}  \\
    &\quad +  \frac{C R^{2p} \Lambda^{p} }{ |\Q_0| }  
    \strokedint_{\Q^{\pm}} \int_{s_0}^{1} \int_{\tilde \Q^{0}} |D_{m_{0}} u(y,t)|^{p}  |{\rm det}J_{\tilde \Phi_\pm^s}| \, dy \, dt \, ds \, d\zeta_{\pm}\\
    &\quad+   \frac{C  R^{2p} }{|\Q^{0}|    } \int_{s_0}^{1} 
     \int_{\tilde \Q^{0}} |f(y,t)|^{p}   |{\rm det}J_{\tilde \Phi_\pm^s}| \, dy \, dt  \, ds
     \, d\zeta_{\pm} \\
     &\leq 
  \frac{C R^{p} }{  |\Q_0|  }\int_{\Q_{\widetilde\gamma_\Delta R}(z_0)} |D_{m_{0}}u(y,t)|^{p}   \strokedint_{\Q^{\pm}} \int_{s_0}^{1}  
    s^{-\frac23 - \frac{p}{3} - \frac{1}{3p}} \, ds \, d\zeta_{\pm}  \, dy \, dt \\
    &\quad + \frac{CR^{2p} \Lambda^{p} }{ |\Q_0| }  
     \int_{\Q_{\widetilde\gamma_\Delta R}(z_0)} |D_{m_{0}} u(y,t)|^{p} 
    \strokedint_{\Q^{\pm}}  \int_{s_0}^{1} s^{-\frac13 - \frac{1}{3p}}  \, ds  \, d\zeta_{\pm} \, dy \, dt\\
    &\quad+  \frac{C  R^{2p} }{|\Q^{0}| }
     \int_{\Q_{\widetilde\gamma_\Delta R}(z_0)} |f(y,t)|^{p}  \strokedint_{\Q^{\pm}}   \int_{s_0}^{1} s^{-\frac13 - \frac{1}{3p}}  \, ds  \, d\zeta_{\pm}
     \, dy \, dt \\
     &\leq 
    \frac{C R^{p}  }{  |\Q_0|  }
     \left( s_0^{-\frac23 - \frac{p}{3} - \frac{1}{3p} + 1 } - 1\right) \int_{\Q_{\widetilde\gamma_\Delta R}(z_0)} |D_{m_{0}}u(y,t)|^{p}     \, dy \, dt \\
    &\quad +  \frac{ C  R^{2p} \Lambda^{p} }{ |\Q_0| }  
     \left( 1 - s_0^{ - \frac{1}{3p} + \frac23 }\right)
     \int_{\Q_{\widetilde\gamma_\Delta R}(z_0)} |D_{m_{0}} u(y,t)|^{p} 
     \, dy \, dt +  \frac{C R^{2p} }{|\Q^{0}| }
     \int_{\Q_{\widetilde\gamma_\Delta R}(z_0)} |f(y,t)|^{p}   \, dy \, dt
\end{align*}
where this time $\tilde \Q^0 = \tilde \Phi_\pm^s (\Q^0)$, we omitted that the estimate of the first piece would give a logarithm in $s_0$ when $p=1$, and we also included every additional constant term depending on $p$ in the constant $C$ without loss of generality, since we are only interested in tracking the precise dependence on $R$.

Putting everything together, and choosing without loss of generality $s_0 = \frac12$, we get 
\begin{align*}
    \mathcal{J} &= \strokedint_{\Q^{+}} |u(\zeta_{+}) - \langle u \rangle_{\Q^{-}}|^{p}d\zeta_{+}  \\
    &\leq \frac{C R^{p}}{ |\Q_0|  }    
      \int_{\Q_{\widetilde\gamma_\Delta R}(z_0)} |D_{m_{0}} u(y,t)|^{p}  
       \, dy \, dt   + \frac{C R^{p}  }{  |\Q_0|  }
     \int_{\Q_{\widetilde\gamma_\Delta R}(z_0)} |D_{m_{0}}u(y,t)|^{p}     \, dy \, dt \\
    & \quad + \frac{ C R^{2p} \Lambda^{p} }{ |\Q_0| }
     \int_{\Q_{\widetilde\gamma_\Delta R}(z_0)} |D_{m_{0}} u(y,t)|^{p} 
     \, dy \, dt + \frac{C R^{2p} }{|\Q^{0}| } 
     \int_{\Q_{\widetilde\gamma_\Delta R}(z_0)} |f(y,t)|^{p}   \, dy \, dt
\end{align*}
Then collecting equal terms, we recover
\begin{align*}
     \strokedint_{\Q^{+}} |u(\zeta_{+}) - \langle u \rangle_{\Q^{-}}|^{p}d\zeta_{+}  
    &\leq c(p, \kappa, \Lambda) \left( R^{p} +  R^{p}  + R^{2p} \Lambda^{p}  \right)
      \strokedint_{\Q_{\widetilde\gamma_\Delta R}(z_0)} |D_{m_{0}} u(y,t)|^{p}  
       \, dy \, dt  \\
    &\quad+ c(p, \kappa, \Lambda) R^{2p} 
     \strokedint_{\Q_{\widetilde\gamma_\Delta R}(z_0)} |f(y,t)|^{p}   \, dy \, dt
\end{align*}
Thus, by observing that for $R \in (0,1)$ it is true that $R^2 \leq R$, taking the $p$-root on both sides
yields the desired result. 
\end{proof}

Now, our aim is to prove the endpoint estimate $(P2)$ in Theorem \ref{thm:Tpoincare}. To pass from the range $p\in (1, 2)$ to $p=2$ we first establish a local integrability estimate for weak solutions. This estimate, established in the following lemma, allows us to combine the Poincar\'e inequality obtained in Theorem \ref{thm:poincare} with an additional gain of integrability and derive the $L^{2}$-estimate on a smaller cylinder. 
 
\begin{lemma} \label{lem:intermediate-tool}
Let $u\in H^{1}_{kin}(\Omega)$ be a weak solution to \eqref{defL1}. Let  $\gamma_2>\gamma_1>1$ and let $z_{0}\in \Omega$ and $R\in (0, 1)$ such that $\Q_{\gamma_2 R} (z_0)\Subset \Omega$.
	Then, 
    \begin{align*}
    \|u\|_{L^{2+\frac{4}{Q}}(\Q_{\gamma_{1} R} (z_{0}))} &\leq \frac{C}{(\gamma_{2}-\gamma_{1})^{4}} \max \left\{ K_{1}^{2}K_{2}^{2}, \frac{(\gamma_{2}-\gamma_{1})^{2}}{R^{2}}\right\} \|u\|_{L^{\frac{2Q+4}{Q+4}}(\Q_{\gamma_{2} R}(z_{0}))} \\
    &\quad + C \left(\gamma_{2}R + \frac{K_{1}\Lambda^{\frac{1}{2}}}{\gamma_{2}-\gamma_{1}}\right) \|f\|_{L^{2}(\Q_{\gamma_{2} R}(z_{0}))}
\end{align*}
where $K_{1}$ and $K_{2}$ are defined in \eqref{defnK1} and \eqref{defnK2} respectively, and the constant $C>0$ depends only on $\Lambda$, $C_{0}$, $C_{1}$, and the structural constants of $\K$, and $\widetilde{\gamma}_\Delta$, and is independent of $z_{0}$, $R$ and $u$.   
\end{lemma}
\begin{proof}
From now on, we fix $z_0 \in \Omega$ such that $\Q_{\gamma_2 R} (z_0)\Subset \Omega$ and
we denote $\Q_r := \Q_{r}(z_{0})$ for any $r>0$. Let $\gamma_{1}\leq s<t\leq \gamma_{2}$. 
Applying Corollary \ref{corT1} with $\rho=s R$ and $r=t R$ we find
\begin{align*}
    \|u\|_{L^{2+\frac{4}{Q}}(\Q_{s R})}\leq C \left[\max\left\{\tilde{C}_{1}(s, t)\tilde{C}_{2}(s, t), \frac{1}{(t-s)R}\right\} \|u\|_{L^{2}(\Q_{t R})} + \left(s R +\tilde{C}_{1}(s, t)\Lambda^{\frac{1}{2}}\right) \|f\|_{L^{2}(\Q_{t R})}\right]. 
\end{align*}
Let us point out that 
\begin{align}\label{defnK1}
    \tilde{C}_{1}(s, t)=1+ \frac{s}{t-s} + sR \|b\|_{L^{\infty}(\Q_{t R})} \leq \frac{\gamma_{2}-\gamma_{1}}{t-s} + \frac{\gamma_{2}}{t-s} +\frac{\gamma_{2}(\gamma_{2}-\gamma_{1})R \Lambda}{t-s}=:\frac{K_{1}}{t-s}
\end{align}
and 
\begin{align}\label{defnK2}
    \tilde{C}_{2}^{2}(s, t)&= \frac{C_{1}^{2}\Lambda^{4}}{(t-s)^{2}R^{2}} + \Lambda^{2}\|b\|^{2}_{L^{\infty}(\Q_{tR})} +\frac{C_{0}\Lambda}{s(t-s)R^{2}}+\Lambda \nonumber \\
    &\leq \frac{C_{1}^{2}\Lambda^{4}}{(t-s)^{2}R^{2}} + \frac{\Lambda^{4}(\gamma_{2}-\gamma_{1})^{2}}{(t-s)^{2}} +\frac{C_{0}\Lambda(\gamma_{2}-\gamma_{1})}{\gamma_{1}(t-s)^{2}R^{2}}+\frac{\Lambda (\gamma_{2}-\gamma_{1})^{2}}{(t-s)^{2}} =:\frac{K_{2}^{2}}{(t-s)^{2}}. 
\end{align}
These, together with $t-s\leq \gamma_{2}-\gamma_{1}$ yield
\begin{align*}
    \max\left\{\tilde{C}_{1}(s, t)\tilde{C}_{2}(s, t), \frac{1}{(t-s)R}\right\} \leq \max \left\{\frac{K_{1}K_{2}}{(t-s)^{2}}, \frac{\gamma_{2}-\gamma_{1}}{(t-s)^{2}R} \right\}=\frac{1}{(t-s)^{2}} \max \left\{ K_{1}K_{2}, \frac{\gamma_{2}-\gamma_{1}}{R}\right\}
\end{align*}
and 
\begin{align*}
    sR+\tilde{C}_{1}(s, t)\Lambda^{\frac{1}{2}} \leq \frac{\gamma_{2}(\gamma_{2}-\gamma_{1})R + K_{1}\Lambda^{\frac{1}{2}}}{t-s}. 
\end{align*}
So we get 
\begin{align*}
    \|u\|_{L^{2+\frac{4}{Q}}(\Q_{s R})}\leq \frac{C}{(t-s)^{2}} \max \left\{ K_{1}K_{2}, \frac{\gamma_{2}-\gamma_{1}}{R}\right\} \|u\|_{L^{2}(\Q_{t R})} + \frac{C}{t-s} \left[\gamma_{2}(\gamma_{2}-\gamma_{1})R + K_{1}\Lambda^{\frac{1}{2}}\right] \|f\|_{L^{2}(\Q_{t R})} , 
\end{align*}
Using H\"older's inequality with exponents $2+\frac{4}{Q}$ and $\frac{2Q+4}{Q+4}$ and then Young's inequality, for every $\e>0$ we find
\begin{align*}
    \|u\|_{L^{2}(\Q_{t R})} &\leq \|u\|_{L^{2+\frac{4}{Q}}(\Q_{t R})}^{\frac{1}{2}} \|u\|_{L^{\frac{2Q+4}{Q+4}}(\Q_{t R})}^{\frac{1}{2}}\\
    &\leq \e \|u\|_{L^{2+\frac{4}{Q}}(\Q_{t R})} + \frac{1}{4\e} \|u\|_{L^{\frac{2Q+4}{Q+4}}(\Q_{t R})}. 
\end{align*}
Combining the previous estimates we get 
\begin{align*}
    \|u\|_{L^{2+\frac{4}{Q}}(\Q_{s R})}&\leq \frac{C\e}{(t-s)^{2}} \max \left\{ K_{1}K_{2}, \frac{\gamma_{2}-\gamma_{1}}{R}\right\} \|u\|_{L^{2+\frac{4}{Q}}(\Q_{t R})} \\
    &\quad + \frac{C}{4\e (t-s)^{2}} \max \left\{ K_{1}K_{2}, \frac{\gamma_{2}-\gamma_{1}}{R}\right\} \|u\|_{L^{\frac{2Q+4}{Q+4}}(\Q_{t R})} \\
    &\quad + \frac{C}{t-s} \left[\gamma_{2}(\gamma_{2}-\gamma_{1})R + K_{1}\Lambda^{\frac{1}{2}}\right] \|f\|_{L^{2}(\Q_{t R})}. 
\end{align*}
Choose $\e>0$ such that $\frac{C\e}{(t-s)^{2}} \max \left\{ K_{1}K_{2}, \frac{\gamma_{2}-\gamma_{1}}{R}\right\}=\frac{1}{2}$. With this choice of $\e$, and using $\Q_{tR}\subset \Q_{\gamma_{2}R}$, we find
\begin{align}\label{newLT1}
    \|u\|_{L^{2+\frac{4}{Q}}(\Q_{s R})}&\leq \frac{1}{2}\|u\|_{L^{2+\frac{4}{Q}}(\Q_{t R})} + \frac{C^{2}}{2(t-s)^{4}} \max \left\{ K_{1}^{2}K_{2}^{2}, \frac{(\gamma_{2}-\gamma_{1})^{2}}{R^{2}}\right\} \|u\|_{L^{\frac{2Q+4}{Q+4}}(\Q_{\gamma_{2} R})} \nonumber \\
    &\quad + \frac{C}{t-s} \left[\gamma_{2}(\gamma_{2}-\gamma_{1})R + K_{1}\Lambda^{\frac{1}{2}}\right] \|f\|_{L^{2}(\Q_{\gamma_{2} R})}. 
\end{align}
Denote by 
\begin{align*}
    &H(s)=\|u\|_{L^{2+\frac{4}{Q}}(\Q_{s R})}, \\
    &A=\frac{C^{2}}{2} \max \left\{ K_{1}^{2}K_{2}^{2}, \frac{(\gamma_{2}-\gamma_{1})^{2}}{R^{2}}\right\} \|u\|_{L^{\frac{2Q+4}{Q+4}}(\Q_{\gamma_{2} R})}, \\
    &B=C\left[\gamma_{2}(\gamma_{2}-\gamma_{1})R + K_{1}\Lambda^{\frac{1}{2}}\right] \|f\|_{L^{2}(\Q_{\gamma_{2} R})}
\end{align*}
then \eqref{newLT1} becomes 
\begin{align*}
    H(s)\leq \frac{1}{2}H(t) +\frac{A}{(t-s)^{4}} + \frac{B}{t-s}. 
\end{align*}
Applying \cite[Lemma 6.1]{Giusti} we obtain
\begin{align*}
    H(\gamma_{1}) \leq c \left[ \frac{A}{(\gamma_{2}-\gamma_{1})^{4}} +\frac{B}{\gamma_{2}-\gamma_{1}} \right], 
\end{align*}
where, following the notation of \cite[Lemma 6.1]{Giusti}, the constant $c$ only depends on $\alpha=4$ and $\theta=\frac12$,
or equivalently, 
\begin{align*}
    \|u\|_{L^{2+\frac{4}{Q}}(\Q_{\gamma_{1} R})} &\leq c \left\{\frac{C^{2}}{2(\gamma_{2}-\gamma_{1})^{4}} \max \left\{ K_{1}^{2}K_{2}^{2}, \frac{(\gamma_{2}-\gamma_{1})^{2}}{R^{2}}\right\} \|u\|_{L^{\frac{2Q+4}{Q+4}}(\Q_{\gamma_{2} R})} \right. \\
    &\quad \left. + \frac{C}{\gamma_{2}-\gamma_{1}}\left[\gamma_{2}(\gamma_{2}-\gamma_{1})R + K_{1}\Lambda^{\frac{1}{2}}\right] \|f\|_{L^{2}(\Q_{\gamma_{2} R})}\right\}.
\end{align*}
\end{proof}

\begin{corollary}[Poincar\'e inequality in $L^2$] \label{cor:higher-p} Let $\Delta>2c^2$ be fixed. Let $z_0\in\Omega$ and $R\in(0,1)$ be such that $\Q_{\widetilde\gamma_\Delta R}(z_0)\Subset\Omega$, with $\widetilde\gamma_\Delta$ defined as in \eqref{eq:gamma} with the choice of $p=\frac{2Q+4}{Q+4}$. Let $\Q^-$ be the past cylinder defined in \eqref{eq:cyl-p}. If $u\in H^1_{\rm kin}(\Omega)$ is a weak solution to \eqref{defL1}, then 
\begin{align*} 
\left( \strokedint_{\Q_{\frac R2}(z_0)} \left| u-\langle u\rangle_{\Q^-} \right|^2\,dz \right)^{\frac12} 
\leq C_\Delta^2 R \left( \strokedint_{\Q_{\widetilde\gamma_\Delta R}(z_0)} |D_{m_0}u|^2\,dz \right)^{\frac12} + C_\Delta^2 R \left( \strokedint_{\Q_{\widetilde\gamma_\Delta R}(z_0)} |f|^2\,dz \right)^{\frac12}. 
\end{align*} 
The constant $C_\Delta^2>0$ depends on $\Lambda$, $\kappa$, $B$, $C_0$, $C_1$ (respectively introduced in \eqref{c0} and \eqref{c1}), and is independent of $z_{0}$, $R$ and $u$. \end{corollary}

\begin{proof}
Even if the trajectory in the proof of the Poincare inequality seems to give a Poincar\'e inequality only for exponents in $(1,2)$, combining Theorem \ref{thm:poincare} with Lemma \ref{lem:intermediate-tool} gives an estimate in $L^{2+\frac{4}{Q}}$ on a smaller cylinder. Then, H\"older inequality yields the desired $L^{2}$-estimate.

We denote $\Q_r := \Q_{r}(z_{0})$ for any $r>0$. Let us note that if $u$ is a weak solution to \eqref{defL1} then also $u-\langle u\rangle_{\Q^{-}}$ is a weak solution to \eqref{defL1}. 
Set $\hat{R}=\frac{R}{4}$. 
Applying Lemma \ref{lem:intermediate-tool} with $R$ replaced by $\hat{R}$, $\gamma_{1}=2$ and $\gamma_{2}=4$, we obtain  
\begin{align*}
    \|u-\langle u\rangle_{\Q^{-}}\|_{L^{2+\frac{4}{Q}} (\Q_{\frac{R}{2}})} \leq \frac{C}{16} \max \left\{K_{1}^{2}K_{2}^{2}, \frac{64}{R^{2}} \right\} \|u-\langle u\rangle_{\Q^{-}}\|_{L^{\frac{2Q+4}{Q+4}} (\Q_{R})} + C \left( R+ \frac{K_{1}\Lambda^{\frac{1}{2}}}{2}\right) \|f\|_{L^{2}(\Q_{R})}. 
\end{align*}
With $\hat R=R/4$, $\gamma_1=2$, and $\gamma_2=4$,
the definitions \eqref{defnK1} and \eqref{defnK2} give
\begin{align*}
K_1 &= 6+2R\Lambda \leq 6+2\Lambda,\\
K_2^2 &=
\frac{16C_1^2\Lambda^4}{R^2}
+4\Lambda^4
+\frac{16C_0\Lambda}{R^2}
+4\Lambda
\leq \frac{C}{R^2},
\end{align*}
since $R\in(0,1)$.

Hence, 
$$
\frac{C}{16} \max \left\{K_{1}^{2}K_{2}^{2}, \frac{64}{R^{2}} \right\}\leq \frac{C}{16} \max \left\{ \frac{C}{R^{2}}, \frac{64}{R^{2}}\right\} \leq \frac{C}{R^{2}}
$$
and
$$
C \left( R+ \frac{K_{1}\Lambda^{\frac{1}{2}}}{2}\right) \leq C \left(1+ \frac{C \Lambda^{\frac{1}{2}}}{2}\right)\leq C, 
$$
up to relabeling the universal constant $C$.
Therefore, 
\begin{align*}
    \|u-\langle u\rangle_{\Q^{-}}\|_{L^{2+\frac{4}{Q}} (\Q_{\frac{R}{2}})} \leq \frac{C}{R^{2}} \|u-\langle u\rangle_{\Q^{-}}\|_{L^{\frac{2Q+4}{Q+4}} (\Q_{R})} + C  \|f\|_{L^{2}(\Q_{R})}. 
\end{align*}
Now we first apply Theorem \ref{thm:poincare} with $p=\frac{2Q+4}{Q+4}\in (1, 2)$, and then we multiply both sides by $|\Q_{R}|^{\frac{Q+4}{2Q+4}}$, so we find
\begin{align*}
    \|u-\langle u\rangle_{\Q^{-}}\|_{L^{\frac{2Q+4}{Q+4}} (\Q_{R})} \leq CR \left(\frac{|\Q_{R}|}{|\Q_{\widetilde\gamma_\Delta R}|}\right)^{\frac{Q+4}{2Q+4}} \|D_{m_{0}}u\|_{L^{\frac{2Q+4}{Q+4}}(\Q_{\widetilde\gamma_\Delta R})} + CR^{2} \left(\frac{|\Q_{R}|}{|\Q_{\widetilde\gamma_\Delta R}|}\right)^{\frac{Q+4}{2Q+4}} \|f \|_{L^{\frac{2Q+4}{Q+4}}(\Q_{\widetilde\gamma_\Delta R})}
\end{align*}
where $\widetilde\gamma_\Delta$ is defined as in \eqref{eq:gamma} with the choice of $p=\frac{2Q+4}{Q+4}$.
Combining these inequalities, we obtain
\begin{align}\label{eq:pT2}
    &\|u-\langle u\rangle_{\Q^{-}}\|_{L^{2+\frac{4}{Q}} (\Q_{\frac{R}{2}})} \nonumber \\
    &\leq \frac{C}{R} \left(\frac{|\Q_{R}|}{|\Q_{\widetilde\gamma_\Delta R}|}\right)^{\frac{Q+4}{2Q+4}} \|D_{m_{0}}u\|_{L^{\frac{2Q+4}{Q+4}}(\Q_{\widetilde\gamma_\Delta R})}+ C \left(\frac{|\Q_{R}|}{|\Q_{\widetilde\gamma_\Delta R}|}\right)^{\frac{Q+4}{2Q+4}} \|f \|_{L^{\frac{2Q+4}{Q+4}}(\Q_{\widetilde\gamma_\Delta R})}
    + C  \|f\|_{L^{2}(\Q_{R})}.
\end{align}
Using H\"older's inequality, \eqref{measure} and recalling that $R<1$, we obtain
\begin{align}\label{eq:TCor1}
    \|u-\langle u\rangle_{\Q^{-}}\|_{L^{2+\frac{4}{Q}} (\Q_{\frac{R}{2}})} &\leq \frac{C}{R} \frac{|\Q_{R}|^{\frac{Q+4}{2Q+4}}}{|\Q_{\widetilde\gamma_\Delta  R}|^{\frac{1}{2}}} \|D_{m_{0}}u\|_{L^{2}(\Q_{\widetilde\gamma_\Delta R})}+ C \left(\frac{|\Q_{R}|^{\frac{Q+4}{2Q+4}}}{|\Q_{\widetilde\gamma_\Delta R}|^{\frac{1}{2}}} +1\right) \|f \|_{L^{2}(\Q_{\tilde{\gamma}R})} \nonumber\\
    &=C \omega^{\frac{1}{Q+2}} \widetilde\gamma_\Delta ^{-\frac{Q+2}{2}} \|D_{m_{0}}u\|_{L^{2}(\Q_{\widetilde\gamma_\Delta R})} + C \left( \omega^{\frac{1}{Q+2}} \widetilde\gamma_\Delta^{-\frac{Q+2}{2}} R +1\right)\|f \|_{L^{2}(\Q_{\widetilde\gamma_\Delta R})} \nonumber\\
    &\leq C \omega^{\frac{1}{Q+2}} \widetilde\gamma_\Delta^{-\frac{Q+2}{2}} \|D_{m_{0}}u\|_{L^{2}(\Q_{\widetilde\gamma_\Delta R})} + C \left( \omega^{\frac{1}{Q+2}} \widetilde\gamma_\Delta^{-\frac{Q+2}{2}} +1\right)\|f \|_{L^{2}(\Q_{\widetilde\gamma_\Delta R})}. 
\end{align}
On the other hand, using H\"older's inequality and \eqref{measure} we find
\begin{align}\label{eq:TCor2}
    \|u-\langle u\rangle_{\Q^{-}}\|_{L^{2} (\Q_{\frac{R}{2}})} \leq |\Q_{\frac{R}{2}}|^{\frac{1}{Q+2}} \|u-\langle u\rangle_{\Q^{-}}\|_{L^{2+\frac{4}{Q}} (\Q_{\frac{R}{2}})} = \omega^{\frac{1}{Q+2}} \frac{R}{2}\|u-\langle u\rangle_{\Q^{-}}\|_{L^{2+\frac{4}{Q}} (\Q_{\frac{R}{2}})}. 
\end{align}
Combining \eqref{eq:TCor1} and \eqref{eq:TCor2}, we obtain 
\begin{align*}
    \|u-\langle u\rangle_{\Q^{-}}\|_{L^{2}(\Q_{\frac{R}{2}})}\leq \frac{C}{2}\omega^{\frac{2}{Q+2}}\tilde{\gamma}^{-\frac{Q+2}{2}} R \|D_{m_{0}}u\|_{L^{2}(\Q_{\widetilde\gamma_\Delta R})}  + \frac{C}{2}\omega^{\frac{1}{Q+2}} \left( \omega^{\frac{1}{Q+2}} \tilde{\gamma}^{-\frac{Q+2}{2}} +1\right) R \|f \|_{L^{2}(\Q_{\tilde{\gamma}_\Delta R})}. 
\end{align*}
Dividing by $|\Q_{\frac{R}{2}}|^{\frac{1}{2}}$, and taking into account \eqref{measure}, we obtain the desired estimate. 
This concludes the proof. 
\end{proof}

\begin{proof}[Proof of Theorem \ref{thm:Tpoincare}]
Assertion $(P1)$ follows from Theorem \ref{thm:poincare}, while assertion $(P2)$ follows from Corollary \ref{cor:higher-p}.
\end{proof}


\section{Higher gradient integrability}\label{sec:higher}
In this section, we prove the quantitative higher integrability estimate for the gradient stated in Theorem \ref{thm:higher}. We then use this result to derive a Poincar\`e inequality for exponents greater than $2$, as stated in Corollary \ref{cor:TP2}.

\begin{proof}[Proof of Theorem~\ref{thm:higher}]
Fix $\gamma=4\widetilde\gamma_\Delta$, where $\widetilde\gamma_\Delta$ derives from Corollary \ref{cor:higher-p}. Let $\bar{R}\in (0, \frac{1}{4})$ and let $\zeta \in \Omega$ be such that $\Q_{\gamma \bar{R}}(\zeta)\Subset \Omega$. 

Let $z_{0}\in \Omega$ and $r\in (0, \bar{R}]$ be such that $\Q_{\gamma r}(z_{0}) \subset \Q_{\gamma \bar{R}}(\zeta)$. For simplicity we write $\Q_{s}=\Q_{s}(z_{0})$ for every $s>0$. 

Applying Proposition \ref{prop:cacc} with radii $r$ and $2r$, using $r\leq \bar{R}<1$, and taking integral averages, we get 
\begin{align}\label{eq:Ts6-1}
    \strokedint_{\Q_{r}} |D_{m_{0}} u|^{2} \, dz \leq \frac{C}{r^{2}} \strokedint_{\Q_{2r}} |u-\langle u\rangle_{\Q^{-}}|^{2} \, dz+ C \strokedint_{\Q_{2r}}|f|^{2}\, dz.  
\end{align}
Let us note that by H\"older's inequality
\begin{align}\label{eq:Ts6-2}
    \|u-\langle u\rangle_{\Q^{-}}\|_{L^{2} (\Q_{2r})}\leq |\Q_{2r}|^{\frac{1}{Q+2}} \|u-\langle u\rangle_{\Q^{-}}\|_{L^{2+\frac{4}{Q}} (\Q_{2r})}. 
\end{align}
Proceeding as in the proof of Corollary \ref{cor:higher-p}, with $R$ replaced by $4r$, and recalling that 
$\gamma= 4\tilde{\gamma}_\Delta$ we arrive at \eqref{eq:pT2}, that is
\begin{align}\label{eq:Ts6-3}
    &\|u-\langle u\rangle_{\Q^{-}}\|_{L^{2+\frac{4}{Q}} (\Q_{2r})} \nonumber \\
    &\leq \frac{C}{4r} \left(\frac{|\Q_{4r}|}{|\Q_{\gamma r}|}\right)^{\frac{Q+4}{2Q+4}} \|D_{m_{0}}u\|_{L^{\frac{2Q+4}{Q+4}}(\Q_{\gamma r})}+ C \left(\frac{|\Q_{4r}|}{|\Q_{\gamma r}|}\right)^{\frac{Q+4}{2Q+4}} \|f \|_{L^{\frac{2Q+4}{Q+4}}(\Q_{\gamma r})}+ C \|f\|_{L^{2}(\Q_{4r})}. 
\end{align}
Combining \eqref{eq:Ts6-2} and \eqref{eq:Ts6-3}, using \eqref{measure} and $\gamma>4$ we deduce
\begin{align}\label{eq:Ts6-4}
    &\|u-\langle u\rangle_{\Q^{-}}\|_{L^{2} (\Q_{2r})} \nonumber \\
    &\leq \frac{C}{4r} |\Q_{2r}|^{\frac{1}{Q+2}} \left(\frac{|\Q_{4r}|}{|\Q_{\gamma r}|}\right)^{\frac{Q+4}{2Q+4}} \|D_{m_{0}}u\|_{L^{\frac{2Q+4}{Q+4}}(\Q_{\gamma r})}+ C |\Q_{2r}|^{\frac{1}{Q+2}} \left(\frac{|\Q_{4r}|}{|\Q_{\gamma r}|}\right)^{\frac{Q+4}{2Q+4}} \|f \|_{L^{\frac{2Q+4}{Q+4}}(\Q_{\gamma r})} \nonumber\\
    &\quad+ C |\Q_{2r}|^{\frac{1}{Q+2}}  \|f\|_{L^{2}(\Q_{4r})} \nonumber\\
    &\leq C \omega^{\frac{1}{Q+2}} \gamma^{-\frac{Q+4}{2}}\|D_{m_{0}}u\|_{L^{\frac{2Q+4}{Q+4}}(\Q_{\gamma r})} + Cr \omega^{\frac{1}{Q+2}} \gamma^{-\frac{Q+4}{2}} \|f \|_{L^{\frac{2Q+4}{Q+4}}(\Q_{\gamma r})}+ Cr \omega^{\frac{1}{Q+2}}\|f\|_{L^{2}(\Q_{\gamma r})}. 
\end{align}
Applying H\"older's inequality with exponents $\frac{Q+4}{Q+2}$ and $\frac{Q+4}{2}$, we have 
\begin{align*}
    \|f \|_{L^{\frac{2Q+4}{Q+4}}(\Q_{\gamma r})} \leq |\Q_{\gamma r}|^{\frac{1}{Q+2}} \|f\|_{L^{2}(\Q_{\gamma r})}.
\end{align*}
This together with \eqref{eq:Ts6-4}, \eqref{measure} and $r<1$, yields
\begin{align*}
    &\|u-\langle u\rangle_{\Q^{-}}\|_{L^{2} (\Q_{2r})} \\
    &\leq C \omega^{\frac{1}{Q+2}} \gamma^{-\frac{Q+4}{2}}\|D_{m_{0}}u\|_{L^{\frac{2Q+4}{Q+4}}(\Q_{\gamma r})} + C r^{2} \omega^{\frac{2}{Q+2}} \gamma^{-\frac{Q+2}{2}} \|f \|_{L^{2}(\Q_{\gamma r})}+ Cr \omega^{\frac{1}{Q+2}}\|f\|_{L^{2}(\Q_{\gamma r})}\\
    &\leq C \omega^{\frac{1}{Q+2}} \gamma^{-\frac{Q+4}{2}}\|D_{m_{0}}u\|_{L^{\frac{2Q+4}{Q+4}}(\Q_{\gamma r})} + C r \omega^{\frac{1}{Q+2}} \left[\omega^{\frac{1}{Q+2}} \gamma^{-\frac{Q+2}{2}} +1 \right]\|f\|_{L^{2}(\Q_{\gamma r})}.
\end{align*}
Dividing by $|\Q_{2r}|^{\frac{1}{2}}$, using
$$
\|D_{m_{0}}u\|_{L^{\frac{2Q+4}{Q+4}}(\Q_{\gamma r})}= |\Q_{\gamma r}|^{\frac{Q+4}{2Q+4}} \left(\strokedint_{\Q_{\gamma r}} |D_{m_{0}}u|^{\frac{2Q+4}{Q+4}}\, dz \right)^{\frac{Q+4}{2Q+4}}
$$
and
$$
\|f\|_{L^{2}(\Q_{\gamma r})} = |\Q_{\gamma r}|^{\frac{1}{2}} \left( \strokedint_{\Q_{\gamma r}} |f|^{2}\, dz \right)^{\frac{1}{2}}, 
$$
we find 
\begin{align*}
    &\left(\strokedint_{\Q_{2r}} |u-\langle u\rangle_{\Q^{-}}|^{2}\, dz\right)^{\frac{1}{2}} \\
    &\leq C \omega^{\frac{2}{Q+2}}r \left( \strokedint_{\Q_{\gamma r}} |D_{m_{0}}u|^{\frac{2Q+4}{Q+4}} \, dz \right)^{\frac{Q+4}{2Q+4}} + C \omega^{\frac{1}{Q+2}}r \left[\omega^{\frac{1}{Q+2}}+\gamma^{\frac{Q+2}{2}} \right]\left(\strokedint_{\Q_{\gamma r}} |f|^{2}\, dz\right)^{\frac{1}{2}} 
\end{align*}
Using $(a+b)^{2}\leq 2a^{2}+ 2b^{2}$, 
\begin{align}\label{eq:Ts6-5}
    &\strokedint_{\Q_{2r}} |u-\langle u\rangle_{\Q^{-}}|^{2}\, dz \nonumber \\
    &\leq C \omega^{\frac{4}{Q+2}}r^{2} \left( \strokedint_{\Q_{\gamma r}} |D_{m_{0}}u|^{\frac{2Q+4}{Q+4}} \, dz \right)^{\frac{Q+4}{Q+2}} + C \omega^{\frac{2}{Q+2}}r^{2} \left[\omega^{\frac{1}{Q+2}}+\gamma^{\frac{Q+2}{2}} \right]^{2} \strokedint_{\Q_{\gamma r}} |f|^{2}\, dz. 
\end{align}
Putting \eqref{eq:Ts6-5} into \eqref{eq:Ts6-1}, and using $\Q_{2r}\subset \Q_{\gamma r}$ we find
\begin{align}\label{eq:Ts6-6}
    &\strokedint_{\Q_{r}} |D_{m_{0}}u|^{2}\, dz \nonumber\\
    &\leq C \omega^{\frac{4}{Q+2}} \left( \strokedint_{\Q_{\gamma r}} |D_{m_{0}}u|^{\frac{2Q+4}{Q+4}} \, dz \right)^{\frac{Q+4}{Q+2}} + C\left\{ \omega^{\frac{2}{Q+2}} \left[\omega^{\frac{1}{Q+2}}+\gamma^{\frac{Q+2}{2}} \right]^{2} +\gamma^{Q+2}\right\}\strokedint_{\Q_{\gamma r}} |f|^{2}\, dz\nonumber\\
    &\leq \hat{C} \left[ \left( \strokedint_{\Q_{\gamma r}} |D_{m_{0}}u|^{\frac{2Q+4}{Q+4}} \, dz \right)^{\frac{Q+4}{Q+2}} + \strokedint_{\Q_{\gamma r}} |f|^{2}\, dz\right]
\end{align}
where $\hat{C}=1+C \max \left\{ \omega^{\frac{4}{Q+2}}, \omega^{\frac{2}{Q+2}} \left[\omega^{\frac{1}{Q+2}}+\gamma^{\frac{Q+2}{2}} \right]^{2} +\gamma^{Q+2}\right \}>1$. By the global bound on $b$ and the estimates in the proof of Corollary \ref{cor:higher-p}, $\hat C$ can be chosen independently of $z_0$, $r$, $\zeta$, and $\bar R$.

To apply Theorem \ref{thm:G1} we need $f\in L^{2+\delta}_{loc}(\Omega)$ for some $\delta>0$. Indeed, choosing $h=|f|^{\frac{2Q+4}{Q+4}}$, the requirement $h\in L^{\sigma}$ where $\sigma>q=\frac{Q+4}{Q+2}$, forces $f$ to have an integrability exponent strictly greater than $2$. Assumption $(\textbf L)$ does not provide this, so the forthcoming application of Gehring's lemma is not justified unless we consider the extra assumption $f\in L^{2+\delta}_{loc}(\Omega)$ for some $\delta>0$ introduced in the statement of this theorem. 
To conclude, now we set
\begin{align*}
    g=|D_{m_{0}}u|^{\frac{2Q+4}{Q+4}}, \quad h=|f|^{\frac{2Q+4}{Q+4}}, \quad q=\frac{Q+4}{Q+2}>1. 
\end{align*}
With this choice we have $g^{q}=|D_{m_{0}}u|^{2}$ and $h^{q}=|f|^{2}$, so \eqref{eq:Ts6-6} becomes
\begin{align*}
    \strokedint_{\Q_{r}} g^{q}\, dz \leq \hat{C} \left[\left(\strokedint_{\Q_{\gamma r}} g\, dz \right)^{q} +\strokedint_{\Q_{\gamma r}} h^{q}\, dz \right]. 
\end{align*}
Since $u\in H^{1}_{kin}(\Omega)$ and $g^{q}=|D_{m_{0}}u|^{2}$, we have $g\in L^{q}(\Q_{\gamma \bar{R}}(\zeta))$. Let us define 
$$
\sigma=\frac{(2+\delta)(Q+4)}{2Q+4}= \left(1+\frac{\delta}{2}\right)q>q. 
$$
Thanks to $f\in L^{2+\delta}_{loc}(\Omega)$ we have
$$
\int_{\Q_{\gamma \bar{R}}(\zeta)} h^{\sigma} \, dz = \int_{\Q_{\gamma \bar{R}}(\zeta)} |f|^{2+\delta}\, dz <\infty,  
$$
so $h\in L^{\sigma}(\Q_{\gamma \bar{R}}(\zeta))$, and all the assumptions of Theorem \ref{thm:G1} are satisfied (with $\beta$ replaced by $\hat{C}$). 

Let $\bar{q}>q$ given by Theorem \ref{thm:G1}. Then for every $p\in [q, \bar{q})$, we have 
\begin{align}\label{eq:Ts6-7}
    \left(\strokedint_{\Q_{\bar{R}}(\zeta)} g^{p}\, dz \right)^{\frac{1}{p}} \leq C_{G} \left[ \left( \strokedint_{\Q_{\gamma \bar{R}}(\zeta)} g^{q}\, dz\right)^{\frac{1}{q}} + \left( \strokedint_{\Q_{\gamma \bar{R}}(\zeta)} h^{p}\, dz \right)^{\frac{1}{p}} \right]. 
\end{align}
Choose 
$$
0<\e <\frac{2Q+4}{Q+4}(\bar{q}-q),
$$
and set $p=\frac{(2+\e)(Q+4)}{2Q+4}$. 
We note that $p=\left(1+\frac{\e}{2}\right)q>q$ and $p-q=\frac{\e}{2}q=\frac{\e(Q+4)}{2Q+4}>0$. From the choice of $\e$ it follows that $p=q+\frac{\e(Q+4)}{2Q+4}<\bar{q}$. Hence, $q<p<\bar{q}\leq \sigma$, so $\e<\delta$. 
With this choice of $p$ we find
\begin{align*}
    g^{p}=|D_{m_{0}}u|^{2+\e}\quad \mbox{ and } \quad h^{p}= |f|^{2+\e}. 
\end{align*} 
Hence \eqref{eq:Ts6-7} becomes
\begin{align*}
    \left(\strokedint_{\Q_{\bar{R}}(\zeta)} |D_{m_{0}}u|^{2+\e} \, dz \right)^{\frac{1}{2+\e}} &\leq C_{G}^{\frac{Q+4}{2Q+4}} \left[ \left( \strokedint_{\Q_{\gamma \bar{R}}(\zeta)} |D_{m_{0}}u|^{2} \, dz\right)^{\frac{1}{q}} + \left( \strokedint_{\Q_{\gamma \bar{R}}(\zeta)} |f|^{2+\e}\, dz \right)^{\frac{1}{p}} \right]^{\frac{Q+4}{2Q+4}} \\
    &\leq C_{G}^{\frac{Q+4}{2Q+4}} \left[ \left( \strokedint_{\Q_{\gamma \bar{R}}(\zeta)} |D_{m_{0}}u|^{2} \, dz\right)^{\frac{1}{2}} + \left( \strokedint_{\Q_{\gamma \bar{R}}(\zeta)} |f|^{2+\e}\, dz \right)^{\frac{1}{2+\e}} \right] \\
    &\leq C_{G}^{\frac{Q+4}{2Q+4}} \left[ \left( \strokedint_{\Q_{\gamma \bar{R}}(\zeta)} |D_{m_{0}}u|^{2} \, dz\right)^{\frac{1}{2}} + \left( \strokedint_{\Q_{\gamma \bar{R}}(\zeta)} |f|^{2+\delta}\, dz \right)^{\frac{1}{2+\delta}} \right], 
\end{align*}
where we also used H\"older's inequality with exponents $\frac{2+\delta}{2+\e}$ and $\frac{2+\delta}{\delta-\e}$. 
Hence we find that $D_{m_{0}}u\in L^{2+\e}(\Q_{\bar{R}}(\zeta))$ and the following estimate hold
\begin{align*}
    \left(\strokedint_{\Q_{\bar{R}}(\zeta)} |D_{m_{0}}u|^{2+\e} \, dz \right)^{\frac{1}{2+\e}}\leq C_{G}^{\frac{Q+4}{2Q+4}}  \left[ \left( \strokedint_{\Q_{\gamma \bar{R}}(\zeta)} |D_{m_{0}}u|^{2} \, dz\right)^{\frac{1}{2}} + \left( \strokedint_{\Q_{\gamma \bar{R}}(\zeta)} |f|^{2+\delta}\, dz \right)^{\frac{1}{2+\delta}} \right].
\end{align*}
Note that since $q \leq p$ we have $\frac1q - \frac1p \geq 0$, thus the constant appearing in the above inequality can be estimates by one that is independent of $\overline R$, given that $\bar R \in (0, \frac14)$.
This concludes the proof. 
\end{proof}

\begin{corollary}\label{cor:TP2}
    Under the assumptions of Theorem \ref{thm:higher}, let $2<p<\min \left\{ 2+\frac{4}{Q}, 2+\e \right\}$. For every $R\in (0, 1)$ such that $\Q_{\widetilde\gamma_\Delta R}(z_{0})\Subset \Q_{\bar{R}}(\zeta)$ we have 
    \begin{align*}
    \left( \strokedint_{\Q_{\frac{R}{2}}(z_{0})} |u-\langle u\rangle_{\Q^{-}}|^{p}\, dz \right)^{\frac{1}{p}} &\leq C R \omega^{\frac{2}{Q+2}} \left( \strokedint_{\Q_{\widetilde\gamma_\Delta R}(z_{0})} |D_{m_{0}}u|^{p}\, dz \right)^{\frac{1}{p}} \\
    &\quad + CR \left[ \omega^{\frac{2}{Q+2}} + \omega^{\frac{1}{Q+2}} \widetilde\gamma_\Delta ^{\frac{Q+2}{2}} \right] \left( \strokedint_{\Q_{\widetilde\gamma_\Delta R}(z_{0})} |f|^{p}\, dz \right)^{\frac{1}{p}}, 
\end{align*}
where $C>0$ depends on $\Lambda$, $\kappa$, $B$, $C_0$, $C_1$ (respectively introduced in \eqref{c0} and \eqref{c1}), and is independent of $z_{0}$, $R$ and $u$.
\end{corollary}

\begin{proof}
Let $\bar R\in(0,\frac14)$.
Let $2<p<\min \left\{ 2+\frac{4}{Q}, 2+\e \right\}$ where $\e$ is given by Theorem \ref{thm:higher}. Using H\"older inequality with exponents $\frac{2Q+4}{pQ}$ and $\frac{2Q+4}{2Q+4-pQ}$, and \eqref{eq:TCor1} we obtain 
\begin{align}\label{eq:Ts6-8}
    \|u-\langle u\rangle_{\Q^{-}}\|_{L^{p}(\Q_{\frac{R}{2}})} &\leq |\Q_{\frac{R}{2}}|^{\frac{1}{p}-\frac{Q}{2Q+4}} \|u-\langle u\rangle_{\Q^{-}}\|_{L^{2+\frac{4}{Q}}(\Q_{\frac{R}{2}})} \nonumber\\
    &\leq  C |\Q_{\frac{R}{2}}|^{\frac{1}{p}-\frac{Q}{2Q+4}} \left[ \omega^{\frac{1}{Q+2}} \tilde{\gamma}^{-\frac{Q+2}{2}} \|D_{m_{0}}u\|_{L^{2}(\Q_{\tilde{\gamma}R})} \right. \nonumber\\
    &\quad\left. + C\left( \omega^{\frac{1}{Q+2}} \tilde{\gamma}^{-\frac{Q+2}{2}} +1\right) \|f\|_{L^{2}(\Q_{\tilde{\gamma}R})}\right]. 
\end{align}
The constant $C$ in \eqref{eq:Ts6-8} can be chosen independently of $z_0$ and $R$ by \eqref{eq:TCor1}.
Using H\"older's inequality with exponents $\frac{p}{2}$ and $\frac{p}{p-2}$, 
$$
\|D_{m_{0}}u\|_{L^{2}(\Q_{\tilde{\gamma}R})} \leq |\Q_{\tilde{\gamma}R}|^{\frac{1}{2}-\frac{1}{p}} \|D_{m_{0}}u\|_{L^{p}(\Q_{\tilde{\gamma}R})}
$$
and 
$$
\|f\|_{L^{2}(\Q_{\tilde{\gamma}R})}\leq |\Q_{\tilde{\gamma}R}|^{\frac{1}{2}-\frac{1}{p}} \|f\|_{L^{p}(\Q_{\tilde{\gamma}R})}, 
$$
so substituting into \eqref{eq:Ts6-8} and using \eqref{measure} we obtain 
\begin{align*}
    &\|u-\langle u\rangle_{\Q^{-}}\|_{L^{p}(\Q_{\frac{R}{2}})} \\
    &\leq C |\Q_{\frac{R}{2}}|^{\frac{1}{p}-\frac{Q}{2Q+4}} |\Q_{\tilde{\gamma}R}|^{\frac{1}{2}-\frac{1}{p}} \left[ \omega^{\frac{1}{Q+2}} \tilde{\gamma}^{-\frac{Q+2}{2}} \|D_{m_{0}}u\|_{L^{p}(\Q_{\tilde{\gamma}R})} + \left( \omega^{\frac{1}{Q+2}} \tilde{\gamma}^{-\frac{Q+2}{2}} +1\right) \|f\|_{L^{p}(\Q_{\tilde{\gamma}R})}\right] \\
    &\leq C R \omega^{\frac{2}{Q+2}} \tilde{\gamma}^{-\frac{Q+2}{p}} \|D_{m_{0}}u\|_{L^{p}(\Q_{\tilde{\gamma}R})} + CR \left[ \omega^{\frac{2}{Q+2}} \tilde{\gamma}^{-\frac{Q+2}{p}}  + \omega^{\frac{1}{Q+2}} \tilde{\gamma}^{\frac{Q+2}{2}- \frac{Q+2}{p}} \right] \|f\|_{L^{p}(\Q_{\tilde{\gamma}R})}. 
\end{align*}
Dividing by $|\Q_{\frac{R}{2}}|^{\frac{1}{p}}$ we find
\begin{align*}
    \left( \strokedint_{\Q_{\frac{R}{2}}} |u-\langle u\rangle_{\Q^{-}}|^{p}\, dz \right)^{\frac{1}{p}} \leq C R \omega^{\frac{2}{Q+2}} \left( \strokedint_{\Q_{\tilde{\gamma}R}} |D_{m_{0}}u|^{p}\, dz \right)^{\frac{1}{p}} + CR \left[ \omega^{\frac{2}{Q+2}} + \omega^{\frac{1}{Q+2}} \tilde{\gamma}^{\frac{Q+2}{2}} \right] \left( \strokedint_{\Q_{\tilde{\gamma}R}} |f|^{p}\, dz \right)^{\frac{1}{p}}. 
\end{align*}
This concludes the proof. 
\end{proof}

\subsection*{Data availability}
Data sharing not applicable to this article as no datasets were 
generated or analyzed during the current study.

\subsection*{Acknowledgements}
This research was partially supported by Gruppo Nazionale per l'Analisi Matematica la
Probabilit\`a e le loro Applicazioni - INdAM.
FA and TI are partially supported by the INdAM-GNAMPA 2026 Project "Parabolic equations with drift: well posedness, gradient estimates and boundary effects", CUP E53C25002010001.

\end{document}